\documentclass[11pt]{amsart}
\usepackage{amsmath,amssymb,amsthm,amsfonts,mathrsfs}
\usepackage{needspace}
\usepackage{enumitem}
\usepackage[margin=1in]{geometry}
\usepackage[english]{babel}
\usepackage[hidelinks]{hyperref}
\numberwithin{equation}{section}
\newtheorem{theorem}{Theorem}[section]
\newtheorem{proposition}[theorem]{Proposition}
\newtheorem{lemma}[theorem]{Lemma}
\newtheorem{corollary}[theorem]{Corollary}
\theoremstyle{definition}
\newtheorem{definition}[theorem]{Definition}
\newtheorem{setup}[theorem]{Set-up}
\theoremstyle{plain}
\newtheorem{remark}{Remark}[section]
\newcommand{\R}{\mathbb R}
\newcommand{\C}{\mathbb C}
\newcommand{\tr}{\operatorname{tr}}
\DeclareMathOperator{\Scal}{Scal}
\newcommand{\Id}{\operatorname{Id}}
\newcommand{\Hess}{\operatorname{Hess}}
\newcommand{\ii}{i}
\title[Quasilocal mass and rigidity]{Quasilocal mass and rigidity for spin initial data sets}
\author{Tsz-Kiu Aaron Chow}
\address{Department of Mathematics, The Hong Kong University of Science and Technology, Clear Water Bay, Kowloon, Hong Kong}
\email{chowtka@ust.hk}
\thanks{The author is partially supported by the Hong Kong General Research Fund \#26310426 of the Hong Kong Research Grants Council and the National Natural Science Foundation of China under the Young Scientists Fund (Category C), Grant No.~NSFC26SC44.}
\date{}

\begin{document}

\begin{abstract}
We prove the Liu--Yau inequality and the positivity of the Wang--Yau energy, together with their rigidity statements, in the spin case in all dimensions $n\geq3$. We relax the admissibility condition of Wang and Yau to allow interior blow-up of solutions of Jang's equation. In each dimension, we construct a spacelike surface in a nonflat pp-wave spacetime whose Wang--Yau mass vanishes although every admissible pair has positive energy. Moreover, under a uniform $C^2$ bound on the null second fundamental forms of the associated graphs along a minimizing sequence, we show that vanishing Wang--Yau mass implies a spacelike isometric embedding of the filling into a pp-wave spacetime. Under an additional convexity assumption on the boundary, the pp-wave can be taken on $\mathbb R^{n+1}$.
\end{abstract}

\maketitle

\section{Introduction}\label{sec:introduction}

For three-dimensional asymptotically flat initial data sets satisfying the dominant energy condition, Schoen and Yau proved the nonnegativity of the ADM energy \cite{SchoenYau1979,SchoenYau1981} . Witten \cite{Witten} gave a spinorial proof of the positive mass theorem. For a bounded spacelike region, one would like to determine its mass from the geometry of its boundary. The Hamiltonian formulation of general relativity leads to several notions of quasilocal mass (see \cite{Szabados,Tsang2024}).

The Brown--York mass \cite{BrownYork} is defined by comparing the total mean curvature of the boundary with that of its isometric embedding into Euclidean space. Shi and Tam \cite{ShiTam} proved the nonnegativity of the Brown--York mass for compact spin manifolds of nonnegative scalar curvature with mean-convex boundary isometric to a strictly convex hypersurface in Euclidean space. In dimension three, Liu and Yau \cite{LiuYau2003,LiuYau} extended this result to initial data sets satisfying the dominant energy condition by replacing the mean curvature of the boundary by the length of its spacetime mean curvature vector.

Our first result concerns the Liu--Yau inequality and its rigidity statement in arbitrary dimension. Let $(M^n,g,k)$ be a smooth compact connected spin initial data set of dimension $n\geq3$ with nonempty connected boundary $\Sigma=\partial M$. We denote by $\sigma$ the induced metric on $\Sigma$ and by $h_\Sigma$ its second fundamental form with respect to the outward unit normal $\nu$. We write $H_\Sigma=\tr_\sigma h_\Sigma$. The dominant energy condition is $\mu\geq|J|_g$, where
\[
\mu=\frac12\bigl(\Scal_g+(\tr_g k)^2-|k|_g^2\bigr),\qquad J=\operatorname{div}_g k-d\tr_g k .
\]

\begin{theorem}\label{thm:liu-yau}
Suppose that $(M,g,k)$ satisfies the dominant energy condition and $H_\Sigma>|\tr_\Sigma k|$ on $\Sigma$. Let $\widehat\iota_0:(\Sigma,\sigma)\to\R^n$ be an isometric embedding onto a strictly convex hypersurface. Let $\widehat H_0$ be its mean curvature with respect to the outward unit normal. Then
\[
\int_\Sigma\sqrt{H_\Sigma^2-(\tr_\Sigma k)^2}\,dA_\sigma\leq\int_\Sigma\widehat H_0\,dA_\sigma .
\]
Let $\widehat\Omega_0$ be the closed domain bounded by $\widehat\iota_0(\Sigma)$. If equality holds, then there exist a diffeomorphism $Y:M\to\widehat\Omega_0$ extending $\widehat\iota_0$, and a smooth function $f$ on $M$ which is constant on $\Sigma$, such that $F=(f,Y):(M,g)\to\R^{n,1}$ is a spacelike isometric embedding with second fundamental form $k$ with respect to its future unit normal.
\end{theorem}

In the equality case of Theorem~\ref{thm:liu-yau}, the image of $\Sigma$ lies in a spacelike hyperplane. In fact, let $\Sigma$ be a closed connected spacelike surface of positive Gauss curvature and spacelike mean curvature vector bounding a compact spacelike hypersurface in $\R^{3,1}$. By \cite[Theorem~4.1]{MiaoShiTam}, the Liu--Yau mass of $\Sigma$ is strictly positive unless $\Sigma$ lies in a hyperplane. To take the momentum into account, Wang and Yau \cite{WangYau} used isometric embeddings into Minkowski space as references, allowing the time coordinate to vary along $\Sigma$.

Let $(\mathcal N^{n+1},g_{\mathcal N})$ be an oriented, time-oriented spin spacetime, $n\geq3$. We assume that $\mathcal N$ satisfies the dominant energy condition, that is,
\[
\left(\operatorname{Ric}_{g_{\mathcal N}}-\frac12\Scal_{g_{\mathcal N}}g_{\mathcal N}\right)(X,Y)\geq0
\]
for all future-directed causal vectors $X,Y$.

Let $(\Sigma,\sigma)$ be a closed connected spacelike submanifold of codimension two in $\mathcal N$. Let $e_1,\ldots,e_{n-1}$ be a local $\sigma$-orthonormal frame. The mean curvature vector of $\Sigma$ is defined by
\[
\vec H=-\sum_{a=1}^{n-1}\bigl(\nabla^{\mathcal N}_{e_a}e_a\bigr)^\perp .
\]
We assume that $\vec H$ is spacelike.

Let $\tau\in C^\infty(\Sigma)$ and suppose that there exists an isometric embedding
\[
\widehat\iota_\tau:(\Sigma,\sigma+d\tau\otimes d\tau)\longrightarrow\R^n .
\]
Then $\iota_\tau=(\tau,\widehat\iota_\tau):(\Sigma,\sigma)\to\R^{n,1}$ is also an isometric embedding. We denote the image of $\widehat\iota_\tau$ by $(\widehat\Sigma,\widehat\sigma)$ and its mean curvature with respect to the outward unit normal by $\widehat H_0$. We identify functions on $\Sigma$ and $\widehat\Sigma$ via $\widehat\iota_\tau$.

Let $(e_3,e_4)$ be an orthonormal frame of the normal bundle of $\Sigma$, where $e_3$ is spacelike and $e_4$ is future-directed timelike. We define
\[
\alpha_{e_3}(Y)=\langle\nabla_Y^{\mathcal N}e_3,e_4\rangle\qquad(Y\in T\Sigma).
\]
The generalized mean curvature is given by
\[
\mathcal H(e_3,e_4)=\sqrt{1+|d\tau|_\sigma^2}\,\langle\vec H,e_3\rangle-\alpha_{e_3}(\nabla_\sigma\tau).
\]
Since $\vec H$ is spacelike, there exists a unique orthonormal frame $(\bar e_3,\bar e_4)$ of the normal bundle of $\Sigma$, with $\bar e_4$ future-directed timelike, satisfying
\[
\langle\vec H,\bar e_3\rangle>0,\qquad \langle\vec H,\bar e_4\rangle=\frac{\Delta_\sigma\tau}{\sqrt{1+|d\tau|_\sigma^2}}.
\]
In this frame the Wang--Yau energy \cite[(1.4)]{WangYau}, \cite[(2.35)--(2.36)]{AKY} is defined as
\begin{equation}\label{eq:wy-energy}
E_{\mathrm{WY}}(\Sigma,\iota_\tau,\tau)=\frac{1}{8\pi}\left(\int_{\widehat\Sigma}\widehat H_0\,dA_{\widehat\sigma}-\int_\Sigma\mathcal H(\bar e_3,\bar e_4)\,dA_\sigma\right).
\end{equation}
For constant $\tau$, we have $\bar e_3=\vec H/|\vec H|$ and the energy reduces to the Liu--Yau expression.

Wang and Yau \cite[Definition~5.1]{WangYau} formulated the admissibility conditions for $\tau$ by requiring that Jang's equation with boundary value $\tau$ be solvable on a spacelike filling $\Omega$ of $\Sigma$. To allow for interior blow-up, we use a sequence of solutions of the regularized Jang equation converging smoothly on a collar of $\Sigma$. We require that $\mathcal H(e'_3,e'_4)>0$ in the frame determined by the limit and that the distance on the graphs from $\Sigma$ to the remaining boundary tend to infinity. The filling $\Omega$ may depend on $\tau$ and satisfies $H_\Sigma>|\tr_\Sigma k|$ on $\Sigma$.

Following Alaee, Khuri and Yau \cite[\S5]{AKY}, we require that $\widehat\Sigma$ be star-shaped with positive mean curvature and positive scalar curvature. For $n\geq4$, $\widehat\Sigma$ need not be convex. We give the precise admissibility conditions in Definition~\ref{def:wy-admissible} and justify them in Section~\ref{sec:wy-admissibility}. By Corollary~\ref{cor:wy-admissible-inclusion}, every admissible time function of Wang and Yau is admissible in our sense when $n=3$. The same holds for the generally admissible time functions of \cite[\S5]{AKY} when $3\leq n\leq7$, provided that condition~(3) there is evaluated in the frame \eqref{eq:wy-boundary-normal} of the chosen Jang solution.

If the class of admissible pairs is nonempty, we define the Wang--Yau mass of $\Sigma$ by
\[
m_{\mathrm{WY}}(\Sigma)=\inf_{(\iota_\tau,\tau)}E_{\mathrm{WY}}(\Sigma,\iota_\tau,\tau),
\]
where the infimum is taken over all admissible time functions and their associated isometric embeddings.

For $3\leq n\leq7$, Alaee, Khuri and Yau \cite[Theorem~5.2]{AKY} proved nonnegativity and rigidity for generally admissible time functions without a spin assumption. In the spin case, Tsang \cite[Remark~4.1]{Tsang2024} observed that nonnegativity holds in arbitrary dimension if $\widehat\Sigma$ is strictly convex and Jang's equation admits a smooth solution on $\Omega$. His argument also allows interior blow-up, in which case the regularity of the blow-up set restricts the argument to $3\leq n\leq7$ \cite[Corollary~4.1 and Remark~4.4]{Tsang2024}.

In dimension three, Mondal and Yau \cite{MondalYau} studied the positivity of the Wang--Yau energy using harmonic spinors on Jang graphs with MIT bag and Atiyah--Patodi--Singer boundary conditions (see also \cite[\S1.1]{MondalYau2026}). In this paper, we use a modified Dirac operator with a chiral boundary condition. By applying the spinor estimate to the regularized Jang graphs before passing to the limit, we obtain the following result in all dimensions $n\geq3$.

\begin{theorem}\label{thm:wang-yau}
Let $\tau$ be an admissible time function in the sense of Definition~\ref{def:wy-admissible}, with associated isometric embedding $\iota_\tau=(\tau,\widehat\iota_\tau)$. Then
\[
E_{\mathrm{WY}}(\Sigma,\iota_\tau,\tau)\geq0 .
\]
Suppose that $E_{\mathrm{WY}}(\Sigma,\iota_\tau,\tau)=0$. Let $M\subset\mathcal N$ be any smooth compact connected spacelike hypersurface with $\partial M=\Sigma$, induced data $(g,k)$ and $H_\Sigma>|\tr_\Sigma k|$. Then $\iota_\tau$ extends to a spacelike isometric embedding of $(M,g)$ into $\R^{n,1}$ with second fundamental form $k$ with respect to its future unit normal.
\end{theorem}

Suppose that $m_{\mathrm{WY}}(\Sigma)=0$. If the infimum is attained, Theorem~\ref{thm:wang-yau} gives a spacelike isometric embedding of every such filling $(M,g)$ into Minkowski spacetime with second fundamental form $k$. We show that it is possible to have
\[
m_{\mathrm{WY}}(\Sigma)=0,\qquad \text{while}\quad E_{\mathrm{WY}}(\Sigma,\iota_\tau,\tau)>0\quad\text{for every admissible pair }(\iota_\tau,\tau).
\]

Szabados \cite[\S10.5]{Szabados} asked whether a surface of vanishing Wang--Yau mass can bound a spacelike hypersurface whose domain of dependence is curved. He suggested a pp-wave with pure radiation. Following \cite[p.~3]{HirschHuang}, we call a spacetime a \emph{pp-wave spacetime} if it admits a parallel null vector field $K$ such that each integral hypersurface of $K^\perp$ is flat. The following example answers the question of Szabados in the affirmative.

\begin{theorem}\label{thm:wy-zero-mass}
For each $n\geq3$, there exists an $(n+1)$-dimensional spin pp-wave spacetime satisfying the dominant energy condition which contains a compact spacelike hypersurface $M$ diffeomorphic to a closed ball with boundary $\Sigma=\partial M$ with the following properties.
\begin{enumerate}[label=\textup{(\roman*)},leftmargin=*]
\item The induced data $(g,k)$ satisfy $\mu>0$ on $M$ and $h_\Sigma(Z,Z)>|k(Z,Z)|$ for every $0\ne Z\in T\Sigma$.
\item There exists a sequence of admissible pairs $(\tau_\ell,\iota_\ell)$ in the sense of Definition~\ref{def:wy-admissible} such that $E_{\mathrm{WY}}(\Sigma,\iota_\ell,\tau_\ell)\to0$ and hypothesis \textup{(i)} of Theorem~\ref{thm:wy-pp-wave} holds.
\item We have $m_{\mathrm{WY}}(\Sigma)=0$ and $E_{\mathrm{WY}}(\Sigma,\iota_\tau,\tau)>0$ for every admissible pair $(\iota_\tau,\tau)$.
\end{enumerate}
When $n=3$, the time functions in \textup{(ii)} are admissible in the original sense of Wang and Yau.
\end{theorem}

In particular, the original Wang--Yau mass vanishes when $n=3$. Since $\mu>0$, the Gauss equation rules out a spacelike isometric immersion of $(M,g)$ into Minkowski space with second fundamental form $k$.

For asymptotically flat spin initial data sets satisfying the dominant energy condition, Hirsch and Zhang \cite[Theorem~1.1]{HirschZhang} obtained an embedding into a pp-wave on $\R^{n+1}$ in the equality case $E_{\mathrm{ADM}}=|P_{\mathrm{ADM}}|\ne0$. By a \emph{pp-wave on $\R^{n+1}$} we mean $\R^{n+1}$ endowed with a metric of the form $2\,du\,dV+|dy|^2+F(u,y)\,du^2$, where $\Delta_y F\leq0$ on $\R\times\R^{n-1}$ \cite[Definition~1.2]{HirschZhang}.

We next prove a rigidity result for hypersurfaces of vanishing Wang--Yau mass. The hypothesis concerns the null second fundamental form of a graph.

Let $(\Omega,g,k)$ be a spacelike filling of $\Sigma$, with future unit normal $e_0$. For a smooth function $f$ on a domain in $\Omega$, we identify the domain with its graph in $(\mathcal N\times\R,g_{\mathcal N}+dz^2)$ via $x\mapsto(x,f(x))$. The induced metric is $g_f=g+df\otimes df$. Let $L_f$ be the future null normal to the graph satisfying $\langle L_f,\partial_z\rangle=-1$. For $X,Y$ tangent to the graph, we define the null second fundamental form by
\begin{equation}\label{eq:null-graph-form}
\chi_f(X,Y)=\big\langle\nabla^{\mathcal N\times\R}_X L_f,Y\big\rangle .
\end{equation}
In the example of Theorem~\ref{thm:wy-zero-mass}, the restriction of the null coordinate $u$ to $M$ gives solutions $f_L=Lu$ of Jang's equation. As $L\to\infty$, $|df_L|_g\to\infty$ uniformly on $M$, whereas $\|\chi_{\lambda f_L}\|_{C^2(M,g_{\lambda f_L})}$ remains bounded independently of $L$ and $0\leq\lambda\leq1$.

\begin{theorem}\label{thm:wy-pp-wave}
Let $(\iota_\ell,\tau_\ell)$ be a sequence of admissible pairs in the sense of Definition~\ref{def:wy-admissible}. Suppose that the following hold.
\begin{enumerate}[label=\textup{(\roman*)},leftmargin=*]
\item For some neighborhood $V$ of $\Sigma$ in $\mathcal N$, the fillings $\Omega_\ell$ and regularized solutions $f_{\ell i}$ on $\Omega_{\ell i}\subseteq\Omega_\ell$ in Definition~\ref{def:wy-admissible} can be chosen so that
\[
\sup_{\ell,i,\;0\leq\lambda\leq1}
\|\chi_{\lambda f_{\ell i}}\|_{C^2(\Omega_{\ell i}\cap V,\,g_{\lambda f_{\ell i}})}<\infty .
\]
\item We have $E_{\mathrm{WY}}(\Sigma,\iota_\ell,\tau_\ell)\longrightarrow0$.
\end{enumerate}
Let $M\subset\mathcal N$ be any smooth compact connected spacelike hypersurface with $\partial M=\Sigma$, induced data $(g,k)$ and $H_\Sigma>|\tr_\Sigma k|$. Then $(M,g)$ admits a spacelike isometric embedding into a pp-wave spacetime with second fundamental form $k$ with respect to its future unit normal.

More precisely, there exists $u\in C^\infty(M)$ with $|du|_g>0$ such that $(M\times\R,\ q=g-2\,du\,dt)$ is a pp-wave spacetime, smooth up to $\Sigma\times\R$, with future-directed parallel null vector field $K=\partial_t$. The embedding is given by $x\mapsto(x,0)$. Moreover,
\[
\operatorname{Ric}_q=\frac{\mu}{|du|_g^2}\,du\otimes du,\qquad \mu\geq0 .
\]

If, in addition, $h_\Sigma(Z,Z)>|k(Z,Z)|$ for every $0\ne Z\in T\Sigma$, then $(M,g)$ admits a spacelike isometric embedding into a pp-wave on $\R^{n+1}$ with second fundamental form $k$ with respect to its future unit normal.
\end{theorem}

\begin{remark}\label{rem:smooth-jang-sequence}
Suppose the admissible time functions $\tau_\ell$ are realized by smooth Jang solutions $f_\ell$ on the entire fillings $\Omega_\ell$, as in the original Wang--Yau condition \cite[Definition~5.1]{WangYau}. If
\[
\sup_{\ell,\;0\leq\lambda\leq1}
\|\chi_{\lambda f_\ell}\|_{C^2(\Omega_\ell\cap V,\,g_{\lambda f_\ell})}<\infty
\]
for some neighborhood $V$ of $\Sigma$, then Theorem~\ref{thm:wy-pp-wave}\textup{(i)} holds.

Indeed, fix $\ell$. By Proposition~\ref{prop:classical-jang-admissibility}\textup{(i)}, we may take $\Omega_{\ell i}=\Omega_\ell$ with $f_{\ell i}\to f_\ell$ in $C^4(\Omega_\ell)$. By \eqref{eq:null-graph-form} and compactness of $[0,1]$, after passing to a subsequence in $i$, we have
\[
\sup_{0\leq\lambda\leq1}
\|\chi_{\lambda f_{\ell i}}\|_{C^2(\Omega_\ell\cap V,\,g_{\lambda f_{\ell i}})}
\leq\sup_{0\leq\lambda\leq1}
\|\chi_{\lambda f_\ell}\|_{C^2(\Omega_\ell\cap V,\,g_{\lambda f_\ell})}+\frac1i .
\]
\end{remark}

\subsection{Outline of the proofs}

Our proofs use a chiral boundary value problem for a modified Dirac operator. Our spinorial approach is inspired by the work of Brendle \cite{BrendlePolytope} and our joint work with B\"ar, Brendle and Hanke \cite{BBCH}.

We first consider the Dirac operator on the regularized Jang graphs. We attach a scalar-flat exterior to each graph along its boundary and solve a boundary value problem with boundary data given by parallel spinors in Euclidean space. Applying the Weitzenb\"ock formula, we obtain an integral estimate which gives the Liu--Yau and Wang--Yau inequalities. The same estimate allows us to study rigidity along $\Sigma$.

The spacelike hypersurface $M$ in Theorems~\ref{thm:wang-yau} and~\ref{thm:wy-pp-wave} need not coincide with the fillings in the definition of admissibility. We therefore solve a second boundary value problem on $M$. We show that every parallel spinor along $\Sigma$ extends to a parallel spinor on $M$ with respect to the spacetime spin connection. For Theorem~\ref{thm:wang-yau} we extend a frame of parallel spinors. For Theorem~\ref{thm:wy-pp-wave} we extend parallel spinors annihilated by Clifford multiplication by a parallel null vector field along $\Sigma$. These give the rigidity statements in Minkowski space and in a pp-wave spacetime, respectively.

\medskip
\noindent\textbf{Disclosure of AI tools.} The author developed the mathematical ideas and arguments presented in this paper. ChatGPT 6 Pro was used to assist with calculations, checking proof details, and revising the exposition. The author takes full responsibility for the mathematical content and the final manuscript.

\section{Regularized Jang graphs}\label{sec:jang-graphs}

Let $(M^n,g,k)$ be a smooth compact connected initial data set of dimension $n\geq3$ with nonempty connected boundary $\Sigma=\partial M$. Let $D$ be the Levi--Civita connection of $g$, $\sigma$ the induced metric on $\Sigma$, and $h(Y,Z)=g(D_Y\nu,Z)$ the second fundamental form with respect to the outward unit normal $\nu$. Suppose $H_\Sigma=\tr_\sigma h>|\tr_\Sigma k|$. Fix $\tau\in C^\infty(\Sigma)$ and let $\bar\tau=|\Sigma|_\sigma^{-1}\int_\Sigma\tau\,dA_\sigma$.

\begin{proposition}\label{prop:regularized-jang-collar}
There exists $t_0>0$ with the following properties.
\begin{enumerate}[label=\textup{(\roman*)},leftmargin=*]
\item For each $0<t<t_0$ the Dirichlet problem
\begin{equation}\label{eq:regularized-jang}
\tr_{g+df_t\otimes df_t}\left(\frac{\Hess_g f_t}{\sqrt{1+|df_t|_g^2}}-k\right)=t(f_t-\bar\tau),\qquad f_t|_\Sigma=\tau,
\end{equation}
has a unique smooth solution on $M$.
\item For every open collar $V$ of $\Sigma$ there is a subcollar $U$ with $\overline U\subset V$ such that for all $0<t<t_0$ and every smooth solution $f_t$ of \eqref{eq:regularized-jang} on $V$ we have
\[
\|f_t\|_{C^m(\overline U,g)}\leq C_m\qquad(m\geq0),
\]
where $C_m$ is independent of $t$.
\end{enumerate}
\end{proposition}

\begin{proof}
For \textup{(i)}, choose $0<t_0<1$ so that $t_0\|\tau-\bar\tau\|_\infty<\tfrac14\min_\Sigma(H_\Sigma-|\tr_\Sigma k|)$. For $0<t<t_0$, we have $H_\Sigma>|\tr_\Sigma k+t(\tau-\bar\tau)|$. Let $f_t-\bar\tau$ be the solution given by \cite[Lemma~2.2, pp.~561--562]{EichmairPlateau} with tensor $-k$ and boundary value $\tau-\bar\tau$. Then $f_t$ is a smooth solution of \eqref{eq:regularized-jang}. The maximum principle gives uniqueness since $t>0$.

For \textup{(ii)}, let $f_t$ be a smooth solution of \eqref{eq:regularized-jang} on $V$. Let $\rho(x)=d_g(x,\Sigma)$ and $U_\delta=\{x\in M:\rho(x)\leq\delta\}$. For $\delta>0$ sufficiently small, we have $U_\delta\subset V$. Let $\pi:U_\delta\to\Sigma$ be the nearest point projection. We extend $\tau$ into the collar $U_\delta$ by $\tau(x)=\tau(\pi(x))$. The hypersurface $\Sigma_s=\{\rho=s\}$ has mean curvature $H_s=-\Delta_g\rho$ with respect to the normal $-\nabla^g\rho$. For $\varepsilon=\pm1$ and $\rho<\delta$, let
\[
\tau_\varepsilon=\tau+\varepsilon\log\frac{\delta}{\delta-\rho}.
\]
We claim that $\tau_{-1}\leq f_t\leq\tau_1$ on $\{\rho<\delta\}$ for all sufficiently small $\delta$. We first prove the upper bound. Since $\langle d\tau,d\rho\rangle_g=0$ and $|d\rho|_g=1$, we have
\[
\begin{aligned}
\operatorname{div}_g\frac{\nabla^g\tau_1}{\sqrt{1+|d\tau_1|_g^2}}
&=\operatorname{div}_g\frac{(\delta-\rho)\nabla^g\tau+\nabla^g\rho}{\sqrt{1+(\delta-\rho)^2(1+|d\tau|_g^2)}}\\
&=\frac{(\delta-\rho)\Delta_g\tau-H_\rho}{\sqrt{1+(\delta-\rho)^2(1+|d\tau|_g^2)}}+O(\delta-\rho)\\
&\leq-H_\rho+C(\delta-\rho).
\end{aligned}
\]
The trace of $k$ on the graph of $\tau_1$ is given by
\[
\begin{aligned}
\tr_{g+d\tau_1\otimes d\tau_1} k
&=\tr_g k-\frac{k(\nabla^g\tau_1,\nabla^g\tau_1)}{1+|d\tau_1|_g^2}\\
&=\tr_g k-k(\nabla^g\rho,\nabla^g\rho)+O(\delta-\rho)\\
&\geq\tr_{\Sigma_\rho} k-C(\delta-\rho).
\end{aligned}
\]
Here $C$ is independent of $\delta$. By the choice of $t_0$ and continuity at $\Sigma$, we can choose $\delta>0$ so that
\[
2C\delta<\inf_{U_\delta}\bigl(H_\rho-|\tr_{\Sigma_\rho}k|\bigr)-t_0\|\tau-\bar\tau\|_\infty .
\]

Suppose that $f_t>\tau_1$ somewhere in $\{\rho<\delta\}$. Since $f_t=\tau_1$ on $\Sigma$ and $f_t$ is bounded on $U_\delta$ for fixed $t$, we have $f_t-\tau_1\to-\infty$ uniformly as $\rho\uparrow\delta$. Hence $f_t-\tau_1$ attains a positive maximum at a point $x_0$ with $0<\rho(x_0)<\delta$. At $x_0$ we have $df_t=d\tau_1$ and $\Hess_g f_t\leq\Hess_g\tau_1$. Substituting in \eqref{eq:regularized-jang} gives
\[
\begin{aligned}
0<t(f_t-\tau_1)
&\leq\operatorname{div}_g\frac{\nabla^g\tau_1}{\sqrt{1+|d\tau_1|_g^2}}-\tr_{g+d\tau_1\otimes d\tau_1}k-t(\tau_1-\bar\tau)\\
&\leq-H_\rho-\tr_{\Sigma_\rho}k-t(\tau-\bar\tau)-t\log\frac{\delta}{\delta-\rho}+2C(\delta-\rho)\\
&\leq-H_\rho+|\tr_{\Sigma_\rho}k|+t_0\|\tau-\bar\tau\|_\infty+2C\delta\\
&<0.
\end{aligned}
\]
This is a contradiction. Hence we get $f_t\leq\tau_1$. On the other hand, since $-f_t$ solves \eqref{eq:regularized-jang} with data $-k$ and $-\tau$, the same upper bound gives $-f_t\leq-\tau+\log(\delta/(\delta-\rho))=-\tau_{-1}$. Thus $\tau_{-1}\leq f_t\leq\tau_1$, and we have
\begin{equation}\label{eq:jang-collar-height}
|f_t-\tau|\leq\log\frac{\delta}{\delta-\rho}\leq\frac{2\rho}{\delta}\qquad\text{on }U_{\delta/2}.
\end{equation}

We next estimate $|df_t|_g$ on a collar of $\Sigma$. To that end, we fix a point $x\in M^\circ$ with $0<\rho(x)<\delta/8$, where $\delta$ would be chosen small. Let $r=\rho(x)/2$, then the exponential map $\exp_x^g$ is defined for $|v|_{g_x}<2r$. For sufficiently small $\delta$, the geodesic equation gives $d_g(\exp_x^g v,\exp_x^g w)\geq\tfrac12|v-w|_{g_x}$ uniformly for $|v|_{g_x},|w|_{g_x}<2r$. This implies that $\operatorname{inj}_{(M^\circ,g)}(x)\geq2r$. Moreover, for $y\in B_g(x,r)$, we have $r\leq\rho(y)\leq3r<\delta/2$, so \eqref{eq:jang-collar-height} gives
\[
|f_t(y)-f_t(x)|\leq |f_t(y)-\tau(y)|+|\tau(y)-\tau(x)|+|\tau(x)-f_t(x)|\leq Cr .
\]
We now estimate $|df_t(x)|_g$. Let $\widetilde g=r^{-2}g$ and $\widetilde f=(f_t-\bar\tau)/r$. Then $B_{\widetilde g}(x,1)=B_g(x,r)$ and
\[
\sup_{B_{\widetilde g}(x,1)}|\widetilde f-\widetilde f(x)|
=\frac1r\sup_{B_g(x,r)}|f_t-f_t(x)|\leq C,\qquad |d\widetilde f(x)|_{\widetilde g}=|df_t(x)|_g .
\]
Since $\widetilde g+d\widetilde f\otimes d\widetilde f=r^{-2}(g+df_t\otimes df_t)$, equation~\eqref{eq:regularized-jang} gives
\[
\begin{aligned}
\tr_{\widetilde g+d\widetilde f\otimes d\widetilde f}\left(\frac{\Hess_{\widetilde g}\widetilde f}{\sqrt{1+|d\widetilde f|_{\widetilde g}^2}}-\frac{k}{r}\right)
&=r\tr_{g+df_t\otimes df_t}\left(\frac{\Hess_g f_t}{\sqrt{1+|df_t|_g^2}}-k\right)\\
&=rt(f_t-\bar\tau)\\
&=r^2t\widetilde f .
\end{aligned}
\]
On $B_{\widetilde g}(x,1)$ we have $r^2t|\widetilde f|=rt|f_t-\bar\tau|\leq C$ by \eqref{eq:jang-collar-height}. Since $D^{\widetilde g}=D$, we have
\[
|\sec_{\widetilde g}|=r^2|\sec_g|,\qquad |k/r|_{\widetilde g}=r|k|_g,\qquad |D(k/r)|_{\widetilde g}=r^2|Dk|_g .
\]
Applying \cite[Lemma~2.1]{EichmairPlateau} on the unit ball gives $|df_t(x)|_g=|d\widetilde f(x)|_{\widetilde g}\leq C$. By continuity and \eqref{eq:jang-collar-height}, on $U_{\delta/8}$ we have
\[
|f_t|+|df_t|_g\leq C,\qquad
C^{-1}g^{-1}\leq\frac{(g+df_t\otimes df_t)^{-1}}{\sqrt{1+|df_t|_g^2}}\leq g^{-1}.
\]
The gradient H\"older estimate up to $\Sigma$ \cite[\S13.4, (13.41)]{GT} gives $\|f_t\|_{C^{1,\alpha}(U_{\delta/16},g)}\leq C$ for some $0<\alpha<1$. The interior and boundary Schauder estimates \cite[Corollaries~6.3 and~6.7]{GT} then give
\[
\begin{aligned}
\|f_t\|_{C^{2,\alpha}(U_{\delta/24},g)}
&\leq C\bigl(\|f_t\|_{C^0(U_{\delta/16})}+\|t(f_t-\bar\tau)+\tr_{g+df_t\otimes df_t}k\|_{C^\alpha(U_{\delta/16})}+\|\tau\|_{C^{2,\alpha}(\Sigma)}\bigr)\\
&\leq C .
\end{aligned}
\]
Successive Schauder estimates on collars between $U_{\delta/32}$ and $U_{\delta/24}$ give $\|f_t\|_{C^m(U_{\delta/32},g)}\leq C_m$ for every $m\geq0$.
\end{proof}

For any smooth function $f_t$ on a domain in $M$, the graph $x\mapsto(x,f_t(x))$ in $(M\times\R,g+dz^2)$ has induced metric $g_t=g+df_t\otimes df_t$. With respect to the unit normal $(\nabla^g f_t,-1)/\sqrt{1+|df_t|_g^2}$, its second fundamental form is given by
\[
A_t=\frac{\Hess_g f_t}{\sqrt{1+|df_t|_g^2}}.
\]
Define the vector fields $W_t$ and $X_t$ on this domain by
\[
W_t=\frac{\nabla^g f_t}{\sqrt{1+|df_t|_g^2}},\qquad g_t(X_t,\cdot)=(A_t-k)(W_t,\cdot).
\]
For vector fields $Y,Z$, the Gauss formula for the graph and projection onto $TM$ give
\begin{gather}
\bigl(D^{g_t}_YZ,df_t(D^{g_t}_YZ)\bigr)
=\bigl(D_YZ,Y(Zf_t)\bigr)+A_t(Y,Z)\frac{(\nabla^g f_t,-1)}{\sqrt{1+|df_t|_g^2}},\notag\\*
D^{g_t}_YZ=D_YZ+A_t(Y,Z)W_t.\label{eq:graph-connection}
\end{gather}

Let $\mu$ and $J=\operatorname{div}_g k-d(\tr_g k)$ denote the energy and momentum densities of $(M,g,k)$. Fix a constant $K\geq1+\|\tr_g k\|_{L^\infty(M)}$ and for $t>0$ define the function $w_t>0$ by
\begin{equation}\label{eq:jang-potential-definition}
w_t^2=K\left(t\sqrt{1+(f_t-\bar\tau)^2}+t^{2/3}\right).
\end{equation}

\begin{lemma}\label{lem:jang-potential}
Let $t>0$ and suppose that $\tr_{g_t}(A_t-k)=t(f_t-\bar\tau)$ on a domain $\Omega\subseteq M$. Then on $\Omega$ we have
\begin{equation}\label{eq:jang-compensation}
\frac{\Scal_{g_t}-2|X_t|_{g_t}^2+2\operatorname{div}_{g_t}X_t}{4}+w_t^2-|dw_t|_{g_t} \geq\frac14|A_t-k|_{g_t}^2+\frac12\bigl(\mu-J(W_t)\bigr).
\end{equation}
\end{lemma}

\begin{proof}
Since $g^{-1}=g_t^{-1}+W_t\otimes W_t$, we have $\tr_{g_t}k+k(W_t,W_t)=\tr_g k$. By the scalar curvature identity for the product metric $g+dz^2$ \cite[\S6, Identity~9]{BrayKhuri}, we have
\begin{equation}\label{eq:jang-residual}
\begin{aligned}
&\Scal_{g_t}-2|X_t|_{g_t}^2+2\operatorname{div}_{g_t}X_t-|A_t-k|_{g_t}^2-2\bigl(\mu-J(W_t)\bigr)\\
&=2W_t\bigl(\tr_{g_t}(A_t-k)\bigr)+(\tr_{g_t}A_t)^2-(\tr_{g_t}k)^2+2k(W_t,W_t)\tr_{g_t}(A_t-k)\\
&=2W_t\bigl(t(f_t-\bar\tau)\bigr)+t(f_t-\bar\tau)\bigl(t(f_t-\bar\tau)+2\tr_g k\bigr)\\
&=\frac{2t|df_t|_g^2}{\sqrt{1+|df_t|_g^2}}+t^2(f_t-\bar\tau)^2+2t(f_t-\bar\tau)\tr_g k .
\end{aligned}
\end{equation}
Since $|df_t|_{g_t}=|df_t|_g/\sqrt{1+|df_t|_g^2}\leq1$, differentiating \eqref{eq:jang-potential-definition} gives
\[
|dw_t|_{g_t}=\frac{Kt|f_t-\bar\tau|\,|df_t|_{g_t}}{2w_t\sqrt{1+(f_t-\bar\tau)^2}}\leq\frac{Kt}{2w_t}\leq\frac{\sqrt K}{2}t^{2/3}.
\]
By \eqref{eq:jang-residual},
\begin{align*}
&\frac{\Scal_{g_t}-2|X_t|_{g_t}^2+2\operatorname{div}_{g_t}X_t}{4}+w_t^2-|dw_t|_{g_t}
 -\tfrac14|A_t-k|_{g_t}^2-\tfrac12(\mu-J(W_t))\\
&=\frac{t|df_t|_g^2}{2\sqrt{1+|df_t|_g^2}}+\frac{t^2(f_t-\bar\tau)^2}{4}
 +\tfrac12t(f_t-\bar\tau)\tr_g k+w_t^2-|dw_t|_{g_t}\\
&\geq t\left(K\sqrt{1+(f_t-\bar\tau)^2}-\tfrac12|f_t-\bar\tau|\,\|\tr_g k\|_\infty\right)
 +\left(K-\tfrac12\sqrt K\right)t^{2/3}\\
&\geq0 .\qedhere
\end{align*}
\end{proof}

\begin{lemma}\label{lem:wy-boundary-comparison}
Let $f_t$ satisfy \eqref{eq:regularized-jang} on a collar of $\Sigma$ with $t\geq0$. Let $\nu_t$ and $H_t$ be the outward unit normal and mean curvature of $\Sigma$ in the graph metric $g_t$. Along $\Sigma$ we have
\begin{equation}\label{eq:wy-boundary-density}
\begin{aligned}
&\sqrt{1+|d\tau|_\sigma^2}\bigl(H_t-g_t(X_t,\nu_t)\bigr)+t(\tau-\bar\tau)\nu(f_t)\\
&=\sqrt{1+|df_t|_g^2}\,H_\Sigma-\nu(f_t)\tr_\Sigma k+k(\nu,\nabla_\sigma\tau) -\left\langle d\tau,d\!\left(\operatorname{arsinh}\frac{\nu(f_t)}{\sqrt{1+|d\tau|_\sigma^2}}\right)\right\rangle_\sigma .
\end{aligned}
\end{equation}
If $\tau$ is constant, then $H_t-g_t(X_t,\nu_t)\geq\sqrt{H_\Sigma^2-(\tr_\Sigma k)^2}$.
\end{lemma}

\begin{proof}
Since $g_t(W_t,\cdot)=\sqrt{1+|df_t|_g^2}\,df_t$ and $f_t|_\Sigma=\tau$, the outward unit normal satisfies
\[
\sqrt{1+|d\tau|_\sigma^2}\,\nu_t=\sqrt{1+|df_t|_g^2}\,\nu-\nu(f_t)W_t .
\]
Let $\bar h_t$ be the second fundamental form of $\Sigma$ in the graph. For $Y,Z\in T\Sigma$, \eqref{eq:graph-connection} gives
\[
\begin{aligned}
\sqrt{1+|d\tau|_\sigma^2}\,\bar h_t(Y,Z) &=-\sqrt{1+|d\tau|_\sigma^2}\,g_t\bigl(\nu_t,D_YZ+A_t(Y,Z)W_t\bigr)\\
&=\sqrt{1+|df_t|_g^2}\,h(Y,Z)-\nu(f_t)A_t(Y,Z).
\end{aligned}
\]
Since $f_t|_\Sigma=\tau$, we have
\[
\begin{aligned}
Y(\nu(f_t))&=\Hess_g f_t(Y,\nu)+h(Y,\nabla_\sigma\tau),\\
\Hess_\sigma\tau&=(\Hess_g f_t)|_{T\Sigma}-\nu(f_t)h .
\end{aligned}
\]
Consequently,
\begin{equation}\label{eq:jang-boundary-boost-differential}
\begin{aligned}
Y\!\left(\operatorname{arsinh}\frac{\nu(f_t)}{\sqrt{1+|d\tau|_\sigma^2}}\right)
&=\frac{1}{\sqrt{1+|df_t|_g^2}}\left(Y(\nu(f_t))-\frac{\nu(f_t)\Hess_\sigma\tau(Y,\nabla_\sigma\tau)}{1+|d\tau|_\sigma^2}\right)\\
&=A_t(Y,\nu)+\frac{\bigl(\sqrt{1+|df_t|_g^2}\,h-\nu(f_t)A_t\bigr)(Y,\nabla_\sigma\tau)}{1+|d\tau|_\sigma^2}\\
&=A_t(Y,\nu)+\frac{\bar h_t(Y,\nabla_\sigma\tau)}{\sqrt{1+|d\tau|_\sigma^2}} .
\end{aligned}
\end{equation}
Taking the trace in $g_t|_{T\Sigma}=\sigma+d\tau\otimes d\tau$ gives
\[
\sqrt{1+|d\tau|_\sigma^2}\,H_t
=\sqrt{1+|df_t|_g^2}\,H_\Sigma-\nu(f_t)\tr_\Sigma A_t
-\frac{\bar h_t(\nabla_\sigma\tau,\nabla_\sigma\tau)}{\sqrt{1+|d\tau|_\sigma^2}} .
\]
Since $g_t^{-1}=g^{-1}-W_t\otimes W_t$ and $\nabla^g f_t=\nu(f_t)\nu+\nabla_\sigma\tau$ on $\Sigma$, substitution of \eqref{eq:regularized-jang} and \eqref{eq:jang-boundary-boost-differential} gives
\begin{align*}
&\sqrt{1+|d\tau|_\sigma^2}\bigl(H_t-g_t(X_t,\nu_t)\bigr)+t(\tau-\bar\tau)\nu(f_t)\\
&=\sqrt{1+|d\tau|_\sigma^2}\,H_t+\nu(f_t)\tr_{g_t}(A_t-k)
 -(A_t-k)\bigl(W_t,\sqrt{1+|df_t|_g^2}\,\nu-\nu(f_t)W_t\bigr)\\
&=\sqrt{1+|d\tau|_\sigma^2}\,H_t+\nu(f_t)\tr_g(A_t-k)-(A_t-k)(\nabla^g f_t,\nu)\\
&=\sqrt{1+|d\tau|_\sigma^2}\,H_t+\nu(f_t)\tr_\Sigma(A_t-k)-(A_t-k)(\nabla_\sigma\tau,\nu)\\
&=\sqrt{1+|df_t|_g^2}\,H_\Sigma-\nu(f_t)\tr_\Sigma k+k(\nu,\nabla_\sigma\tau)
 -A_t(\nabla_\sigma\tau,\nu)-\frac{\bar h_t(\nabla_\sigma\tau,\nabla_\sigma\tau)}{\sqrt{1+|d\tau|_\sigma^2}}\\
&=\sqrt{1+|df_t|_g^2}\,H_\Sigma-\nu(f_t)\tr_\Sigma k+k(\nu,\nabla_\sigma\tau)
 -\left\langle d\tau,d\!\left(\operatorname{arsinh}\frac{\nu(f_t)}{\sqrt{1+|d\tau|_\sigma^2}}\right)\right\rangle_\sigma .
\end{align*}
If $\tau$ is constant, then $d\tau=0$, $\tau=\bar\tau$ and \eqref{eq:wy-boundary-density} gives
\[
\begin{aligned}
H_t-g_t(X_t,\nu_t)
 &=H_\Sigma\sqrt{1+\nu(f_t)^2}-\nu(f_t)\tr_\Sigma k\\
 &\geq\sqrt{H_\Sigma^2-(\tr_\Sigma k)^2}
\end{aligned}
\]
by Cauchy--Schwarz applied to $(1,\nu(f_t))$ and $(\sqrt{H_\Sigma^2-(\tr_\Sigma k)^2},\tr_\Sigma k)$.
\end{proof}

\section{Admissible time functions for the Wang--Yau mass}\label{sec:wy-admissibility}

Let $(\Sigma^{n-1},\sigma)$ be a closed connected spacelike submanifold of codimension two in a spin spacetime $\mathcal N^{n+1}$ satisfying the dominant energy condition. Let $M\subset\mathcal N$ be a smooth compact connected spacelike hypersurface with $\partial M=\Sigma$. Let $g$ be the induced Riemannian metric on $M$ and let $k(X,Y)=\langle\nabla_X^{\mathcal N}e_0,Y\rangle$ be its second fundamental form with respect to the future unit normal $e_0$. Let $H_\Sigma$ be the mean curvature of $\Sigma$ with respect to the outward unit normal $\nu$ in $M$. We suppose that $H_\Sigma>|\tr_\Sigma k|$. Fix $\tau\in C^\infty(\Sigma)$ and let $\bar\tau=|\Sigma|_\sigma^{-1}\int_\Sigma\tau\,dA_\sigma$.

\begin{lemma}\label{lem:jang-collar-limit}
Let $V$ be an open collar of $\Sigma$ in $M$ and let $\Omega_i\subseteq M$ be smooth compact connected domains containing $V$. Suppose that $t_i\downarrow0$ and $f_i\in C^\infty(\Omega_i)$ satisfy
\[
\tr_{g+df_i\otimes df_i}\left(\frac{\Hess_g f_i}{\sqrt{1+|df_i|_g^2}}-k\right)=t_i(f_i-\bar\tau)\quad\text{on }\Omega_i,\qquad f_i|_\Sigma=\tau .
\]
Then there is a collar $U$ of $\Sigma$ with $\overline U\subset V$ such that, after passing to a subsequence, $f_i\to f$ in $C^\infty(\overline U)$ and the function $f$ satisfies
\[
\tr_{g+df\otimes df}\left(\frac{\Hess_g f}{\sqrt{1+|df|_g^2}}-k\right)=0\quad\text{on }U,\qquad f|_\Sigma=\tau .
\]
\end{lemma}

\begin{proof}
By Proposition~\ref{prop:regularized-jang-collar}\textup{(ii)}, there is a collar $U$ with $\overline U\subset V$ such that $\|f_i\|_{C^m(\overline U,g)}\leq C_m$ for every $m\geq0$ and all sufficiently large $i$. By the Arzel\'a--Ascoli theorem, a subsequence converges in $C^\infty(\overline U)$ to $f$. Letting $i\to\infty$ in \eqref{eq:regularized-jang} gives Jang's equation on $U$ and $f|_\Sigma=\tau$.
\end{proof}

Along $\Sigma$ we have $\vec H=H_\Sigma\nu-(\tr_\Sigma k)e_0$. For a limit $f$ in Lemma~\ref{lem:jang-collar-limit}, define
\begin{equation}\label{eq:wy-boundary-normal}
e'_3=\frac{\sqrt{1+|df|_g^2}\,\nu-\nu(f)e_0}{\sqrt{1+|d\tau|_\sigma^2}},\qquad e'_4=\frac{\sqrt{1+|df|_g^2}\,e_0-\nu(f)\nu}{\sqrt{1+|d\tau|_\sigma^2}} .
\end{equation}

\Needspace{4\baselineskip}
\begin{definition}\label{def:wy-admissible}
A time function $\tau\in C^\infty(\Sigma)$ is admissible if the following conditions hold.
\begin{enumerate}[label=\textup{(\roman*)},leftmargin=*]
\item The metric $\sigma+d\tau\otimes d\tau$ on $\Sigma$ has positive scalar curvature and admits an isometric embedding $\widehat\iota_\tau$ onto a star-shaped hypersurface of positive mean curvature in $\R^n$.
\item There is a smooth compact connected spacelike hypersurface $M\subset\mathcal N$ with $\partial M=\Sigma$ and $H_\Sigma>|\tr_\Sigma k|$.
\item For some sequence $f_i\to f$ as in Lemma~\ref{lem:jang-collar-limit} on this $M$, the frame \eqref{eq:wy-boundary-normal} satisfies $\mathcal H(e'_3,e'_4)>0$ on $\Sigma$ and, with $g_i=g+df_i\otimes df_i$,
\begin{equation}\label{eq:jang-limit-class}
\operatorname{dist}_{g_i}^{\Omega_i}(\Sigma,\partial\Omega_i\setminus\Sigma)\longrightarrow\infty .
\end{equation}
The distance is intrinsic to $(\Omega_i,g_i)$ and equals $+\infty$ if $\partial\Omega_i=\Sigma$.
\end{enumerate}
\end{definition}

For each embedding $\widehat\iota_\tau$ in \textup{(i)}, the map $\iota_\tau=(\tau,\widehat\iota_\tau)$ is an isometric embedding of $(\Sigma,\sigma)$ into Minkowski space $\R^{n,1}$ \cite[\S5]{AKY}.

\begin{proposition}\label{prop:classical-jang-admissibility}
Let $D\subseteq M$ be a connected relatively open set containing $\Sigma$, and let $f\in C^\infty(D)$ solve Jang's equation with $f|_\Sigma=\tau$.
\begin{itemize}[leftmargin=2em]
\item[\textup{(i)}] If $D=M$, the solutions $f_t$ of Proposition~\ref{prop:regularized-jang-collar}\textup{(i)} converge to $f$ in $C^\infty(M)$ as $t\downarrow0$.
\item[\textup{(ii)}] Suppose $(D,g+df\otimes df)$ is complete. For every collar $U$ of $\Sigma$ with $\overline U\subset D$, there are smooth compact connected domains $\Omega_i\subseteq D$ containing $\overline U$, positive numbers $t_i\downarrow0$, and smooth solutions $f_i$ on $\Omega_i$ of equation~\eqref{eq:regularized-jang} with parameter $t_i$ and $f_i=f$ on $\partial\Omega_i$, such that
\[
f_i\longrightarrow f\quad\text{in }C^\infty(\overline U),\qquad
\operatorname{dist}_{g+df_i\otimes df_i}^{\Omega_i}(\Sigma,\partial\Omega_i\setminus\Sigma)\longrightarrow\infty .
\]
\end{itemize}
\end{proposition}

\begin{proof}
Fix a smooth compact connected domain $\Omega\subseteq D$ containing a collar of $\Sigma$, an integer $m\geq0$ and $0<\alpha<1$. Define the map $F:\{u\in C^{m+2,\alpha}(\Omega):u|_{\partial\Omega}=f\}\times\R\longrightarrow C^{m,\alpha}(\Omega)$ by
\[
F(u,t)=\operatorname{div}_g\frac{\nabla^g u}{\sqrt{1+|du|_g^2}}-\tr_g k+\frac{k(\nabla^g u,\nabla^g u)}{1+|du|_g^2}-t(u-\bar\tau).
\]
Since $f$ solves Jang's equation, $F(f,0)=0$. Denote $\bar g=g+df\otimes df$. Linearizing $F$ gives 
\[
D_uF(f,0)[v]=\left.\frac{d}{ds}\right|_{s=0}F(f+sv,0)
=\operatorname{div}_g\left(\frac{\nabla^{\bar g}v}{\sqrt{1+|df|_g^2}}\right)+\frac{2k(\nabla^g f,\nabla^{\bar g}v)}{1+|df|_g^2}.
\]
where $v\in C^{m+2,\alpha}(\Omega)$ and $v|_{\partial\Omega}=0$. Hence $D_uF(f,0)$ maps $\{v\in C^{m+2,\alpha}(\Omega):v|_{\partial\Omega}=0\}$ isomorphically onto $C^{m,\alpha}(\Omega)$ \cite[Theorems~6.14 and~6.19]{GT}. By the implicit function theorem, for all sufficiently small $t>0$ there is $u_t\in C^{m+2,\alpha}(\Omega)$ with
\[
F(u_t,t)=0,\qquad u_t|_{\partial\Omega}=f,\qquad
\lim_{t\downarrow0}\|u_t-f\|_{C^{m+2,\alpha}(\Omega)}=0 .
\]

For \textup{(i)}, we take $\Omega=M$. Since $u_t|_\Sigma=f|_\Sigma=\tau$, uniqueness in Proposition~\ref{prop:regularized-jang-collar}\textup{(i)} gives $u_t=f_t$ for all sufficiently small $t>0$. Thus $f_t\to f$ in $C^{m+2,\alpha}(M)$ for every $m\geq0$.

For \textup{(ii)}, completeness of $(D,\bar g)$ and compactness of $\Sigma$ imply that $\{x\in D:\operatorname{dist}_{\bar g}^D(x,\Sigma)\leq 2i\}$ is compact \cite[Proposition~2.5.22]{BBI}. For each $i\geq1$ choose a smooth compact connected domain $\Omega_i\subseteq D$ with
\[
\overline U\cup\{x\in D:\operatorname{dist}_{\bar g}^D(x,\Sigma)\leq 2i\}\subset\operatorname{int}_D\Omega_i .
\]
Taking $\Omega=\Omega_i$ and $m=i$ in the implicit function theorem above, we may choose $t_i\downarrow0$ and solutions $f_i$ on $\Omega_i$ of equation~\eqref{eq:regularized-jang} with $f_i=f$ on $\partial\Omega_i$ and
\[
\|f_i-f\|_{C^m(\overline U,g)}\leq\|f_i-f\|_{C^i(\Omega_i,g)}\leq\frac1{2i}\qquad(0\leq m\leq i).
\]
Thus $f_i\to f$ in $C^\infty(\overline U)$, and each function $f_i$ is smooth up to $\partial\Omega_i$ by elliptic regularity. Write $g_i=g+df_i\otimes df_i$. Then for any $Z\in T\Omega_i$, the triangle inequality gives
\[
|Z|_{g_i}\geq |Z|_{\bar g}-|d(f_i-f)(Z)|\geq\left(1-\frac1{2i}\right)|Z|_{\bar g}.
\]
This implies
\[
\operatorname{dist}_{g_i}^{\Omega_i}(\Sigma,\partial\Omega_i\setminus\Sigma)
\geq\left(1-\frac1{2i}\right)\operatorname{dist}_{\bar g}^{D}(\Sigma,\partial\Omega_i\setminus\Sigma)
\geq 2i-1\longrightarrow\infty .\qedhere
\]
\end{proof}

\begin{corollary}\label{cor:wy-admissible-inclusion}
Let $3\leq n\leq7$. Suppose that $\Sigma$ and $\tau$ satisfy the general admissibility conditions of Alaee-Khuri-Yau \cite[\S5, before Theorem~5.2]{AKY}, with the generalized mean curvature in condition~(3) evaluated in the frame \eqref{eq:wy-boundary-normal} of the chosen Jang solution. Then $\tau$ is admissible in the sense of Definition~\ref{def:wy-admissible}. In dimension three, every time function admissible in the sense of Wang-Yau \cite[Definition~5.1]{WangYau} satisfies Definition~\ref{def:wy-admissible}.
\end{corollary}

\begin{proof}
Let $M$ and $f$ be the filling and Jang solution in \cite[\S5]{AKY}. Let $D$ be the component of the domain of $f$ containing $\Sigma$. If $D=M$, the graph of $f$ is compact. In the case of interior blow-up, the Jang graph has asymptotically cylindrical ends \cite[\S5, proof of Theorem~5.2]{AKY}. Thus $(D,g+df\otimes df)$ is complete. Proposition~\ref{prop:classical-jang-admissibility}\textup{(ii)} gives regularized solutions converging smoothly to $f$ on a collar of $\Sigma$ and satisfying the distance condition in Definition~\ref{def:wy-admissible}\textup{(iii)}. Their limiting frame is the frame of $f$, in which condition~(3) gives $\mathcal H(e'_3,e'_4)>0$.

When $n=3$, the curvature condition in \cite[Definition~5.1]{WangYau} gives
\begin{equation}\label{eq:wy-gauss-curvature}
(1+|d\tau|_\sigma^2)K_{\sigma+d\tau\otimes d\tau}
=K_\sigma+\frac{\det_\sigma(\Hess_\sigma\tau)}{1+|d\tau|_\sigma^2}>0 ,
\end{equation}
so $(\Sigma,\sigma+d\tau\otimes d\tau)$ embeds as a strictly convex surface in $\R^3$ \cite[Theorem~B]{WangYau}. At a maximum of $\tau$, \eqref{eq:wy-boundary-normal} gives
\[
0<\frac{\mathcal H(e'_3,e'_4)}{\sqrt{1+\nu(f)^2}}
=H_\Sigma-\frac{\nu(f)}{\sqrt{1+\nu(f)^2}}\tr_\Sigma k
\leq H_\Sigma+|\tr_\Sigma k|.
\]
Since $H_\Sigma^2-(\tr_\Sigma k)^2=|\vec H|^2>0$ and $\Sigma$ is connected, $H_\Sigma>|\tr_\Sigma k|$ throughout $\Sigma$. For the filling $M$ and smooth Jang solution $f$ in \cite[Definition~5.1]{WangYau}, condition~(3) gives $\mathcal H(e'_3,e'_4)>0$ in the frame \eqref{eq:wy-boundary-normal}. Proposition~\ref{prop:classical-jang-admissibility}\textup{(i)} with $\Omega_i=M$ now gives Definition~\ref{def:wy-admissible}\textup{(iii)}.
\end{proof}

\begin{lemma}\label{lem:jang-completion}
Let $f_i\in C^\infty(\Omega_i)$ be the solutions in Lemma~\ref{lem:jang-collar-limit}. Suppose that
\[
\operatorname{dist}^{\Omega_i}_{g+df_i\otimes df_i}(\Sigma,\partial\Omega_i\setminus\Sigma)\longrightarrow\infty .
\]
Let $F_i\in C^\infty(M)$ be a smooth extension of $f_i$. Let $g_i=g+dF_i\otimes dF_i$ and define
\[
A_i=\frac{\Hess_g F_i}{\sqrt{1+|dF_i|_g^2}},\qquad W_i=\frac{\nabla^g F_i}{\sqrt{1+|dF_i|_g^2}},\qquad g_i(X_i,\cdot)=(A_i-k)(W_i,\cdot).
\]
After passing to a subsequence, there are positive functions $w_i\in C^\infty(M)$ with the following properties.
\begin{itemize}[leftmargin=2em]
\item[\textup{(i)}] On $M$ we have
\begin{equation}\label{eq:completed-graph-compensation}
\frac{\Scal_{g_i}-2|X_i|_{g_i}^2+2\operatorname{div}_{g_i}X_i}{4}+w_i^2-|dw_i|_{g_i}\geq
\begin{cases}
\tfrac14|A_i-k|_{g_i}^2&\text{on }\Omega_i,\\
0&\text{on }M\setminus\Omega_i.
\end{cases}
\end{equation}
\item[\textup{(ii)}] We have $w_i|_\Sigma\to0$ in $C^\infty(\Sigma)$.
\end{itemize}
\end{lemma}

\begin{proof}
Let $K=1+\|\tr_g k\|_{L^\infty(M)}$ and define $w_{t_i}$ by \eqref{eq:jang-potential-definition} with $f_{t_i}=F_i$. By compactness of $M$, we can find $0<\varepsilon_i<1$ such that
\[
\frac{\Scal_{g_i}-2|X_i|_{g_i}^2+2\operatorname{div}_{g_i}X_i}{4}+w_{t_i}^2-|dw_{t_i}|_{g_i}\geq-\varepsilon_i^{-2}\qquad\text{on }M .
\]

After passing to a subsequence, we may assume that
\[
\operatorname{dist}_{g_i}^{\Omega_i}(\Sigma,\partial\Omega_i\setminus\Sigma)>2i .
\]
We can therefore choose a smooth cutoff function $\zeta_i:M\to[\varepsilon_i,i]$ such that $\zeta_i=i$ near $\Sigma$ and $\zeta_i=\varepsilon_i$ near $M\setminus\Omega_i$, with $|d\zeta_i|_{g_i}\leq1$ on $M$ \cite[proof of Corollary~3]{AzagraFerreraLopezMesasRangel}.

Set $w_i=w_{t_i}+\zeta_i^{-1}$. Then
\[
\begin{aligned}
w_i^2-|dw_i|_{g_i}
&=(w_{t_i}+\zeta_i^{-1})^2-\big|dw_{t_i}-\zeta_i^{-2}d\zeta_i\big|_{g_i}\\
&\geq w_{t_i}^2-|dw_{t_i}|_{g_i}+\zeta_i^{-2}(1-|d\zeta_i|_{g_i}).
\end{aligned}
\]
On $\Omega_i$, $F_i=f_i$ satisfies $\tr_{g_i}(A_i-k)=t_i(F_i-\bar\tau)$. The dominant energy condition gives
\[
|W_i|_g^2=\frac{|dF_i|_g^2}{1+|dF_i|_g^2}<1,\qquad J(W_i)\leq |J|_g|W_i|_g\leq |J|_g\leq\mu .
\]
Applying Lemma~\ref{lem:jang-potential} on $\Omega_i$ and using $\zeta_i=\varepsilon_i$ on $M\setminus\Omega_i$, we obtain
\[
\frac{\Scal_{g_i}-2|X_i|_{g_i}^2+2\operatorname{div}_{g_i}X_i}{4}+w_i^2-|dw_i|_{g_i}\geq
\begin{cases}
\tfrac14|A_i-k|_{g_i}^2&\text{on }\Omega_i,\\
-\varepsilon_i^{-2}+\varepsilon_i^{-2}=0&\text{on }M\setminus\Omega_i .
\end{cases}
\]
This proves \textup{(i)}. Since $F_i|_\Sigma=\tau$ and $\zeta_i|_\Sigma=i$, we have
\[
w_i|_\Sigma
=\sqrt K\,t_i^{1/3}\left(1+t_i^{1/3}\sqrt{1+(\tau-\bar\tau)^2}\right)^{1/2}+\frac1i
\longrightarrow0\qquad\text{in }C^\infty(\Sigma).\qedhere
\]
\end{proof}

\begin{lemma}\label{lem:wy-jang-boundary}
On a collar of $\Sigma$, let $f_i$ satisfy \eqref{eq:regularized-jang} with boundary value $\tau$ and parameter $t_i\geq0$. Let $(e'_{3,i},e'_{4,i})$ be the frame in \eqref{eq:wy-boundary-normal} determined by $f_i$. Write $\nu_i$ and $H_i$ for the outward unit normal and mean curvature of $\Sigma$ in the graph metric $g_i=g+df_i\otimes df_i$.
\begin{itemize}[leftmargin=2em]
\item[\textup{(i)}] On $\Sigma$ we have
\begin{equation}\label{eq:wy-collar-limit}
\sqrt{1+|d\tau|_\sigma^2}\bigl(H_i-g_i(X_i,\nu_i)\bigr)
=\mathcal H(e'_{3,i},e'_{4,i})-t_i(\tau-\bar\tau)\nu(f_i).
\end{equation}
\item[\textup{(ii)}] Suppose $f_i\to f$ as in Definition~\ref{def:wy-admissible}\textup{(iii)}, and let $w_i$ be given by Lemma~\ref{lem:jang-completion}. Then
\begin{equation}\label{eq:admissible-boundary-mean-curvature}
b_i=H_i-g_i(X_i,\nu_i)-4w_i\longrightarrow\frac{\mathcal H(e'_3,e'_4)}{\sqrt{1+|d\tau|_\sigma^2}}\qquad\text{in }C^\infty(\Sigma).
\end{equation}
In particular, we have $\lim_{i\to\infty}\min_\Sigma b_i>0$.
\end{itemize}
\end{lemma}

\begin{proof}
For \textup{(i)}, differentiating \eqref{eq:wy-boundary-normal} along $\nabla_\sigma\tau$ gives
\begin{equation}\label{eq:jang-normal-connection}
\alpha_{e'_{3,i}}(\nabla_\sigma\tau)
=-k(\nu,\nabla_\sigma\tau)
+\left\langle d\tau,d\!\left(\operatorname{arsinh}\frac{\nu(f_i)}{\sqrt{1+|d\tau|_\sigma^2}}\right)\right\rangle_\sigma .
\end{equation}
By Lemma~\ref{lem:wy-boundary-comparison}, we obtain
\[
\begin{aligned}
&\sqrt{1+|d\tau|_\sigma^2}\bigl(H_i-g_i(X_i,\nu_i)\bigr)+t_i(\tau-\bar\tau)\nu(f_i)\\
&=\sqrt{1+|df_i|_g^2}\,H_\Sigma-\nu(f_i)\tr_\Sigma k-\alpha_{e'_{3,i}}(\nabla_\sigma\tau)\\
&=\sqrt{1+|d\tau|_\sigma^2}\,\langle\vec H,e'_{3,i}\rangle-\alpha_{e'_{3,i}}(\nabla_\sigma\tau)
=\mathcal H(e'_{3,i},e'_{4,i}).
\end{aligned}
\]

For \textup{(ii)}, Lemma~\ref{lem:jang-completion}\textup{(ii)} gives $w_i|_\Sigma\to0$ in $C^\infty(\Sigma)$. Since $f_i\to f$ in $C^\infty(\overline U)$, \eqref{eq:wy-collar-limit} gives
\[
b_i=\frac{\mathcal H(e'_{3,i},e'_{4,i})-t_i(\tau-\bar\tau)\nu(f_i)}{\sqrt{1+|d\tau|_\sigma^2}}-4w_i
\longrightarrow\frac{\mathcal H(e'_3,e'_4)}{\sqrt{1+|d\tau|_\sigma^2}}\qquad\text{in }C^\infty(\Sigma).
\]
By Definition~\ref{def:wy-admissible}\textup{(iii)} and compactness of $\Sigma$,
\[
\lim_{i\to\infty}\min_\Sigma b_i
=\min_\Sigma\left(\frac{\mathcal H(e'_3,e'_4)}{\sqrt{1+|d\tau|_\sigma^2}}\right)>0 .\qedhere
\]
\end{proof}

\Needspace{13\baselineskip}
\section{Boundary value problems for the Dirac operator}\label{sec:chiral}

Let $(M^n,g)$ be a smooth compact Riemannian spin manifold with nonempty boundary.  Let $v\in C^\infty(M;\R)$ be a smooth function on $M$.

Let $\mathbb S_g$ be the complex spinor bundle of $(M,g)$ and let $\mathcal S_g=\mathbb S_g\oplus\mathbb S_g$. For $Y\in TM$, define Clifford multiplication and an involution on $\mathcal S_g$ by
\[
\gamma_g(Y)=\begin{pmatrix}0&c_g(Y)\\ c_g(Y)&0\end{pmatrix},\qquad
\Gamma=\begin{pmatrix}0&-\ii\Id\\ \ii\Id&0\end{pmatrix}.
\]
Then $\Gamma$ is parallel and self-adjoint, $\Gamma^2=\Id$ and $\Gamma\gamma_g(Y)=-\gamma_g(Y)\Gamma$.

Let $W$ be a Hermitian vector bundle over $M$ with a flat unitary connection $\nabla^W$. We define the twisted bundle
\[
\mathcal E=\mathcal S_g\otimes W
\]
with the tensor product connection $\nabla$.

We assume that the boundary of $M$ is given by $\partial M=\Sigma\sqcup N_-\sqcup N_+$, where $\Sigma\ne\varnothing$ and $N_-,N_+$ are isometric, possibly empty. Let $\sigma=g|_{T\Sigma}$. And let $\nu$ denote the outward unit normal of $\partial M$.

We identify $\mathcal E|_{N_-}$ with $\mathcal E|_{N_+}$ by a unitary bundle isomorphism covering the isometry and commuting with $\Gamma$. On $L^2(\partial M,\mathcal E|_{\partial M})$ we define
\[
\chi(t,t_-,t_+)=\bigl(\Gamma\gamma_g(\nu)t,t_+,t_-\bigr).
\]
Then $\chi^*=\chi$ and $\chi^2=\Id$. Define
\[
\begin{aligned}
H^1_\chi(M,\mathcal E)
&=\{s\in H^1(M,\mathcal E):\chi(s|_{\partial M})=s|_{\partial M}\}\\
&=\{s\in H^1(M,\mathcal E):\chi s=s\text{ on }\Sigma,\ s|_{N_-}=s|_{N_+}\}.
\end{aligned}
\]

Throughout this section, let
\[
\mathcal B:H^1(\Sigma,\mathcal E|_\Sigma)\longrightarrow L^2(\Sigma,\mathcal E|_\Sigma)
\]
be a formally self-adjoint differential operator of order at most one. We assume that there is a smooth function $q>0$ on $\Sigma$ such that
\[
(\Id+\chi)\mathcal B s=-qs\qquad\text{for all }s\in H^1(\Sigma,\mathcal E|_\Sigma)\text{ with }\chi s=s.
\]

Let $e_1,\ldots,e_n$ be a local $g$-orthonormal frame. The Dirac operator on $\mathcal E$ is given by $\mathscr{D}=\sum_{i=1}^n\gamma_g(e_i)\nabla_{e_i}$. On $\Sigma$, let $e_1,\ldots,e_{n-1}$ be a local $\sigma$-orthonormal frame. The boundary Dirac operator is given by
\[
\mathscr{D}^\Sigma
=\sum_{a=1}^{n-1}\gamma_g(\nu)\gamma_g(e_a)\nabla^\sigma_{e_a}
=\sum_{a=1}^{n-1}\gamma_g(\nu)\gamma_g(e_a)\nabla_{e_a}+\frac{H_\Sigma}{2}\Id ,
\]
where $H_\Sigma$ is the mean curvature of $\Sigma$ and $\nabla^\sigma$ is the induced connection. The boundary operators $\mathscr{D}^{N_\pm}$ are defined in the same way. Under the identification along $N_-$ and $N_+$, we assume that
\[
\gamma_g(\nu|_{N_+})=-\gamma_g(\nu|_{N_-}),\qquad
\mathscr{D}^{N_+}=-\mathscr{D}^{N_-}.
\]
Since $\nabla^\sigma\chi=0$ and $\gamma_g(\nu)\gamma_g(Y)\chi=-\chi\gamma_g(\nu)\gamma_g(Y)$ for $Y\in T\Sigma$, we have $\mathscr{D}^\Sigma\chi=-\chi\mathscr{D}^\Sigma$. Thus on $\partial M$, we have
\[
\gamma_g(\nu)\chi=-\chi\gamma_g(\nu),\qquad
\mathscr{D}^{\partial M}\chi=-\chi\mathscr{D}^{\partial M},
\quad
\mathscr{D}^{\partial M}=\mathscr{D}^\Sigma\oplus\mathscr{D}^{N_-}\oplus(-\mathscr{D}^{N_-}).
\]

\Needspace{8\baselineskip}
\begin{lemma}\label{lem:chiral-boundary-square}
Let $u>0$ be a smooth function on $\Sigma$. Let $s,t\in H^{1/2}(\Sigma,\mathcal E|_\Sigma)$ satisfy
\[
(\Id-\chi)s=(\Id-\chi)t,\qquad 2\mathcal B t=q(u-1)t .
\]
Then we have
\[
2\operatorname{Re}\int_\Sigma\langle\mathcal B s,s\rangle\,dA_\sigma
+\int_\Sigma q|s-ut|^2\,dA_\sigma
=\int_\Sigma qu(u-1)|t|^2\,dA_\sigma .
\]
\end{lemma}

\begin{proof}
Since $\chi(\Id+\chi)=\Id+\chi$, we have
\[
(\Id+\chi)\mathcal B(\Id+\chi)=-q(\Id+\chi)
\]
on smooth sections and hence, by denseness, on $H^{1/2}(\Sigma,\mathcal E|_\Sigma)$. As $(\Id+\chi)(s-t)=2(s-t)$, we obtain $(\Id+\chi)\mathcal B(s-t)=-q(s-t)$. Using the natural pairing between $H^{-1/2}$ and $H^{1/2}$ \cite[(14)]{BarBallmann}, we obtain
\begin{align*}
&2\operatorname{Re}\int_\Sigma\langle\mathcal B s,s\rangle\,dA_\sigma\\
&=\int_\Sigma\langle(\Id+\chi)\mathcal B(s-t),s-t\rangle\,dA_\sigma
+2\operatorname{Re}\int_\Sigma\langle\mathcal B t,2s-t\rangle\,dA_\sigma\\
&=-\int_\Sigma q|s-t|^2\,dA_\sigma
+\int_\Sigma q(u-1)\bigl(2\operatorname{Re}\langle t,s\rangle-|t|^2\bigr)\,dA_\sigma\\
&=\int_\Sigma qu(u-1)|t|^2\,dA_\sigma-\int_\Sigma q|s-ut|^2\,dA_\sigma .\qedhere
\end{align*}
\end{proof}

\begin{lemma}\label{lem:chiral-fredholm}
The operator
\[
\mathscr{D}+v\Gamma:H^1_\chi(M,\mathcal E)\longrightarrow L^2(M,\mathcal E)
\]
is Fredholm and satisfies $\operatorname{Ran}(\mathscr{D}+v\Gamma)^\perp=\ker(\mathscr{D}+v\Gamma)$.
\end{lemma}

\begin{proof}
The boundary operator $\mathscr{D}^{\partial M}$ is adapted to $\mathscr{D}+v\Gamma$ by \cite[(11)]{BarBallmann}. Since $\chi$ interchanges its $\lambda$ and $-\lambda$ eigenspaces, we have
\[
\{t\in H^{1/2}(\partial M,\mathcal E|_{\partial M}):\chi t=t\}
=\bigl(\ker\mathscr{D}^{\partial M}\cap\ker(\Id-\chi)\bigr)
\oplus\{t+\chi t:t\in H^{1/2}_{(-\infty,0)}(\mathscr{D}^{\partial M})\}.
\]
Thus $\chi s=s$ is elliptic by \cite[Definition~4.7 and Examples~4.20,~4.23]{BarBallmann}. Since $M$ is compact, $\mathscr{D}+v\Gamma$ is Fredholm by \cite[Theorem~5.3]{BarBallmann}. Moreover,
\[
\gamma_g(\nu)\ker(\Id-\chi)=\ker(\Id+\chi)=\ker(\Id-\chi)^\perp .
\]
Since $(v\Gamma)^*=v\Gamma$, it follows from \cite[\S4.5, Theorems~4.6 and~4.9]{BarBallmann} that $\operatorname{Ran}(\mathscr{D}+v\Gamma)^\perp=\ker(\mathscr{D}+v\Gamma)$.
\end{proof}

\Needspace{10\baselineskip}
\begin{lemma}\label{lem:chiral-boundary-problem}
Suppose that one of the following conditions holds.
\begin{enumerate}[label=\textup{(\roman*)},leftmargin=*]
\item We have $v\geq0$ on $M$.
\item For every $t\in H^1(M,\mathcal E)$ satisfying $(\mathscr{D}+v\Gamma)t=0$ on $M$ and $t|_{N_-}=t|_{N_+}$, we have
\[
\operatorname{Re}\int_\Sigma\langle\mathcal Bt,t\rangle\,dA_\sigma\geq0 .
\]
\end{enumerate}
Then for every $\varphi\in C^\infty(\Sigma,\mathcal E|_\Sigma)$ there exists $s\in C^\infty(M,\mathcal E)$ satisfying
\[
\begin{aligned}
(\mathscr{D}+v\Gamma)s&=0 &&\text{on }M,\\
s|_{N_-}&=s|_{N_+},\\
(\Id-\chi)s&=(\Id-\chi)\varphi &&\text{on }\Sigma .
\end{aligned}
\]
Moreover, if in addition we have $\mathcal B\varphi=0$ in case \textup{(ii)}, then $s|_\Sigma=\varphi$.
\end{lemma}

\begin{proof}
Let $t\in H^1_\chi(M,\mathcal E)$ satisfy $(\mathscr{D}+v\Gamma)t=0$. We have $\gamma_g(\nu)t=\Gamma t$ on $\Sigma$ and $t|_{N_-}=t|_{N_+}$. In case \textup{(i)}, Green's formula and $\mathscr{D}(\Gamma t)=-\Gamma\mathscr{D}t$ give
\[
\begin{aligned}
\frac12\int_\Sigma|t|^2\,dA_\sigma
=\frac12\operatorname{Re}\int_{\partial M}\langle\gamma_g(\nu)t,\Gamma t\rangle\,dA_g
=\operatorname{Re}\int_M\langle\mathscr{D}t,\Gamma t\rangle\,dV_g
=-\int_M v|t|^2\,dV_g\leq0 .
\end{aligned}
\]
In case \textup{(ii)}, applying Lemma~\ref{lem:chiral-boundary-square} to $(t|_\Sigma,0)$ with $u=1$, we obtain
\[
0\leq 2\operatorname{Re}\int_\Sigma\langle\mathcal Bt,t\rangle\,dA_\sigma
=-\int_\Sigma q|t|^2\,dA_\sigma\leq0 .
\]
Thus $t|_\Sigma=0$ in either case. 

Now let $\varphi\in C^\infty(\Sigma,\mathcal E|_\Sigma)$. We extend $\varphi$ to a smooth section $\widetilde\varphi\in C^\infty(M,\mathcal E)$ which is supported in a collar of $\Sigma$. By Green's formula,
\[
\langle(\mathscr{D}+v\Gamma)\widetilde\varphi,t\rangle_{L^2(M)}
=\langle\widetilde\varphi,(\mathscr{D}+v\Gamma)t\rangle_{L^2(M)}
+\int_\Sigma\langle\gamma_g(\nu)\varphi,t\rangle\,dA_\sigma=0 .
\]
By Lemma~\ref{lem:chiral-fredholm},
\[
(\mathscr{D}+v\Gamma)\widetilde\varphi
\in\ker(\mathscr{D}+v\Gamma)^\perp
=\operatorname{Ran}(\mathscr{D}+v\Gamma).
\]
Thus we can find $s$ with $s-\widetilde\varphi\in H^1_\chi(M,\mathcal E)$ and $(\mathscr{D}+v\Gamma)s=0$. Applying \cite[Theorem~4.9]{BarBallmann} to $s-\widetilde\varphi$, we obtain $s\in C^\infty(M,\mathcal E)$.

Moreover, if $\mathcal B\varphi=0$ in case \textup{(ii)}, Lemma~\ref{lem:chiral-boundary-square} with $u=1$ and $t=\varphi$ gives
\[
0\leq 2\operatorname{Re}\int_\Sigma\langle\mathcal Bs,s\rangle\,dA_\sigma
=-\int_\Sigma q|s-\varphi|^2\,dA_\sigma\leq0 .
\]
Hence $s|_\Sigma=\varphi$.
\end{proof}

\Needspace{13\baselineskip}
\section{Spin geometry on regularized Jang graphs}\label{sec:spinors}

\begin{setup}\label{setup:spinor-data}
In this section we work on a smooth compact connected spin initial data set $(M^n,g,k)$, $n\geq3$, with connected boundary $\partial M=\Sigma$. We assume the following.
\begin{itemize}[leftmargin=*]
\item[\textup{(i)}] With $\sigma=g|_{T\Sigma}$, there is an isometric embedding $\widehat\iota:(\Sigma,\sigma)\to\R^n$ onto a star-shaped hypersurface $(\widehat\Sigma,\widehat\sigma)$ of positive mean curvature and positive scalar curvature.
\item[\textup{(ii)}] There is a smooth function $b>0$ on $\Sigma$.
\item[\textup{(iii)}] A smooth symmetric two-tensor $A$ on a domain $\Omega\subseteq M$ containing a collar of $\Sigma$, a smooth vector field $X$ on $M$, and a smooth function $w>0$ on $M$ satisfy
\begin{equation}\label{eq:jang-bulk-lower-bound}
\frac{\Scal_g-2|X|_g^2+2\operatorname{div}_gX}{4}+w^2-|dw|_g\geq
\begin{cases}
\tfrac14|A-k|_g^2 & \text{on }\Omega,\\
0 & \text{on }M\setminus\Omega .
\end{cases}
\end{equation}
\end{itemize}
\end{setup}

Let $\nu_\Sigma$ and $H_\Sigma$ denote the outward unit normal and mean curvature of $\Sigma$. We identify $\Sigma$ and $\widehat\Sigma$ by $\widehat\iota$. Let $E$ be the closed exterior of $\widehat\Sigma$ in $\R^n$ and let $F:\widehat\Sigma\times[0,\infty)\to E$ be the foliation given by Lemma~\ref{lem:exterior-foliation}. We write $\widehat\Sigma_r=F(\widehat\Sigma,r)$ and $g_{\mathrm{Eucl}}=\eta^2dr^2+\widehat\sigma_r$. We denote by $\widehat\nu_r=\eta^{-1}\partial_r$, $\widehat H_r$ and $dA_r$ the outward unit normal, mean curvature and area measure of $(\widehat\Sigma_r,\widehat\sigma_r)$ in $\R^n$.

By Lemma~\ref{lem:reference-exterior}\textup{(i)}, there is a scalar-flat metric $g_b^+=(\eta u_b^+)^2dr^2+\widehat\sigma_r$ on $E$ with $u_b^+>0$ and $u_b^+(\cdot,0)=\widehat H_0/b$. For $R>0$, we define
\[
E_R=F(\widehat\Sigma\times[0,R]),\qquad
Z_R=M\sqcup E_R,\qquad \partial Z_R=\widehat\Sigma_R\sqcup\Sigma\sqcup\widehat\Sigma .
\]

Let $\mathcal S_0=\mathbb S_0\oplus\mathbb S_0$, where $\mathbb S_0$ is the complex spinor module of $\R^n$. Taking $W=\mathcal S_0^*$ with the trivial connection in Section~\ref{sec:chiral}, we work on the bundles
\[
\mathcal E|_M=\mathcal S_g\otimes\mathcal S_0^*,\qquad
\mathcal E|_{E_R}=\mathcal S_{g_b^+}\otimes\mathcal S_0^* .
\]
As in \cite{BBCH}, we identify $\mathcal E_x$ with $\operatorname{Hom}(\mathcal S_0,(\mathcal S_g)_x)$ for $x\in M$ and similarly on $E_R$. We normalize the Hermitian inner product on $\mathcal E$ so that $|s|=1$ whenever $s^*s=\Id_{\mathcal S_0}$.

On each $\widehat\Sigma_r$, $0\leq r\leq R$, the bundle isometry from $(TE,g_{\mathrm{Eucl}})$ to $(TE,g_b^+)$ is given by
\begin{equation}\label{eq:exterior-spin-isometry}
Y+c\widehat\nu_r\longmapsto Y+\frac{c}{u_b^+}\widehat\nu_r,\qquad Y\in T\widehat\Sigma_r,\quad c\in\R .
\end{equation}
Along $\Sigma$, the bundle isometry from $\widehat\iota^*(T\R^n|_{\widehat\Sigma})$ to $TM|_\Sigma$ is
\[
d\widehat\iota(Y)+c\widehat\nu_0\longmapsto Y+c\nu_\Sigma,\qquad Y\in T\Sigma .
\]
We orient $\R^n$ so that this bundle isometry preserves orientation. Since $\Sigma\cong S^{n-1}$ has a unique spin structure, we obtain isomorphisms
\[
\begin{aligned}
\mathcal S_{g_{\mathrm{Eucl}}}|_{E_R}&\longrightarrow\mathcal S_{g_b^+}|_{E_R},\\
\widehat\iota^*(\mathcal S_{g_{\mathrm{Eucl}}}|_{\widehat\Sigma})&\longrightarrow\mathcal S_g|_\Sigma .
\end{aligned}
\]

Tensoring both isomorphisms with $\Id_{\mathcal S_0^*}$, we identify $\mathcal E|_\Sigma$ with $\widehat\iota^*(\mathcal E|_{\widehat\Sigma})$. We extend $w$ by zero to a $L^\infty$ function on $E_R$, still denoted by $w$. For 
\[s=(s_-,s_+)\in H^1(Z_R,\mathcal E)=H^1(M,\mathcal E)\oplus H^1(E_R,\mathcal E),\]
we have
\[
(\mathscr{D}+w\Gamma)s=\bigl((\mathscr{D}_g+w\Gamma)s_-,\mathscr{D}_{g_b^+}s_+\bigr).
\]

\Needspace{12\baselineskip}
\subsection{The integral estimate for prescribed mean curvature}
The mean curvature of $\widehat\Sigma_r$ with respect to the outward unit normal $(\eta u_b^+)^{-1}\partial_r$ is given by
\[
H_{g_b^+}(\widehat\Sigma_r)
=\frac{\tr_{\widehat\sigma_r}(\partial_r\widehat\sigma_r)}{2\eta u_b^+}
=\frac{\widehat H_r}{u_b^+}.
\]
Let $e_1,\ldots,e_{n-1}$ be a local $\widehat\sigma_R$-orthonormal frame. The boundary Dirac operator on $\widehat\Sigma_R$ is given by
\[
\mathscr{D}^{\widehat\Sigma_R}
=\sum_{a=1}^{n-1}\gamma_{g_b^+}\!\left(\frac{\widehat\nu_R}{u_b^+}\right)
  \gamma_{g_b^+}(e_a)\nabla_{e_a}+\frac{\widehat H_R}{2u_b^+}\Id .
\]
The identification given by $\widehat\iota$ and \eqref{eq:exterior-spin-isometry} commutes with $\Gamma$, and we have
\[
\gamma_{g_b^+}\!\left(-\frac{\widehat\nu_0}{u_b^+}\right)=-\gamma_g(\nu_\Sigma),\qquad
\mathscr{D}^{\partial E_R}|_{\widehat\Sigma}=-\mathscr{D}^\Sigma .
\]
As in Section~\ref{sec:chiral}, we define $\chi_R:\mathcal E|_{\partial Z_R}\to \mathcal E|_{\partial Z_R}$ by
\[
\chi_R(t,t_-,t_+)=\left(\Gamma\gamma_{g_b^+}\!\left(\frac{\widehat\nu_R}{u_b^+}\right)t,t_+,t_-\right).
\]

\Needspace{10\baselineskip}
\begin{lemma}\label{lem:spinor-integral-identity}
For every $s=(s_-,s_+)\in H^1(Z_R,\mathcal E)$, we have
\begin{equation}\label{eq:spinor-interior-square}
\begin{aligned}
\|(\mathscr{D}+w\Gamma)s\|_{L^2(Z_R)}^2
&=\frac12\int_M\bigl(|\nabla s|^2+|\nabla s+X^\flat\otimes s|^2\bigr)\,dV_g
+\int_{E_R}|\nabla s|^2\,dV_{g_b^+}\\
&\quad+\int_M\left[\left(\frac{\Scal_g-2|X|_g^2+2\operatorname{div}_gX}{4}+w^2\right)|s|^2
+\langle\gamma_g(dw)\Gamma s,s\rangle\right]dV_g\\
&\quad-\int_\Sigma\left[\frac{g(X,\nu_\Sigma)}2|s_-|^2+w\langle\gamma_g(\nu_\Sigma)\Gamma s_-,s_-\rangle\right]dA_\sigma\\
&\quad-\operatorname{Re}\int_\Sigma\left\langle\left(\mathscr{D}^\Sigma-\frac{H_\Sigma}{2}\right)s_-,s_-\right\rangle dA_\sigma\\
&\quad-\operatorname{Re}\int_{\widehat\Sigma}\left\langle\left(-\mathscr{D}^\Sigma+\frac b2\right)s_+,s_+\right\rangle dA_{\widehat\sigma}\\
&\quad-\operatorname{Re}\int_{\widehat\Sigma_R}\left\langle\left(\mathscr{D}^{\widehat\Sigma_R}-\frac{\widehat H_R}{2u_b^+}\right)s_+,s_+\right\rangle dA_R .
\end{aligned}
\end{equation}
\end{lemma}

\begin{proof}
Let $e_1,\ldots,e_{n-1}$ be a local $\sigma$-orthonormal frame on $\Sigma$. We have
\[
\gamma_g(\nu_\Sigma)\mathscr{D} s+\nabla_{\nu_\Sigma}s
=\sum_{a=1}^{n-1}\gamma_g(\nu_\Sigma)\gamma_g(e_a)\nabla_{e_a}s
=\left(\mathscr{D}^\Sigma-\frac{H_\Sigma}{2}\right)s .
\]
The mean curvatures of $\Sigma$ and $\widehat\Sigma$ with respect to the outward unit normals of $M$ and $E_R$ are $H_\Sigma$ and $-b$, respectively. By denseness and the pairing between $H^{-1/2}$ and $H^{1/2}$, we apply the integrated Weitzenb\"ock formula on $H^1$ sections. Since $\Scal_{g_b^+}=0$, we obtain
\begin{equation}\label{eq:spinor-weitzenbock}
\begin{aligned}
&\|\mathscr{D} s\|_{L^2(Z_R)}^2-\|\nabla s\|_{L^2(Z_R)}^2-\frac14\int_M\Scal_g|s|^2\,dV_g\\
&=-\operatorname{Re}\int_\Sigma\left\langle\left(\mathscr{D}^\Sigma-\frac{H_\Sigma}{2}\right)s_-,s_-\right\rangle dA_\sigma
-\operatorname{Re}\int_{\widehat\Sigma}\left\langle\left(-\mathscr{D}^\Sigma+\frac b2\right)s_+,s_+\right\rangle dA_{\widehat\sigma}\\
&\quad-\operatorname{Re}\int_{\widehat\Sigma_R}\left\langle\left(\mathscr{D}^{\widehat\Sigma_R}-\frac{\widehat H_R}{2u_b^+}\right)s_+,s_+\right\rangle dA_R .
\end{aligned}
\end{equation}

Let $e_1,\ldots,e_n$ be a local $g$-orthonormal frame on $M$. Since $\nabla\Gamma=0$ and $\gamma_g(e_i)\Gamma=-\Gamma\gamma_g(e_i)$, we have
\[
\mathscr{D}(w\Gamma s)
=\gamma_g(dw)\Gamma s+w\sum_{i=1}^n\gamma_g(e_i)\Gamma\nabla_{e_i}s
=\gamma_g(dw)\Gamma s-w\Gamma\mathscr{D} s .
\]
Using Green's formula on $M$, we obtain
\begin{equation}\label{eq:spinor-potential}
\begin{aligned}
&\|(\mathscr{D}+w\Gamma)s\|_{L^2(Z_R)}^2-\|\mathscr{D} s\|_{L^2(Z_R)}^2-\int_M w^2|s|^2\,dV_g\\
&=2\operatorname{Re}\int_M\langle\mathscr{D} s,w\Gamma s\rangle\,dV_g\\
&=\operatorname{Re}\int_M\langle\mathscr{D}(w\Gamma s)+w\Gamma\mathscr{D} s,s\rangle\,dV_g
+\operatorname{Re}\int_\Sigma w\langle\gamma_g(\nu_\Sigma)s,\Gamma s\rangle\,dA_\sigma\\
&=\int_M\langle\gamma_g(dw)\Gamma s,s\rangle\,dV_g
-\int_\Sigma w\langle\gamma_g(\nu_\Sigma)\Gamma s,s\rangle\,dA_\sigma .
\end{aligned}
\end{equation}
Since $2\operatorname{Re}\langle\nabla_{e_i}s,s\rangle=e_i(|s|^2)$,
\[
\begin{aligned}
|\nabla s+X^\flat\otimes s|^2
&=\sum_{i=1}^n\big|\nabla_{e_i}s+g(X,e_i)s\big|^2\\
&=|\nabla s|^2+2\sum_{i=1}^n g(X,e_i)\operatorname{Re}\langle\nabla_{e_i}s,s\rangle
+\sum_{i=1}^n g(X,e_i)^2|s|^2\\
&=|\nabla s|^2+X(|s|^2)+|X|_g^2|s|^2 .
\end{aligned}
\]
The completing square above was also used in \cite{Raulot2026}.
The divergence theorem gives
\[
\int_\Sigma g(X,\nu_\Sigma)|s|^2\,dA_\sigma
=\int_M\operatorname{div}_g(|s|^2X)\,dV_g
=\int_M\bigl(X(|s|^2)+(\operatorname{div}_g X)|s|^2\bigr)\,dV_g .
\]
Consequently,
\begin{equation}\label{eq:spinor-gradient-square}
\begin{aligned}
\frac12\int_M|\nabla s|^2\,dV_g
&=\frac12\int_M|\nabla s+X^\flat\otimes s|^2\,dV_g
-\frac12\int_M\bigl(X(|s|^2)+|X|_g^2|s|^2\bigr)\,dV_g\\
&=\frac12\int_M|\nabla s+X^\flat\otimes s|^2\,dV_g
+\frac12\int_M(\operatorname{div}_g X-|X|_g^2)|s|^2\,dV_g\\
&\quad-\frac12\int_\Sigma g(X,\nu_\Sigma)|s|^2\,dA_\sigma .
\end{aligned}
\end{equation}
Putting \eqref{eq:spinor-potential}, \eqref{eq:spinor-gradient-square} and \eqref{eq:spinor-weitzenbock} together gives \eqref{eq:spinor-interior-square}.
\end{proof}

\Needspace{12\baselineskip}
Let $\varphi$ be a parallel section of $\mathcal S_{g_{\mathrm{Eucl}}}\otimes\mathcal S_0^*$ on $\R^n$. By the bundle isometry \eqref{eq:exterior-spin-isometry}, we can regard $\varphi$ as a section of $\mathcal E$ on $E_R$.

\begin{proposition}\label{prop:prescribed-curvature-estimate}
For each $R>0$ there exists $s\in H^1(Z_R,\mathcal E)$ satisfying
\[
(\mathscr{D}+w\Gamma)s=0\quad\text{on }Z_R,\qquad
(\Id-\chi_R)(s|_{\partial Z_R})=(\Id-\chi_R)(\varphi|_{\widehat\Sigma_R},0,0).
\]
Moreover, every such $s$ satisfies
\begin{equation}\label{eq:prescribed-curvature-estimate}
\begin{aligned}
&\int_M\bigl(|\nabla s|^2+|\nabla s+X^\flat\otimes s|^2\bigr)\,dV_g
+\frac12\int_\Omega|A-k|_g^2|s|^2\,dV_g\\
&\quad+2\int_{E_R}|\nabla s|^2\,dV_{g_b^+}
+\int_{\widehat\Sigma_R}\frac{\widehat H_R}{u_b^+}|s-u_b^+\varphi|^2\,dA_R\\
&\leq\int_\Sigma\bigl(b-H_\Sigma+g(X,\nu_\Sigma)+2w\bigr)|s|^2\,dA_\sigma
+|\varphi|^2\int_{\widehat\Sigma_R}\widehat H_R(u_b^+-1)\,dA_R .
\end{aligned}
\end{equation}
\end{proposition}

\begin{proof}
\looseness=-1 Since $w\geq0$ on $Z_R$, Lemma~\ref{lem:chiral-boundary-problem}\textup{(i)} with $v=w$, $N_-=\Sigma$ and $N_+=\widehat\Sigma$ gives the existence of $s$.

On $\Sigma\sqcup\widehat\Sigma$ we have $\chi_R s=s$, so $s_-|_\Sigma=s_+|_{\widehat\Sigma}$. Hence
\[
\begin{aligned}
&-\operatorname{Re}\int_\Sigma\left\langle\left(\mathscr{D}^\Sigma-\frac{H_\Sigma}{2}\right)s_-,s_-\right\rangle dA_\sigma
-\operatorname{Re}\int_{\widehat\Sigma}\left\langle\left(-\mathscr{D}^\Sigma+\frac b2\right)s_+,s_+\right\rangle dA_{\widehat\sigma}\\
&=\frac12\int_\Sigma(H_\Sigma-b)|s_-|^2\,dA_\sigma .
\end{aligned}
\]
Using $\gamma_g(dw)\Gamma\geq-|dw|_g\Id$ and $\gamma_g(\nu_\Sigma)\Gamma\leq\Id$ in Lemma~\ref{lem:spinor-integral-identity}, we obtain from \eqref{eq:jang-bulk-lower-bound}
\begin{equation}\label{eq:prescribed-interior-estimate}
\begin{aligned}
&\int_M\bigl(|\nabla s|^2+|\nabla s+X^\flat\otimes s|^2\bigr)\,dV_g
+\frac12\int_\Omega|A-k|_g^2|s|^2\,dV_g+2\int_{E_R}|\nabla s|^2\,dV_{g_b^+}\\
&\quad-\int_\Sigma\bigl(b-H_\Sigma+g(X,\nu_\Sigma)+2w\bigr)|s|^2\,dA_\sigma\\
&\leq 2\operatorname{Re}\int_{\widehat\Sigma_R}
\left\langle\left(\mathscr{D}^{\widehat\Sigma_R}-\frac{\widehat H_R}{2u_b^+}\right)s,s\right\rangle dA_R .
\end{aligned}
\end{equation}
On $\widehat\Sigma_R$ we have $(\Id-\chi_R)s=(\Id-\chi_R)\varphi$ and $\mathscr{D}^{\widehat\Sigma_R}\chi_R=-\chi_R\mathscr{D}^{\widehat\Sigma_R}$. By the spinorial Gauss formula in $\R^n$,
\[
2\left(\mathscr{D}^{\widehat\Sigma_R}-\frac{\widehat H_R}{2u_b^+}\right)\varphi
=\widehat H_R\varphi-\frac{\widehat H_R}{u_b^+}\varphi
=\frac{\widehat H_R}{u_b^+}(u_b^+-1)\varphi .
\]
Applying Lemma~\ref{lem:chiral-boundary-square} with $t=\varphi$, $q=\widehat H_R/u_b^+$ and $u=u_b^+$, we obtain
\begin{equation}\label{eq:prescribed-boundary-identity}
\begin{aligned}
&2\operatorname{Re}\int_{\widehat\Sigma_R}
\left\langle\left(\mathscr{D}^{\widehat\Sigma_R}-\frac{\widehat H_R}{2u_b^+}\right)s,s\right\rangle dA_R\\
&=\int_{\widehat\Sigma_R}\frac{\widehat H_R}{u_b^+}
\bigl(u_b^+(u_b^+-1)|\varphi|^2-|s-u_b^+\varphi|^2\bigr)\,dA_R\\
&=|\varphi|^2\int_{\widehat\Sigma_R}\widehat H_R(u_b^+-1)\,dA_R
-\int_{\widehat\Sigma_R}\frac{\widehat H_R}{u_b^+}|s-u_b^+\varphi|^2\,dA_R .
\end{aligned}
\end{equation}
Putting \eqref{eq:prescribed-interior-estimate} and \eqref{eq:prescribed-boundary-identity} together gives \eqref{eq:prescribed-curvature-estimate}.
\end{proof}

\Needspace{12\baselineskip}
\begin{corollary}\label{cor:spinor-boundary-normalization}
Suppose that $b+2w\leq H_\Sigma-g(X,\nu_\Sigma)$ on $\Sigma$.
\begin{enumerate}[label=\textup{(\roman*)},leftmargin=*]
\item We have
\begin{equation}\label{eq:graph-spinor-estimate}
0\leq\frac12\int_0^\infty\!\int_{\widehat\Sigma_r}
\eta\Scal_{\widehat\sigma_r}\frac{(u_b^+-1)^2}{u_b^+}\,dA_r\,dr
\leq\int_\Sigma(\widehat H_0-b)\,dA_\sigma .
\end{equation}
\smallskip
\item For each smooth $\psi\geq0$ on $\Sigma$ with $\int_\Sigma\psi\,dA_\sigma=1$, there is a section $s\in H^1(M,\mathcal S_g\otimes\mathcal S_0^*)$ satisfying $(\mathscr{D}+w\Gamma)s=0$ on $M$, $\int_\Sigma\psi s^*s\,dA_\sigma=\Id_{\mathcal S_0}$, and 
\begin{equation}\label{eq:patch-interior-energy}
\begin{aligned}
\int_M\bigl(|\nabla s|^2+|\nabla s+X^\flat\otimes s|^2\bigr)\,dV_g
+\frac12\int_\Omega|A-k|_g^2|s|^2\,dV_g
\leq\int_\Sigma(\widehat H_0-b)\,dA_\sigma.
\end{aligned}
\end{equation}
\end{enumerate}
\end{corollary}

\begin{proof}
For each smooth $b>0$, Lemma~\ref{lem:reference-exterior}\textup{(i)} gives $\Scal_{g_b^+}=0$ and $\widehat H_0/u_b^+(\cdot,0)=b$. Applying \cite[Proposition~3, (11)]{EMW} with $\eta u_b^+$ in place of $u$, we obtain
\begin{equation}\label{eq:exterior-dissipation}
\begin{aligned}
&\int_{\widehat\Sigma_R}\widehat H_R(u_b^+-1)\,dA_R\\
&=\int_{\widehat\Sigma_R}\widehat H_R\bigl(1-(u_b^+)^{-1}\bigr)\,dA_R
+\int_{\widehat\Sigma_R}\widehat H_R\frac{(u_b^+-1)^2}{u_b^+}\,dA_R\\
&=\int_\Sigma(\widehat H_0-b)\,dA_\sigma
-\frac12\int_0^R\!\int_{\widehat\Sigma_r}\eta\Scal_{\widehat\sigma_r}\frac{(u_b^+-1)^2}{u_b^+}\,dA_r\,dr\\
&\quad+\int_{\widehat\Sigma_R}\widehat H_R\frac{(u_b^+-1)^2}{u_b^+}\,dA_R .
\end{aligned}
\end{equation}

We first prove \textup{(i)}. To that end, we take $\varphi=\Id$ in Proposition~\ref{prop:prescribed-curvature-estimate}. Since $b+2w\leq H_\Sigma-g(X,\nu_\Sigma)$, \eqref{eq:prescribed-curvature-estimate} gives
\[
\begin{aligned}
0&\leq\int_{\widehat\Sigma_R}\frac{\widehat H_R}{u_b^+}|s-u_b^+\varphi|^2\,dA_R\\
&\leq\int_\Sigma\bigl(b-H_\Sigma+g(X,\nu_\Sigma)+2w\bigr)|s|^2\,dA_\sigma
+\int_{\widehat\Sigma_R}\widehat H_R(u_b^+-1)\,dA_R\\
&\leq\int_{\widehat\Sigma_R}\widehat H_R(u_b^+-1)\,dA_R .
\end{aligned}
\]
Hence by \eqref{eq:exterior-dissipation} and Lemma~\ref{lem:reference-exterior}\textup{(i)},
\[
\begin{aligned}
0&\leq\frac12\int_0^R\!\int_{\widehat\Sigma_r}\eta\Scal_{\widehat\sigma_r}
\frac{(u_b^+-1)^2}{u_b^+}\,dA_r\,dr\\
&\leq\frac12\int_0^R\!\int_{\widehat\Sigma_r}\eta\Scal_{\widehat\sigma_r}
\frac{(u_b^+-1)^2}{u_b^+}\,dA_r\,dr
+\int_{\widehat\Sigma_R}\widehat H_R(u_b^+-1)\,dA_R\\
&=\int_\Sigma(\widehat H_0-b)\,dA_\sigma
+\int_{\widehat\Sigma_R}\widehat H_R\frac{(u_b^+-1)^2}{u_b^+}\,dA_R\\
&\longrightarrow\int_\Sigma(\widehat H_0-b)\,dA_\sigma
\end{aligned}
\]
as $R\to\infty$. Monotone convergence then gives \eqref{eq:graph-spinor-estimate}.

We now prove \textup{(ii)}. Define $\beta=b+\psi\int_\Sigma(\widehat H_0-b)\,dA_\sigma$. Then we have  $\beta\geq b>0$ by \textup{(i)} and $\int_\Sigma(\widehat H_0-\beta)\,dA_\sigma=0$. We can choose $R>0$ such that
\[
\int_{\widehat\Sigma_R}\widehat H_R(u_\beta^+-1)\,dA_R\leq0 .
\]
Indeed, otherwise \eqref{eq:exterior-dissipation} and Lemma~\ref{lem:reference-exterior}\textup{(i)} would give
\[
0\leq\frac12\int_0^R\!\int_{\widehat\Sigma_r}\eta\Scal_{\widehat\sigma_r}
\frac{(u_\beta^+-1)^2}{u_\beta^+}\,dA_r\,dr
<\int_{\widehat\Sigma_R}\widehat H_R\frac{(u_\beta^+-1)^2}{u_\beta^+}\,dA_R
\longrightarrow0
\]
as $R\to\infty$. By monotone convergence, $u_\beta^+\equiv1$, a contradiction.

By Proposition~\ref{prop:prescribed-curvature-estimate}, for each $T\in\operatorname{End}(\mathcal S_0)$ we can find $s=(s_-,s_+)\in H^1(Z_R,\mathcal E)$ such that
\[
(\mathscr{D}_g+w\Gamma)s_-=0\quad\text{on }M,\qquad
\mathscr{D}_{g_\beta^+}s_+=0\quad\text{on }E_R,
\]
and $(\Id-\chi_R)(s|_{\partial Z_R})=(\Id-\chi_R)(T,0,0)$.
Since $b+2w\leq H_\Sigma-g(X,\nu_\Sigma)$, every such $s$ satisfies
\begin{equation}\label{eq:chiral-normalization}
\begin{aligned}
&\int_M\bigl(|\nabla s|^2+|\nabla s+X^\flat\otimes s|^2\bigr)\,dV_g
+\frac12\int_\Omega|A-k|_g^2|s|^2\,dV_g\\
&\quad+2\int_{E_R}|\nabla s|^2\,dV_{g_\beta^+}
+\int_{\widehat\Sigma_R}\frac{\widehat H_R}{u_\beta^+}|s-u_\beta^+T|^2\,dA_R\\
&\leq\int_\Sigma\bigl(\beta-H_\Sigma+g(X,\nu_\Sigma)+2w\bigr)|s|^2\,dA_\sigma
+|T|^2\int_{\widehat\Sigma_R}\widehat H_R(u_\beta^+-1)\,dA_R\\
&\leq\int_\Sigma(\beta-b)|s|^2\,dA_\sigma\\
&=\int_\Sigma(\widehat H_0-b)\,dA_\sigma\int_\Sigma\psi|s|^2\,dA_\sigma .
\end{aligned}
\end{equation}

Fix a section $s$ given by taking $T=\Id$ above. We consider the endomorphism $G=\int_\Sigma\psi s^*s\,dA_\sigma$ on $\mathcal S_0$. If $G$ were singular, we could find a nonzero $P\in\operatorname{End}(\mathcal S_0)$ with $GP=0$. Since $(\mathscr{D}+w\Gamma)(sP)=((\mathscr{D}+w\Gamma)s)P=0$ and $(\Id-\chi_R)((sP)|_{\partial Z_R})=(\Id-\chi_R)(P,0,0)$, using \eqref{eq:chiral-normalization} we have
\[
\begin{aligned}
0&\leq 2\int_{E_R}|\nabla(sP)|^2\,dV_{g_\beta^+}
+\int_{\widehat\Sigma_R}\frac{\widehat H_R}{u_\beta^+}|sP-u_\beta^+P|^2\,dA_R\\
&\leq\int_\Sigma(\beta-b)|sP|^2\,dA_\sigma\\
&=\frac{\tr(P^*GP)}{\dim\mathcal S_0}\int_\Sigma(\widehat H_0-b)\,dA_\sigma\\
&=0.
\end{aligned}
\]
Thus $|sP|$ is constant on $E_R$ and $\int_\Sigma\psi|sP|^2\,dA_\sigma=\tr(P^*GP)/\dim\mathcal S_0=0$. Hence $sP=0$ on $E_R$ as $s_-|_\Sigma=s_+|_{\widehat\Sigma}$. Since we also have $sP=u_\beta^+P$ on $\widehat\Sigma_R$, we obtain $P=0$, a contradiction. Hence $G$ is positive definite.

Taking $P=G^{-1/2}$, we obtain
\[
\int_\Sigma\psi(sP)^*(sP)\,dA_\sigma=G^{-1/2}GG^{-1/2}=\Id_{\mathcal S_0}.
\]
Under our normalization of the Hermitian inner product, $\int_\Sigma\psi|sP|^2\,dA_\sigma=1$. Now \eqref{eq:chiral-normalization} gives \eqref{eq:patch-interior-energy} for $(sP)|_M$.
\end{proof}

\Needspace{12\baselineskip}
\subsection{Compactness and boundary rigidity}

Let $(M_i,g_i,k_i)$ be a sequence of spin initial data sets satisfying Set-up~\ref{setup:spinor-data}. Let $\nu_i$ and $H_i$ denote the outward unit normal and mean curvature of $\Sigma_i$ in $(M_i,g_i)$. Throughout this subsection we assume that
\[
0<b_i\le H_i-g_i(X_i,\nu_i)-2w_i\quad\text{on }\Sigma_i,\qquad
\int_{\Sigma_i}(\widehat H_{0,i}-b_i)\,dA_{\sigma_i}\longrightarrow0 .
\]

\begin{lemma}\label{lem:limit-exterior-dissipation}
Suppose that $\widehat\iota_i(\Sigma_i)=\widehat\Sigma$ for all $i$ and that $b_i\circ\widehat\iota_i^{-1}$ converges to some positive function $b>0$ in $C^\infty(\widehat\Sigma)$. Then $b=\widehat H_0$.
\end{lemma}

\begin{proof}
We identify $\Sigma_i$ with $\widehat\Sigma$ by $\widehat\iota_i$. For every $R>0$, Lemma~\ref{lem:reference-exterior}\textup{(ii)} and Corollary~\ref{cor:spinor-boundary-normalization}\textup{(i)} give
\[
\begin{aligned}
0\leq\frac12\int_0^R\!\int_{\widehat\Sigma_r}\eta\Scal_{\widehat\sigma_r}
\frac{(u_b^+-1)^2}{u_b^+}\,dA_r\,dr
&=\lim_{i\to\infty}\frac12\int_0^R\!\int_{\widehat\Sigma_r}\eta\Scal_{\widehat\sigma_r}
\frac{(u_{b_i}^+-1)^2}{u_{b_i}^+}\,dA_r\,dr\\
&\leq\lim_{i\to\infty}\int_{\Sigma_i}(\widehat H_{0,i}-b_i)\,dA_{\sigma_i}\\
&=0.
\end{aligned}
\]
Since $\eta\Scal_{\widehat\sigma_r}>0$, we have $u_b^+\equiv1$ and hence $b=\widehat H_0$.
\end{proof}

Let $D$ be a smooth compact connected $n$-manifold with nonempty boundary. Suppose that there are smooth embeddings $\Phi_i:D\to M_i$ such that
\[
\Phi_i^*g_i\longrightarrow\bar g\qquad\text{in }C^1(D),
\]
where $\bar g$ is a $C^2$ Riemannian metric on $D$. Since $H^1(D;\mathbb Z_2)$ is finite, after passing to a subsequence we may assume that the induced orientations and spin structures on $D$ are independent of $i$.

\begin{lemma}\label{lem:spinor-compactness}
Let $\psi_i\geq0$ be smooth functions on $\Sigma_i$ supported in $\Phi_i(\partial D)\cap\Sigma_i$ such that $\sup_i\|\psi_i\|_\infty<\infty$ and $\int_{\Sigma_i}\psi_i\,dA_{\sigma_i}=1$. Let $s_i\in H^1(M_i,\mathcal S_{g_i}\otimes\mathcal S_0^*)$ be a sequence satisfying
\[
\int_{\Sigma_i}\psi_i s_i^*s_i\,dA_{\sigma_i}\longrightarrow\Id_{\mathcal S_0},
\qquad
\int_{\Phi_i(D)}|\nabla^{g_i}s_i|^2\,dV_{g_i}\longrightarrow0 .
\]
Then the following hold.
\begin{itemize}[leftmargin=*]
\item[\textup{(i)}] After passing to a subsequence, $\Phi_i^*s_i\to s$ strongly in $L^2(D)$ and $(\Phi_i^*s_i)|_{\partial D}\to s|_{\partial D}$ strongly in $L^2(\partial D)$. The limit satisfies
\[
\nabla^{\bar g}s=0,\qquad s^*s=\Id_{\mathcal S_0}.
\]
\item[\textup{(ii)}] Let $T_i$ be continuous tensor fields on $\Phi_i(D)$ such that $\Phi_i^*T_i\to T$ uniformly on $D$. If
\[
\int_{\Phi_i(D)}|T_i|_{g_i}^2|s_i|^2\,dV_{g_i}\longrightarrow0 ,
\]
then $T=0$.
\end{itemize}
\end{lemma}

\begin{proof}
For \textup{(i)}, we have $\int_{\Sigma_i}\psi_i|s_i|^2\,dA_{\sigma_i}\to1$ under our normalization of the Hermitian inner product. Since $\int_{\Sigma_i}\psi_i\,dA_{\sigma_i}=1$, we have
\[
\begin{aligned}
&\frac{1}{\operatorname{vol}_{g_i}(\Phi_i(D))}\int_{\Phi_i(D)}|s_i|\,dV_{g_i}\\
&=\left(\int_{\Sigma_i}\psi_i
\left(\frac{1}{\operatorname{vol}_{g_i}(\Phi_i(D))}\int_{\Phi_i(D)}|s_i|\,dV_{g_i}\right)^2dA_{\sigma_i}\right)^{1/2}\\
&\leq\left\||s_i|-\frac{1}{\operatorname{vol}_{g_i}(\Phi_i(D))}\int_{\Phi_i(D)}|s_i|\,dV_{g_i}\right\|_{L^2(\Sigma_i,\psi_i\,dA_{\sigma_i})}
+\left(\int_{\Sigma_i}\psi_i|s_i|^2\,dA_{\sigma_i}\right)^{1/2}\\
&\leq C\left\||s_i|-\frac{1}{\operatorname{vol}_{g_i}(\Phi_i(D))}\int_{\Phi_i(D)}|s_i|\,dV_{g_i}\right\|_{L^2(\Phi_i(\partial D),g_i)}+C\\
&\leq C\left\||s_i|-\frac{1}{\operatorname{vol}_{g_i}(\Phi_i(D))}\int_{\Phi_i(D)}|s_i|\,dV_{g_i}\right\|_{H^1(\Phi_i(D),g_i)}+C\\
&\leq C\|d|s_i|\|_{L^2(\Phi_i(D),g_i)}+C
\end{aligned}
\]
by the Sobolev trace and the Poincar\'e inequalities. Here $C$ is independent of $i$ since $\Phi_i^*g_i\to\bar g$ in $C^1(D)$ and $\sup_i\|\psi_i\|_\infty<\infty$. Hence by the Poincar\'e and Kato inequalities, we have
\[
\begin{aligned}
&\|s_i\|_{L^2(\Phi_i(D),g_i)}\\
&\leq\left\||s_i|-\frac{1}{\operatorname{vol}_{g_i}(\Phi_i(D))}\int_{\Phi_i(D)}|s_i|\,dV_{g_i}\right\|_{L^2(\Phi_i(D),g_i)}
+\frac{1}{\operatorname{vol}_{g_i}(\Phi_i(D))^{1/2}}\int_{\Phi_i(D)}|s_i|\,dV_{g_i}\\
&\leq C\|d|s_i|\|_{L^2(\Phi_i(D),g_i)}+C\leq C\|\nabla^{g_i}s_i\|_{L^2(\Phi_i(D),g_i)}+C\\
&\leq C .
\end{aligned}
\]
Since $\Phi_i^*g_i\to\bar g$ in $C^1(D)$, this implies
\[
\|\Phi_i^*s_i\|_{H^1(D,\bar g)}
\leq C\bigl(\|\nabla^{g_i}s_i\|_{L^2(\Phi_i(D),g_i)}+\|s_i\|_{L^2(\Phi_i(D),g_i)}\bigr)\leq C .
\]
After passing to a subsequence, $\Phi_i^*s_i$ converges weakly in $H^1(D)$ to a section $s$ with $\nabla^{\bar g}s=0$. By Rellich's theorem and compactness of the trace operator, $\Phi_i^*s_i\to s$ in $L^2(D)$ and $(\Phi_i^*s_i)|_{\partial D}\to s|_{\partial D}$ in $L^2(\partial D)$.
Since $s^*s$ is constant, we have
\[
\begin{aligned}
|\Id-s^*s|
&\leq\left|\Id-\int_{\Sigma_i}\psi_i s_i^*s_i\,dA_{\sigma_i}\right|
+\left|\int_{\Sigma_i}\psi_i(s_i^*s_i-s^*s)\,dA_{\sigma_i}\right|\\
&\leq\left|\Id-\int_{\Sigma_i}\psi_i s_i^*s_i\,dA_{\sigma_i}\right|
+C\|(\Phi_i^*s_i)^*(\Phi_i^*s_i)-s^*s\|_{L^1(\partial D,\bar g)}\\
&\longrightarrow0 .
\end{aligned}
\]
Hence $s^*s=\Id$.

For \textup{(ii)}, since $\Phi_i^*T_i\to T$ uniformly on $D$, $\Phi_i^*s_i\to s$ strongly in $L^2(D)$ and $|s|=1$, we obtain
\[
\int_D|T|_{\bar g}^2\,dV_{\bar g}
=\lim_{i\to\infty}\int_{\Phi_i(D)}|T_i|_{g_i}^2|s_i|^2\,dV_{g_i}=0 .\qedhere
\]
\end{proof}

\begin{corollary}\label{cor:local-graph-bound}
Let $\psi_i\geq0$ be smooth functions on $\Sigma_i$ supported in $\Phi_i(\partial D)\cap\Sigma_i$ such that $\sup_i\|\psi_i\|_\infty<\infty$ and $\int_{\Sigma_i}\psi_i\,dA_{\sigma_i}=1$. Then the following hold.
\begin{itemize}[leftmargin=*]
\item[\textup{(i)}] The metric $\bar g$ is flat.
\item[\textup{(ii)}] If $\Phi_i^*X_i^\flat$ converges uniformly on $D$, then its limit is zero.
\item[\textup{(iii)}] If $\Phi_i(D)\subseteq\Omega_i$ and $\Phi_i^*(A_i-k_i)$ converges uniformly on $D$, then its limit is zero.
\end{itemize}
\end{corollary}

\begin{proof}
By Corollary~\ref{cor:spinor-boundary-normalization}\textup{(ii)} we can find sections $s_i$ satisfying $\int_{\Sigma_i}\psi_i s_i^*s_i\,dA_{\sigma_i}=\Id_{\mathcal S_0}$ and
\[
\begin{aligned}
&\int_{M_i}\bigl(|\nabla s_i|^2+\tfrac12|X_i^\flat|_{g_i}^2|s_i|^2\bigr)\,dV_{g_i}
+\int_{\Omega_i}|A_i-k_i|_{g_i}^2|s_i|^2\,dV_{g_i}\\
&=\int_{M_i}\bigl(|\nabla s_i|^2+\tfrac12|(\nabla s_i+X_i^\flat\otimes s_i)-\nabla s_i|^2\bigr)\,dV_{g_i}
+\int_{\Omega_i}|A_i-k_i|_{g_i}^2|s_i|^2\,dV_{g_i}\\
&\leq 2\int_{M_i}\bigl(|\nabla s_i|^2+|\nabla s_i+X_i^\flat\otimes s_i|^2\bigr)\,dV_{g_i}
+\int_{\Omega_i}|A_i-k_i|_{g_i}^2|s_i|^2\,dV_{g_i}\\
&\leq 2\int_{\Sigma_i}(\widehat H_{0,i}-b_i)\,dA_{\sigma_i}\\
&\longrightarrow0 .
\end{aligned}
\]
By Lemma~\ref{lem:spinor-compactness}\textup{(i)}, there is a section $s$ on $D$ with $\nabla^{\bar g}s=0$ and $s^*s=\Id_{\mathcal S_0}$. Let $\xi_1,\ldots,\xi_m$ be an orthonormal basis of $\mathcal S_0$. Then $s(\xi_1),\ldots,s(\xi_m)$ form a parallel orthonormal frame of $\mathcal S_{\bar g}$. Hence $\bar g$ is flat.

Assertions \textup{(ii)} and \textup{(iii)} follow from Lemma~\ref{lem:spinor-compactness}\textup{(ii)} with $T_i=X_i^\flat$ and $T_i=A_i-k_i$, respectively.
\end{proof}

\begin{proposition}\label{prop:collar-rigidity}
Suppose that $D=\Sigma\times[0,d]$ for some $d>0$ and $\Phi_i^{-1}(\Sigma_i)=\Sigma\times\{0\}$. Assume that
\[
\widehat\iota_i\circ(\Phi_i|_\Sigma)=\widehat\iota,\qquad
b_i\circ(\Phi_i|_\Sigma)\longrightarrow b>0\qquad\text{in }C^\infty(\Sigma).
\]
Then $b=\widehat H_0$ and the bundle isometry
\[
J(Y+c\nu_{\bar g})=d\widehat\iota(Y)+c\widehat\nu_0,\qquad Y\in T\Sigma,\quad c\in\R ,
\]
is parallel along $\Sigma$, where $\nu_{\bar g}$ is the outward unit normal for $\bar g$.
\end{proposition}

\begin{proof}
Since $\Sigma$ is closed and $\Sigma_i$ is connected, $\Phi_i|_\Sigma$ is a diffeomorphism onto $\Sigma_i$. As $\widehat\iota_i\circ(\Phi_i|_\Sigma)=\widehat\iota$, Lemma~\ref{lem:limit-exterior-dissipation} gives $b=\widehat H_0$.

Let $\varphi_i\in C^\infty\bigl(\Sigma_i,(\mathcal S_{g_i}\otimes\mathcal S_0^*)|_{\Sigma_i}\bigr)$ be the isomorphism between the spinor bundles $\Sigma_i\times\mathcal S_0$ and $\mathcal S_{g_i}|_{\Sigma_i}$ induced by
\[
d\widehat\iota_i(Y)+c\widehat\nu_{0,i}\longmapsto Y+c\nu_i,\qquad Y\in T\Sigma_i .
\]
Apply Lemma~\ref{lem:chiral-boundary-problem}\textup{(i)} on $M_i$ with $v=w_i>0$ and $N_-=N_+=\varnothing$, there exists $s_i\in C^\infty(M_i,\mathcal S_{g_i}\otimes\mathcal S_0^*)$ satisfying
\[
(\mathscr{D}_{g_i}+w_i\Gamma)s_i=0\quad\text{on }M_i,\qquad
(\Id-\chi_i)s_i=(\Id-\chi_i)\varphi_i\quad\text{on }\Sigma_i ,
\]
where $\chi_i=\Gamma\gamma_{g_i}(\nu_i)$. Applying Lemma~\ref{lem:spinor-integral-identity} to $(s_i,0)$ and using \eqref{eq:jang-bulk-lower-bound}, we obtain
\[
\begin{aligned}
&\int_{M_i}|\nabla^{g_i}s_i|^2\,dV_{g_i}\\
&\leq 2\operatorname{Re}\int_{\Sigma_i}\langle\mathscr{D}^{\Sigma_i}s_i,s_i\rangle\,dA_{\sigma_i}
-\int_{\Sigma_i}\bigl(H_i-g_i(X_i,\nu_i)-2w_i\bigr)|s_i|^2\,dA_{\sigma_i}\\
&\leq 2\operatorname{Re}\int_{\Sigma_i}
\left\langle\left(\mathscr{D}^{\Sigma_i}-\frac{b_i}{2}\right)s_i,s_i\right\rangle dA_{\sigma_i} .
\end{aligned}
\]
Since $2\mathscr{D}^{\Sigma_i}\varphi_i=\widehat H_{0,i}\varphi_i$ by the spinorial Gauss formula in $\R^n$, Lemma~\ref{lem:chiral-boundary-square} with $\mathcal B=\mathscr{D}^{\Sigma_i}-\tfrac12 b_i$, $q=b_i$ and $u=\widehat H_{0,i}/b_i$ gives
\begin{equation}\label{eq:collar-prescribed-trace}
\begin{aligned}
\int_{M_i}|\nabla^{g_i}s_i|^2\,dV_{g_i}
+\int_{\Sigma_i} b_i\left|s_i-\frac{\widehat H_{0,i}}{b_i}\varphi_i\right|^2\,dA_{\sigma_i}
\leq\int_{\Sigma_i}\widehat H_{0,i}\left(\frac{\widehat H_{0,i}}{b_i}-1\right)dA_{\sigma_i}\longrightarrow0 .
\end{aligned}
\end{equation}
Let $\varphi\in C^0\bigl(\Sigma,(\mathcal S_{\bar g}\otimes\mathcal S_0^*)|_\Sigma\bigr)$ be the isomorphism induced by $J^{-1}$. Since $\widehat\iota_i\circ(\Phi_i|_\Sigma)=\widehat\iota$ and $(d\Phi_i)^{-1}\nu_i\to\nu_{\bar g}$ uniformly on $\Sigma$, we can choose the signs of $\varphi_i$ and $s_i$ simultaneously so that $(\Phi_i|_\Sigma)^*\varphi_i\to\varphi$ uniformly. As $b_i\circ(\Phi_i|_\Sigma)\to\widehat H_0>0$, \eqref{eq:collar-prescribed-trace} gives
\[
\begin{aligned}
(\Phi_i^*s_i)|_\Sigma&\longrightarrow\varphi\quad\text{in }L^2(\Sigma),\\
\frac1{|\Sigma_i|_{\sigma_i}}\int_{\Sigma_i}s_i^*s_i\,dA_{\sigma_i}
&\longrightarrow\frac1{|\Sigma|_\sigma}\int_\Sigma\varphi^*\varphi\,dA_\sigma
=\Id_{\mathcal S_0}.
\end{aligned}
\]
Applying Lemma~\ref{lem:spinor-compactness}\textup{(i)} with $\psi_i=|\Sigma_i|_{\sigma_i}^{-1}$, we obtain a section $s$ satisfying
\[
\nabla^{\bar g}s=0\quad\text{on }D,\qquad s|_\Sigma=\varphi .
\]
Hence $\varphi$ is parallel along $\Sigma$, and so is $J$.
\end{proof}

\section{The Wang--Yau energy on admissible fillings}\label{sec:minimizing-sequence}

\enlargethispage{\baselineskip}
Let $\mathcal N^{n+1}$ be an oriented, time-oriented spin spacetime satisfying the dominant energy condition, $n\geq3$. Let $(\Sigma^{n-1},\sigma)\subset\mathcal N$ be a closed connected spacelike submanifold of codimension two with spacelike mean curvature vector $\vec H$.

\begin{lemma}\label{lem:graph-spacetime-connection}
Let $(M,g,k)\subset\mathcal N$ be a spacelike hypersurface with future unit normal $e_0$. Let $f\in C^2(M)$ be a function satisfying $\Hess_g f/\sqrt{1+|df|_g^2}=k$. Let $\bar g=g+df\otimes df$, and define the bundle isometry $\mathcal L_f:T\mathcal N|_M\to(\R\oplus TM,-dt^2+\bar g)$ by
\[
\mathcal L_f Z=(df(Z),Z),\qquad
\mathcal L_f e_0=\left(\sqrt{1+|df|_g^2},\frac{\nabla^g f}{\sqrt{1+|df|_g^2}}\right)
\]
for $Z\in TM$. Then $\mathcal L_f$ is parallel.
\end{lemma}

\begin{proof}
By \eqref{eq:graph-connection}, for $X,Z$ tangent to $M$ we have
\[
\begin{aligned}
(d\oplus D^{\bar g})_X(\mathcal L_f Z)-\mathcal L_f(\nabla_X^{\mathcal N}Z)
&=\bigl(\Hess_g f(X,Z),D_X^{\bar g}Z-D_X^gZ\bigr)-k(X,Z)\mathcal L_f e_0\\
&=\left(\frac{\Hess_g f(X,Z)}{\sqrt{1+|df|_g^2}}-k(X,Z)\right)\mathcal L_f e_0\\
&=0. 
\end{aligned}
\]
This implies $(\nabla_X\mathcal L_f)Z=0$. By metric compatibility, $(\nabla_X\mathcal L_f)e_0=0$ as well.
\end{proof}

\subsection{A fixed admissible class}\label{subsec:fixed-admissible-class}

Fix an admissible time function $\tau$ on $(\Sigma,\sigma)$ with associated embedding $\iota_\tau=(\tau,\widehat\iota_\tau)$. Let the filling $(\Omega,g_\Omega,k_\Omega)$ and the regularized solutions $f_i$ on $\Omega_i\subseteq\Omega$ be given by Definition~\ref{def:wy-admissible}. On a collar $U$ of $\Sigma$ in $\Omega$ we have $f_i\to f$ in $C^\infty(\overline U)$.

After passing to a subsequence, let $g_{\Omega,i},A_{\Omega,i},X_{\Omega,i},w_{\Omega,i}$ be given by Lemma~\ref{lem:jang-completion}. Let $\nu_{\Omega,i}$ and $H_{\Omega,i}$ denote the outward unit normal and mean curvature of $\Sigma$ in $(\Omega,g_{\Omega,i})$. For the frame $(e'_{3,\Omega},e'_{4,\Omega})$ given by \eqref{eq:wy-boundary-normal} for $f$, Lemma~\ref{lem:wy-jang-boundary}\textup{(ii)} gives
\[
\begin{aligned}
b_{\Omega,i}&:=H_{\Omega,i}-g_{\Omega,i}(X_{\Omega,i},\nu_{\Omega,i})-4w_{\Omega,i}
\quad \longrightarrow\quad b_\Omega:=\frac{\mathcal H(e'_{3,\Omega},e'_{4,\Omega})}{\sqrt{1+|d\tau|_\sigma^2}}>0
\qquad\text{in }C^\infty(\Sigma).
\end{aligned}
\]
In the canonical frame for $\tau$ we write $e'_{3,\Omega}=\cosh\theta_\Omega\,\bar e_3+\sinh\theta_\Omega\,\bar e_4$. For $a\in\R$, define
\begin{equation}\label{eq:wy-hamiltonian-remainder}
\mathcal R_\tau(a)=\sqrt{(1+|d\tau|_\sigma^2)|\vec H|^2+(\Delta_\sigma\tau)^2}\,(\cosh a-1)+(\Delta_\sigma\tau)(\sinh a-a).
\end{equation}

\begin{lemma}\label{prop:boundary-hamiltonian}
The Wang--Yau energy satisfies
\begin{equation}\label{eq:wy-energy-regularized}
8\pi E_{\mathrm{WY}}(\Sigma,\iota_\tau,\tau)
=\int_{\widehat\Sigma}(\widehat H_0-b_\Omega)\,dA_{\widehat\sigma}
 +\int_\Sigma\mathcal R_\tau(\theta_\Omega)\,dA_\sigma .
\end{equation}
Moreover, we have the following.
\begin{itemize}[leftmargin=*]
\item[\textup{(i)}] $\displaystyle\int_{\widehat\Sigma}(\widehat H_0-b_\Omega)\,dA_{\widehat\sigma}\ge0$.
\item[\textup{(ii)}] $\displaystyle\mathcal R_\tau(\theta_\Omega)\ge\tfrac12\sqrt{1+|d\tau|_\sigma^2}\,|\vec H|\,\theta_\Omega^2$.
\end{itemize}
\end{lemma}

\begin{proof}
We have $g_{\Omega,i}|_{T\Sigma}=\sigma+d\tau\otimes d\tau=\widehat\iota_\tau^*\widehat\sigma$ and, for all sufficiently large $i$,
\[
0<b_{\Omega,i}\leq H_{\Omega,i}-g_{\Omega,i}(X_{\Omega,i},\nu_{\Omega,i})-2w_{\Omega,i}.
\]
Applying Lemma~\ref{lem:jang-completion}\textup{(i)} and Corollary~\ref{cor:spinor-boundary-normalization}\textup{(i)}, we obtain
\[
0\leq\int_{\widehat\Sigma}(\widehat H_0-b_{\Omega,i})\,dA_{\widehat\sigma}
\longrightarrow\int_{\widehat\Sigma}(\widehat H_0-b_\Omega)\,dA_{\widehat\sigma}.
\]

Since $\alpha_{e'_{3,\Omega}}=\alpha_{\bar e_3}-d\theta_\Omega$ and $\sqrt{1+|d\tau|_\sigma^2}\langle\vec H,\bar e_4\rangle=\Delta_\sigma\tau$, we have
\[
\begin{aligned}
\sqrt{1+|d\tau|_\sigma^2}\,b_\Omega-\mathcal H(\bar e_3,\bar e_4)
&=\sqrt{(1+|d\tau|_\sigma^2)|\vec H|^2+(\Delta_\sigma\tau)^2}\,(\cosh\theta_\Omega-1)\\
&\quad+(\Delta_\sigma\tau)\sinh\theta_\Omega+d\theta_\Omega(\nabla_\sigma\tau)\\
&=\mathcal R_\tau(\theta_\Omega)+\operatorname{div}_\sigma(\theta_\Omega\nabla_\sigma\tau).
\end{aligned}
\]
Integrating over $\Sigma$ and using $\widehat\iota_\tau^*dA_{\widehat\sigma}=\sqrt{1+|d\tau|_\sigma^2}\,dA_\sigma$ in the definition of $E_{\mathrm{WY}}$ \eqref{eq:wy-energy}, we obtain \eqref{eq:wy-energy-regularized}. Moreover, $\mathcal R_\tau(0)=\mathcal R'_\tau(0)=0$ and
\[
\mathcal R_\tau''(a)=\sqrt{1+|d\tau|_\sigma^2}\,|\vec H|\cosh\!\left(a+\operatorname{arsinh}\frac{\Delta_\sigma\tau}{\sqrt{1+|d\tau|_\sigma^2}\,|\vec H|}\right)
\geq\sqrt{1+|d\tau|_\sigma^2}\,|\vec H| .
\]
Taylor's formula gives
\[
\mathcal R_\tau(\theta_\Omega)=\theta_\Omega^2\int_0^1(1-t)\mathcal R_\tau''(t\theta_\Omega)\,dt
\geq \tfrac12\sqrt{1+|d\tau|_\sigma^2}\,|\vec H|\,\theta_\Omega^2 .\qedhere
\]
\end{proof}

Let $\widehat\nu_0$ be the outward unit normal of $\widehat\Sigma$ in $\R^n$. Along $\iota_\tau(\Sigma)$ we define
\[
\check e_3=(0,\widehat\nu_0),\qquad
\check e_4=\frac{\partial_{x^0}+d\iota_\tau(\nabla_\sigma\tau)}{\sqrt{1+|d\tau|_\sigma^2}} .
\]

\begin{corollary}\label{cor:wy-zero-energy-collar}
Suppose $\displaystyle\int_{\widehat\Sigma}(\widehat H_0-b_\Omega)\,dA_{\widehat\sigma}=0$. Then $b_\Omega=\widehat H_0$ and there is a parallel bundle isometry from $T\mathcal N|_\Sigma$ to $\Sigma\times\R^{n,1}$ sending $X$ to $d\iota_\tau(X)$ for $X\in T\Sigma$ and $e'_{\alpha,\Omega}$ to $\check e_\alpha$ for $\alpha=3,4$.
\end{corollary}

\begin{proof}
Fix a compact collar $D=\Sigma\times[0,d]\subset U$. We have
\[
g_{\Omega,i}\longrightarrow\bar g_\Omega=g_\Omega+df\otimes df\quad\text{in }C^\infty(D),\qquad
\int_{\widehat\Sigma}(\widehat H_0-b_{\Omega,i})\,dA_{\widehat\sigma}\longrightarrow0 .
\]
Applying Proposition~\ref{prop:collar-rigidity} to the inclusion $D\hookrightarrow\Omega$, we obtain $b_\Omega=\widehat H_0$ and a parallel bundle isometry $J$ along $\Sigma$. Since $D\subseteq\Omega_i$, Corollary~\ref{cor:local-graph-bound}\textup{(iii)} with $\psi_i=|\widehat\Sigma|_{\widehat\sigma}^{-1}$ gives
\[
0=\lim_{i\to\infty}\left(\frac{\Hess_{g_\Omega}f_i}{\sqrt{1+|df_i|_{g_\Omega}^2}}-k_\Omega\right)
=\frac{\Hess_{g_\Omega}f}{\sqrt{1+|df|_{g_\Omega}^2}}-k_\Omega\qquad\text{on }D .
\]
By Lemma~\ref{lem:graph-spacetime-connection}, $(\Id_\R\oplus J)\mathcal L_f$ is parallel along $\Sigma$. Let $\nu_\Omega$ be the outward unit normal for $g_\Omega$. For $X\in T\Sigma$, \eqref{eq:wy-boundary-normal} gives
\[
(\Id_\R\oplus J)\mathcal L_f X=(d\tau(X),d\widehat\iota_\tau(X))=d\iota_\tau(X)
\]
and
\[
\mathcal L_f e'_{3,\Omega}
=\left(0,\frac{(1+|df|_{g_\Omega}^2)\nu_\Omega-\nu_\Omega(f)\nabla^{g_\Omega}f}
{\sqrt{1+|df|_{g_\Omega}^2}\sqrt{1+|d\tau|_\sigma^2}}\right)=(0,\nu_{\bar g_\Omega}).
\]
Thus $(\Id_\R\oplus J)\mathcal L_f$ sends $e'_{3,\Omega}$ to $(0,\widehat\nu_0)=\check e_3$ and the future unit normal $e'_{4,\Omega}$ to $\check e_4$.
\end{proof}

We define the bundle isometry $I:\Sigma\times\R^{n,1}\to T\mathcal N|_\Sigma$ by
\[
I\,d\iota_\tau(X)=X\quad(X\in T\Sigma),\qquad I\check e_\alpha=\bar e_\alpha\quad(\alpha=3,4).
\]
We orient $\R^n$ so that $I$ preserves orientation.

Let $\vec H_0=-\Delta_\sigma\iota_\tau$. The surface energy density and momentum one-form are given by
\begin{equation}\label{eq:wy-surface-densities}
\rho=\frac{\langle\vec H_0,\check e_3\rangle-\langle\vec H,\bar e_3\rangle}{\sqrt{1+|d\tau|_\sigma^2}},\qquad
j=\rho\,d\tau+\alpha_{\bar e_3}-\iota_\tau^*\alpha_{\check e_3}.
\end{equation}
When $\vec H_0$ is outward spacelike these agree with the expressions in the mean curvature gauges in \cite[(2.2)--(2.4)]{CWY}. By \cite[Proposition~3.1]{WangYau}, \eqref{eq:wy-energy} becomes
\begin{equation}\label{eq:wy-energy-densities}
8\pi E_{\mathrm{WY}}(\Sigma,\iota_\tau,\tau)=\int_\Sigma\bigl(\rho+j(\nabla_\sigma\tau)\bigr)\,dA_\sigma .
\end{equation}

\Needspace{7\baselineskip}
\begin{corollary}\label{cor:wy-zero-energy-equivalence}
The following are equivalent.
\begin{enumerate}[label=\textup{(\roman*)},leftmargin=*]
\item $E_{\mathrm{WY}}(\Sigma,\iota_\tau,\tau)=0$.
\item $\rho=j=0$ on $\Sigma$.
\item $\displaystyle\int_{\widehat\Sigma}(\widehat H_0-b_\Omega)\,dA_{\widehat\sigma}=0$.
\end{enumerate}
Under these conditions, $\theta_\Omega=0$ and $I$ is parallel along $\Sigma$.
\end{corollary}

\begin{proof}
By Lemma~\ref{prop:boundary-hamiltonian}, \textup{(i)} implies \textup{(iii)} and $\theta_\Omega=0$. We next show that \textup{(iii)} implies \textup{(ii)}.

By Corollary~\ref{cor:wy-zero-energy-collar}, there exists a parallel bundle isometry $P:T\mathcal N|_\Sigma\to\Sigma\times\R^{n,1}$ preserving the time orientation with $P|_{T\Sigma}=d\iota_\tau$. Let $D$ be the flat connection on $\R^{n,1}$. Let $e_1,\ldots,e_{n-1}$ be a local $\sigma$-orthonormal frame. For any such $P$ we have
\[
\begin{aligned}
P\vec H
=-\sum_{a=1}^{n-1}P\bigl(\nabla^{\mathcal N}_{e_a}e_a-D^\sigma_{e_a}e_a\bigr)
=-\sum_{a=1}^{n-1}\bigl(D_{e_a}(d\iota_\tau(e_a))-d\iota_\tau(D^\sigma_{e_a}e_a)\bigr)
=-\Delta_\sigma\iota_\tau=\vec H_0.
\end{aligned}
\]
Hence $\langle\vec H_0,\check e_3\rangle^2=|\vec H|^2+\langle\vec H_0,\check e_4\rangle^2>0$. At a maximum of $\tau$, $d\tau=0$ and $\widehat\iota_\tau^*\widehat\sigma=\sigma$. Thus at this point we have
\[
\langle\vec H_0,\check e_3\rangle
=-\sum_{a=1}^{n-1}\langle D_{e_a}(d\widehat\iota_\tau(e_a)),\widehat\nu_0\rangle
=\widehat H_0>0 .
\]
Since $\Sigma$ is connected, we obtain on $\Sigma$
\[
\begin{aligned}
\langle\vec H,P^{-1}\check e_3\rangle&=\langle\vec H_0,\check e_3\rangle>0,\qquad
\langle\vec H,P^{-1}\check e_4\rangle&=\langle\vec H_0,\check e_4\rangle
=\frac{\Delta_\sigma\tau}{\sqrt{1+|d\tau|_\sigma^2}} .
\end{aligned}
\]
By uniqueness of the canonical frame, $P^{-1}\check e_\alpha=\bar e_\alpha$ for $\alpha=3,4$. Hence $P^{-1}=I$. Since $P$ is parallel, \eqref{eq:wy-surface-densities} gives
\begin{equation}\label{eq:wy-embedding-densities}
\nabla_X^{\mathcal N}(Iv)=0\quad(X\in T\Sigma,\ v\in\R^{n,1}),\qquad
\rho=0,\qquad j=\alpha_{\bar e_3}-\iota_\tau^*\alpha_{\check e_3}=0 .
\end{equation}
Finally, \eqref{eq:wy-energy-densities} implies \textup{(ii)}$\Rightarrow$\textup{(i)}.
\end{proof}

\subsection{A minimizing sequence of admissible classes}

Let $\tau_\ell$ be a sequence of admissible time functions as in Theorem~\ref{thm:wy-pp-wave}. Choose $V$, the fillings $(\Omega_\ell,g_\ell,k_\ell)$ and the regularized solutions $f_{\ell i}$ on $\Omega_{\ell i}\subseteq\Omega_\ell$ as in the assumption Theorem~\ref{thm:wy-pp-wave}\textup{(i)}. Let $e_{0,\ell}$ be the future unit normal of $\Omega_\ell$ and $D_\ell$ the Levi--Civita connection of $g_\ell$. We write
\[
g_{\ell i}=g_\ell+df_{\ell i}\otimes df_{\ell i}\quad\text{on }\Omega_{\ell i},\qquad
L_{\ell i}=\max_\Sigma\sqrt{1+|df_{\ell i}|_{g_\ell}^2}.
\]

\begin{lemma}\label{lem:contracted-jang-collar}
The following hold with constants $c,C>0$ independent of $\ell$ and $i$.
\begin{itemize}[leftmargin=*]
\item[\textup{(i)}] For $0\le j\le2$, on $\Omega_{\ell i}\cap V$ we have
\begin{equation}\label{eq:contracted-jang-estimates}
 |D_\ell^j k_\ell|_{g_\ell}
 +\frac{|D_\ell^j\Hess_{g_\ell} f_{\ell i}|_{g_\ell}}
 {\sqrt{1+|df_{\ell i}|_{g_\ell}^2}}\le C .
\end{equation}
\item[\textup{(ii)}] There exist $d>0$ and embeddings $F_\ell:\Sigma\times[0,d]\to\Omega_\ell$ such that
\[
 F_\ell(\Sigma\times[0,d])\subseteq\Omega_{\ell i}\cap V
\]
for all sufficiently large $i$ depending on $\ell$. After passing to a subsequence in $\ell$, the embeddings $F_\ell$ converge in $C^3$ to a spacelike collar with induced data $g_*,k_*$.
\item[\textup{(iii)}] For each $\ell$ and all sufficiently large $i$, we have on $F_\ell(\Sigma\times[0,d])$
\[
 cL_{\ell i}\le\sqrt{1+|df_{\ell i}|_{g_\ell}^2}\le CL_{\ell i}.
\]
\end{itemize}
\end{lemma}

\begin{proof}
For \textup{(i)}, let $f=f_{\ell i}$ and $W_\lambda=\sqrt{1+\lambda^2|df|_{g_\ell}^2}$. By \eqref{eq:null-graph-form},
\[
 L_{\lambda f}=W_\lambda e_{0,\ell}+\lambda\nabla^{g_\ell}f-\partial_z,\qquad
 \chi_{\lambda f}=W_\lambda k_\ell+\lambda\Hess_{g_\ell}f .
\]
Taking $\lambda=0$ in Theorem~\ref{thm:wy-pp-wave}\textup{(i)}, we obtain $\sum_{j=0}^2|D_\ell^jk_\ell|_{g_\ell}\le C$. Fix $x\in\Omega_{\ell i}\cap V$ and choose the constant $\lambda=W_1(x)^{-1}$. At $x$ we have
\[
\lambda|df|_{g_\ell}\le1,\qquad g_\ell\le g_{\lambda f}\le2g_\ell,\qquad
|\Hess_{g_\ell}(\lambda f)|_{g_\ell}=|\chi_{\lambda f}-W_\lambda k_\ell|_{g_\ell}\le C .
\]
By \eqref{eq:graph-connection},
\[
\begin{aligned}
dW_\lambda&=\frac{\Hess_{g_\ell}(\lambda f)(\nabla^{g_\ell}(\lambda f),\cdot)}{W_\lambda},\\
(D^{g_{\lambda f}}-D_\ell)_X Y
&=\frac{\Hess_{g_\ell}(\lambda f)(X,Y)}{W_\lambda^2}\nabla^{g_\ell}(\lambda f).
\end{aligned}
\]
Hence $|dW_\lambda|_{g_\ell}+|D^{g_{\lambda f}}-D_\ell|_{g_\ell}\le C$ at $x$. By Theorem~\ref{thm:wy-pp-wave}\textup{(i)},
\[
\begin{aligned}
\lambda|D_\ell\Hess_{g_\ell}f|_{g_\ell}
=|D_\ell(\chi_{\lambda f}-W_\lambda k_\ell)|_{g_\ell}
\le |D_\ell\chi_{\lambda f}|_{g_\ell}+C
\le C|D^{g_{\lambda f}}\chi_{\lambda f}|_{g_{\lambda f}}+C\le C .
\end{aligned}
\]
Differentiating the formulas for $dW_\lambda$ and $D^{g_{\lambda f}}-D_\ell$, we obtain
\[
|D_\ell^2 W_\lambda|_{g_\ell}+|D_\ell(D^{g_{\lambda f}}-D_\ell)|_{g_\ell}\le C .
\]
Consequently,
\[
\begin{aligned}
\lambda|D_\ell^2\Hess_{g_\ell}f|_{g_\ell}
=|D_\ell^2(\chi_{\lambda f}-W_\lambda k_\ell)|_{g_\ell}
\le |D_\ell^2\chi_{\lambda f}|_{g_\ell}+C
\le C|(D^{g_{\lambda f}})^2\chi_{\lambda f}|_{g_{\lambda f}}+C\le C.
\end{aligned}
\]
This proves \eqref{eq:contracted-jang-estimates}. In particular,
\begin{equation}\label{eq:jang-log-slope}
 |d\log W_1|_{g_\ell}
 =\frac{|\Hess_{g_\ell}f(\nabla^{g_\ell}f,\cdot)|_{g_\ell}}{1+|df|_{g_\ell}^2}\le C .
\end{equation}

For \textup{(ii)}, let $\nu_H=\vec H/|\vec H|$ and let $e_H$ be the future unit normal to $\Sigma$ orthogonal to $\nu_H$. Choose tubular coordinates $(x,r,t)$ in $V$ with $\partial_r=-\nu_H$ and $\partial_t=e_H$ on $\Sigma$. Near $\Sigma$ we write $\Omega_\ell$ as a graph $F_\ell(x,r)=(x,r,T_\ell(x,r))$ with $T_\ell(x,0)=0$. Let $\nu_\ell$ and $H_{\Sigma,\ell}$ be the outward unit normal and mean curvature of $\Sigma$ in $(\Omega_\ell,g_\ell)$. Along $\Sigma$ we have
\[
-\nu_H+\partial_rT_\ell(x,0)e_H
=-\frac{|\vec H|}{H_{\Sigma,\ell}}\nu_\ell
=-\nu_H-\frac{\tr_\Sigma k_\ell}{H_{\Sigma,\ell}}e_H .
\]
Since $\min_\Sigma|\vec H|>0$, \eqref{eq:contracted-jang-estimates} gives
\[
|dT_\ell(x,0)|_{\sigma+dr^2}^2
=|\partial_rT_\ell(x,0)|^2
=\frac{(\tr_\Sigma k_\ell)^2}{|\vec H|^2+(\tr_\Sigma k_\ell)^2}
\le (1-2\varepsilon)^2
\]
for some $\varepsilon>0$ independent of $\ell$.

In a sufficiently small tubular neighborhood, as long as $F_\ell(x,r)\in\Omega_{\ell i}$ and $|dT_\ell|_{\sigma+dr^2}\le1-\varepsilon$, we have $|\langle\partial_t,e_{0,\ell}\rangle|\ge c$ and
\[
\partial_a\partial_bT_\ell
=-\frac{k_\ell(\partial_aF_\ell,\partial_bF_\ell)
+\langle\Gamma^{\mathcal N}(\partial_aF_\ell,\partial_bF_\ell),e_{0,\ell}\rangle}
{\langle\partial_t,e_{0,\ell}\rangle},\qquad
|\partial^2T_\ell|\le C .
\]
Choose $d>0$ sufficiently small with $Cd<\varepsilon$. For $0\le r\le d$ we obtain
\[
\begin{aligned}
|dT_\ell(x,r)|_{\sigma+dr^2}
\le |dT_\ell(x,0)|_{\sigma+dr^2}
+\int_0^r|\partial_s dT_\ell(x,s)|_{\sigma+dr^2}\,ds
\le1-2\varepsilon+Cr<1-\varepsilon .
\end{aligned}
\]
Moreover, $|T_\ell(x,r)|\le r$. By \eqref{eq:jang-log-slope},
\[
|\partial_r\log W_1(F_\ell(x,r))|\le C|\partial_rF_\ell|_{g_\ell}\le C,\qquad
W_1(F_\ell(x,r))\le L_{\ell i}e^{Cr}.
\]
If $F_\ell(x,r)$ first meets $\partial\Omega_{\ell i}\setminus\Sigma$ at some $r\le d$, then
\[
\begin{aligned}
\operatorname{dist}_{g_{\ell i}}^{\Omega_{\ell i}}(\Sigma,\partial\Omega_{\ell i}\setminus\Sigma)
&\le \int_0^r|\partial_s F_\ell(x,s)|_{g_{\ell i}}\,ds\\
&\le \int_0^r W_1(F_\ell(x,s))|\partial_sF_\ell(x,s)|_{g_\ell}\,ds\\
&\le CL_{\ell i}\int_0^d e^{Cs}\,ds .
\end{aligned}
\]
For fixed $\ell$, $L_{\ell i}$ is bounded in $i$ by Lemma~\ref{lem:jang-collar-limit}, whereas the left-hand side tends to infinity by \eqref{eq:jang-limit-class}. Thus for all sufficiently large $i$ depending on $\ell$, compactness of $\Omega_\ell$ and the implicit function theorem give a graph over $\Sigma\times[0,d]$ in $\Omega_{\ell i}\cap V$.

Differentiating the equation for $\partial_a\partial_bT_\ell$ twice and using \eqref{eq:contracted-jang-estimates}, we obtain $\|T_\ell\|_{C^4(\Sigma\times[0,d])}\le C$. By the Arzel\'a--Ascoli theorem, a subsequence of $F_\ell$ converges in $C^3$ to a spacelike collar.

For \textup{(iii)}, choose $p\in\Sigma$ with $W_1(p)=L_{\ell i}$. Integrating \eqref{eq:jang-log-slope} along $\Sigma$ and then along $r$, we obtain
\[
 \left|\log\frac{W_1(F_\ell(x,r))}{L_{\ell i}}\right|
 \le C\bigl(\operatorname{diam}_\sigma\Sigma+Cd\bigr).\qedhere
\]
\end{proof}

For each $\ell$, after passing to a subsequence in $i$, let $g_{\ell i},A_{\ell i},W_{\ell i},X_{\ell i},w_{\ell i}$ on $\Omega_\ell$ be given by Lemma~\ref{lem:jang-completion}. In the notation of Section~\ref{subsec:fixed-admissible-class} for $\tau_\ell$ and $\Omega_\ell$, we write
\[
 b_{\ell i}=H_{\ell i}-g_{\ell i}(X_{\ell i},\nu_{\ell i})-4w_{\ell i},\qquad
 \delta_{\ell i}=\int_{\widehat\Sigma_\ell}(\widehat H_{0,\ell}-b_{\ell i})\,dA_{\widehat\sigma_\ell}.
\]
In the canonical frame for $f|_\Sigma$, define $\theta(f)$ by
\[
e'_3=\cosh\theta(f)\,\bar e_3+\sinh\theta(f)\,\bar e_4,
\]
where $e'_3$ is given by \eqref{eq:wy-boundary-normal}.

\begin{corollary}\label{cor:jang-diagonal}
For each $\ell$, we can choose an integer $i=i(\ell)\geq\ell$ such that the following hold.
\begin{itemize}[leftmargin=*]
\item[\textup{(i)}] $F_\ell(\Sigma\times[0,d])\subseteq\Omega_{\ell i}\cap V$.
\item[\textup{(ii)}] $0<b_{\ell i}\leq H_{\ell i}-g_{\ell i}(X_{\ell i},\nu_{\ell i})-2w_{\ell i}$ on $\Sigma$.
\item[\textup{(iii)}] As $\ell\to\infty$, we have
\[
\delta_{\ell i}\longrightarrow0,\qquad
\|\theta(f_{\ell i})\|_{L^2(\Sigma)}\longrightarrow0 .
\]
\end{itemize}
\end{corollary}

\begin{proof}
Fix $\ell$. By Lemma~\ref{lem:wy-jang-boundary}\textup{(ii)} and \eqref{eq:wy-boundary-normal}, we have as $i\to\infty$
\[
 b_{\ell i}\longrightarrow b_{\Omega_\ell}>0,\qquad
 \theta(f_{\ell i})\longrightarrow\theta_{\Omega_\ell}
 \qquad\text{in }C^\infty(\Sigma).
\]
By Lemma~\ref{lem:contracted-jang-collar}\textup{(ii)} and the definition of $b_{\ell i}$, \textup{(i)} and \textup{(ii)} hold for all sufficiently large $i$. Moreover, $\delta_{\ell i}\geq0$ by Corollary~\ref{cor:spinor-boundary-normalization}\textup{(i)}. By Lemma~\ref{prop:boundary-hamiltonian},
\begin{equation}\label{eq:jang-sequence-energy}
\begin{aligned}
&\lim_{i\to\infty}\left(\delta_{\ell i}+\frac12\int_\Sigma
\sqrt{1+|d\tau_\ell|_\sigma^2}\,|\vec H|\,\theta(f_{\ell i})^2\,dA_\sigma\right)\\
&\leq\int_{\widehat\Sigma_\ell}(\widehat H_{0,\ell}-b_{\Omega_\ell})\,dA_{\widehat\sigma_\ell}
+\int_\Sigma\mathcal R_{\tau_\ell}(\theta_{\Omega_\ell})\,dA_\sigma\\
&=8\pi E_{\mathrm{WY}}(\Sigma,\iota_\ell,\tau_\ell).
\end{aligned}
\end{equation}
By \eqref{eq:jang-sequence-energy}, we can choose such an $i=i(\ell)\geq\ell$ with
\[
0\leq\delta_{\ell i}+\frac12\min_\Sigma|\vec H|\,\|\theta(f_{\ell i})\|_{L^2(\Sigma)}^2
\leq 8\pi E_{\mathrm{WY}}(\Sigma,\iota_\ell,\tau_\ell)+\ell^{-1}\longrightarrow0
\]
by Theorem~\ref{thm:wy-pp-wave}\textup{(ii)}. Since $\min_\Sigma|\vec H|>0$, this proves \textup{(iii)}.
\end{proof}

In the following, we choose $i=i(\ell)$ as in Corollary~\ref{cor:jang-diagonal} and suppress the index $i$. We identify the collars with $\Sigma\times[0,d]$ by $F_\ell$ and write $\bar g_\ell=g_\ell+df_\ell\otimes df_\ell$. Fix $p\in\Sigma$.

\begin{lemma}\label{lem:jang-regular-levels}
Let $u_\ell=(f_\ell-f_\ell(p))/L_\ell$.
\begin{itemize}[leftmargin=*]
\item[\textup{(i)}] After passing to a subsequence, $u_\ell$ converges to a function $u$ in $C^3(\Sigma\times[0,d])$.
\item[\textup{(ii)}] Suppose that $L_\ell\to\infty$. Then $|du|_{g_*}>0$ on $\Sigma\times[0,d]$. Let $A=\Hess_{g_*}u/|du|_{g_*}$. For each $x\in\Sigma$ with $d(u|_\Sigma)(x)\ne0$, there is a neighborhood $U$ of $x$ in $\Sigma\times[0,d]$ such that $U\cap\{u=u(x)\}$ is flat and totally geodesic in $\mathcal N$. Moreover, $(A-k_*)(T,\cdot)=0$ for every $T$ tangent to $U\cap\{u=u(x)\}$.
\end{itemize}
\end{lemma}

\begin{proof}
For \textup{(i)}, by Lemma~\ref{lem:contracted-jang-collar}\textup{(iii)},
\[
 C^{-2}\le\frac{1+|df_\ell|_{g_\ell}^2}{L_\ell^2}
 =L_\ell^{-2}+|du_\ell|_{g_\ell}^2\le C^2 .
\]
By Lemma~\ref{lem:contracted-jang-collar}\textup{(i)}, for $0\le j\le2$ we have
\[
\begin{aligned}
 |D_\ell^j\Hess_{g_\ell}u_\ell|_{g_\ell}
 =\frac{|D_\ell^j\Hess_{g_\ell}f_\ell|_{g_\ell}}{L_\ell}
 \le C\frac{\sqrt{1+|df_\ell|_{g_\ell}^2}}{L_\ell}\le C.
\end{aligned}
\]
Since $F_\ell(x,r)=(x,r,T_\ell(x,r))$ with $\|T_\ell\|_{C^4}\le C$, we have $\|g_\ell\|_{C^3}\le C$. Using $u_\ell(p)=0$, we obtain $\|u_\ell\|_{C^4(\Sigma\times[0,d])}\le C$. The assertion follows from the Arzel\'a--Ascoli theorem.

For \textup{(ii)}, suppose that $L_\ell\to\infty$. Then
\[
 |du|_{g_*}^2=\lim_{\ell\to\infty}\bigl(L_\ell^{-2}+|du_\ell|_{g_\ell}^2\bigr)\ge C^{-2}>0 .
\]
Fix $x\in\Sigma$ with $d(u|_\Sigma)(x)\ne0$ and let $c=u(x)$. Since $du$ and $dr$ are linearly independent at $x$, we may choose local coordinates $(u,y)$ with $y=(y_1,\ldots,y_{n-2},r)$, where $r$ is the coordinate on $[0,d]$. As $u_\ell\to u$ in $C^3$, $(u_\ell,y)$ are coordinates on a fixed neighborhood of $x$ for all sufficiently large $\ell$.

In the $(z,y)$ coordinates, choose a sufficiently small smooth compact domain $D\subset\{r\ge0\}$ diffeomorphic to a ball and agreeing with $\{r\ge0\}$ near $(0,y(x))$. Define
\[
 \Phi_\ell(z,y)=(u_\ell,y)^{-1}(c+z/L_\ell,y).
\]
Then we have
\[
\begin{aligned}
 u_\ell\circ\Phi_\ell(z,y)&=c+z/L_\ell,\\
 f_\ell\circ\Phi_\ell(z,y)&=f_\ell(p)+L_\ell c+z,\\
 \Phi_\ell^*df_\ell&=dz .
\end{aligned}
\]
We have $\Phi_\ell\to\Phi$ in $C^2(D)$, where $\Phi(z,y)=(u,y)^{-1}(c,y)$. Let $\sigma_c$ be the metric induced by $g_*$ on $\{u=c\}$. Then
\[
\begin{aligned}
 \Phi_\ell^*\bar g_\ell
 =\Phi_\ell^*g_\ell+\Phi_\ell^*df_\ell\otimes\Phi_\ell^*df_\ell
 =\Phi_\ell^*g_\ell+dz^2\longrightarrow\sigma_c+dz^2\qquad\text{in }C^1(D).
\end{aligned}
\]
Moreover, uniformly on the collar, we have
\[
 A_\ell=\frac{\Hess_{g_\ell}u_\ell}{\sqrt{L_\ell^{-2}+|du_\ell|_{g_\ell}^2}}\longrightarrow A,\qquad
 W_\ell=\frac{\nabla^{g_\ell}u_\ell}{\sqrt{L_\ell^{-2}+|du_\ell|_{g_\ell}^2}}\longrightarrow N=\frac{\nabla^{g_*}u}{|du|_{g_*}}.
\]
Choose a nonzero smooth function $\psi\ge0$ supported in the interior of the face $r=0$ of $D$. Since
\[
\int_{\partial D}\psi\,dA_{\Phi_\ell^*\bar g_\ell}
\longrightarrow\int_{\partial D}\psi\,dA_{dz^2+\sigma_c}>0 ,
\]
we may take $\psi_\ell$ in Corollary~\ref{cor:local-graph-bound} to be $\psi\circ\Phi_\ell^{-1}$ extended by zero to $\Sigma$ and normalized to have integral one. By Corollaries~\ref{cor:jang-diagonal}\textup{(iii)} and~\ref{cor:local-graph-bound}, $dz^2+\sigma_c$ is flat and
\[
\begin{aligned}
 \Phi^*(A-k_*)&=\lim_{\ell\to\infty}\Phi_\ell^*(A_\ell-k_\ell)=0,\\
 \Phi^*\bigl((A-k_*)(N,\cdot)\bigr)
 &=\lim_{\ell\to\infty}\Phi_\ell^*\bigl((A_\ell-k_\ell)(W_\ell,\cdot)\bigr)
 =\lim_{\ell\to\infty}\Phi_\ell^*\bigl(\bar g_\ell(X_\ell,\cdot)\bigr)=0 .
\end{aligned}
\]
Hence $\sigma_c$ is flat. Since $\operatorname{im}d\Phi=\ker du$ and $N$ is the unit normal, $(A-k_*)(T,\cdot)=0$ for $T\in\ker du$. For the images $T_\ell,T'_\ell$ of $y$-coordinate vectors under $d\Phi_\ell$, with limits $T,T'$, the bound on $\chi_{f_\ell}$ gives
\[
 |(A_\ell+k_\ell)(T_\ell,T'_\ell)|
 =\frac{|\chi_{f_\ell}(T_\ell,T'_\ell)|}{\sqrt{1+|df_\ell|_{g_\ell}^2}}
 \leq\frac{C}{L_\ell}\longrightarrow0 .
\]
Thus $A(T,T')=k_*(T,T')=0$ and, for the future unit normal $e_{0,*}$ of the limiting collar,
\[
 \nabla^{\mathcal N}_T T'=\nabla^{\sigma_c}_T T'-A(T,T')N+k_*(T,T')e_{0,*}=\nabla^{\sigma_c}_T T'.\qedhere
\]
\end{proof}

\begin{lemma}\label{prop:jang-null-boundary}
There exist a future null vector field $K$ and spacelike vector fields $E_1,\ldots,E_{n-1}$ along $\Sigma$ such that $\langle E_a,E_b\rangle=\delta_{ab}$, $\langle E_a,K\rangle=0$ and
\[
 \nabla_X^{\mathcal N}K=0,\qquad \nabla_X^{\mathcal N}E_a\in\R K\qquad(X\in T\Sigma).
\]
\end{lemma}

\begin{proof}
By Definition~\ref{def:wy-admissible}\textup{(i)}, $\Sigma$ is diffeomorphic to $S^{n-1}$ and hence simply connected. We distinguish two cases.

\emph{Case 1.} Suppose that $L_\ell\to L<\infty$ along a subsequence. By Lemma~\ref{lem:jang-regular-levels}\textup{(i)}, after passing to a further subsequence, we have
\[
\begin{aligned}
 f_\ell-f_\ell(p)&=L_\ell u_\ell\longrightarrow Lu=:f_*
 \qquad\text{in }C^3(\Sigma\times[0,d]),\\
 \bar g_\ell&\longrightarrow g_*+df_*\otimes df_*
 \qquad\text{in }C^1(\Sigma\times[0,d]).
\end{aligned}
\]
Since $\delta_\ell\to0$ by Corollary~\ref{cor:jang-diagonal}\textup{(iii)}, Corollary~\ref{cor:local-graph-bound} with $D=\Sigma\times[0,d]$ and $\psi_\ell=|\Sigma|_{\bar g_\ell}^{-1}$ gives flatness of $g_*+df_*\otimes df_*$ and
\[
0=\lim_{\ell\to\infty}(A_\ell-k_\ell)
=\frac{\Hess_{g_*}f_*}{\sqrt{1+|df_*|_{g_*}^2}}-k_* .
\]
By Lemma~\ref{lem:graph-spacetime-connection}, $\mathcal L_{f_*}$ is parallel. Thus $\nabla^{\mathcal N}$ is flat along the collar. At $p$ choose a future null vector $K_p$ and orthonormal spacelike vectors $E_1(p),\ldots,E_{n-1}(p)$ orthogonal to $K_p$. Since $\Sigma$ is simply connected, parallel transport along $\Sigma$ gives the required fields.

\emph{Case 2.} Suppose that $L_\ell\to\infty$. Let $u$ and $A$ be given by Lemma~\ref{lem:jang-regular-levels}\textup{(i), (ii)}. For a smooth function $f$ on a spacelike filling $(M,g,k)$ of $\Sigma$ and constants $L>0$, $a\in\R$, let $\widetilde u=(f-a)/L$. Substituting $\bar e_4=e'_4\cosh\theta(f)-e'_3\sinh\theta(f)$ into $\sqrt{1+|d(f|_\Sigma)|_\sigma^2}\langle\vec H,\bar e_4\rangle=\Delta_\sigma(f|_\Sigma)$ gives, by \eqref{eq:wy-boundary-normal},
\begin{equation}\label{eq:canonical-boost-height}
\begin{aligned}
 \Delta_\sigma(\widetilde u|_\Sigma)
 &=\left(\sqrt{L^{-2}+|d\widetilde u|_g^2}\,\tr_\Sigma k-\nu(\widetilde u)H_\Sigma\right)\cosh\theta(f)\\
 &\quad-\left(\sqrt{L^{-2}+|d\widetilde u|_g^2}\,H_\Sigma-\nu(\widetilde u)\tr_\Sigma k\right)\sinh\theta(f).
\end{aligned}
\end{equation}
Taking $\widetilde u=u_\ell$ and dividing \eqref{eq:canonical-boost-height} by $\cosh\theta(f_\ell)$, we obtain
\[
\begin{aligned}
&\sqrt{L_\ell^{-2}+|du_\ell|_{g_\ell}^2}\,\tr_\Sigma(A_\ell-k_\ell)\\
&=\Delta_\sigma(u_\ell|_\Sigma)+H_{\Sigma,\ell}\nu_\ell(u_\ell)
-\sqrt{L_\ell^{-2}+|du_\ell|_{g_\ell}^2}\,\tr_\Sigma k_\ell\\
&=\left(1-\frac1{\cosh\theta(f_\ell)}\right)\Delta_\sigma(u_\ell|_\Sigma)\\
&\quad-\left(\sqrt{L_\ell^{-2}+|du_\ell|_{g_\ell}^2}\,H_{\Sigma,\ell}
-\nu_\ell(u_\ell)\tr_\Sigma k_\ell\right)\tanh\theta(f_\ell).
\end{aligned}
\]
By Lemmas~\ref{lem:contracted-jang-collar} and~\ref{lem:jang-regular-levels}\textup{(i)}, $\|u_\ell\|_{C^3}+\|H_{\Sigma,\ell}\|_\infty+\|k_\ell\|_\infty\le C$. Using $0\le1-1/\cosh t\le |t|$, $|\tanh t|\le |t|$ and Corollary~\ref{cor:jang-diagonal}\textup{(iii)}, we obtain
\[
\begin{aligned}
\big\|\,|du|_{g_*}\,\tr_\Sigma(A-k_*)\big\|_{L^2(\Sigma)}
=\lim_{\ell\to\infty}\left\|\sqrt{L_\ell^{-2}+|du_\ell|_{g_\ell}^2}\,\tr_\Sigma(A_\ell-k_\ell)\right\|_{L^2(\Sigma)}
\le C\lim_{\ell\to\infty}\|\theta(f_\ell)\|_{L^2(\Sigma)}=0.
\end{aligned}
\]
Let $v=u|_\Sigma$ and let $\nu_*,H_{\Sigma,*}$ be the outward unit normal and mean curvature of $\Sigma$ in the limiting collar. By continuity,
\begin{equation}\label{eq:jang-limiting-height}
0=|du|_{g_*}\,\tr_\Sigma(A-k_*)=\Delta_\sigma v+H_{\Sigma,*}\nu_*(u)-|du|_{g_*}\,\tr_\Sigma k_* .
\end{equation}
Since $H_{\Sigma,*}=\sqrt{|\vec H|^2+(\tr_\Sigma k_*)^2}$, at each point where $dv=0$ we have $\nu_*(u)=\pm |du|_{g_*}$ and
\[
|\Delta_\sigma v|=|du|_{g_*}\,|\tr_\Sigma k_*\mp H_{\Sigma,*}|
\ge |du|_{g_*}\bigl(H_{\Sigma,*}-|\tr_\Sigma k_*|\bigr)>0 .
\]
Hence $\{dv\ne0\}$ is dense in $\Sigma$.

Let $N=\nabla^{g_*}u/|du|_{g_*}$. On $\{dv\ne0\}$, Lemma~\ref{lem:jang-regular-levels}\textup{(ii)} and \eqref{eq:jang-limiting-height} give
\[
\begin{aligned}
A-k_*=(A-k_*)(N,N)\,\frac{du\otimes du}{|du|_{g_*}^2},\qquad
0=\tr_\Sigma(A-k_*)=\frac{|dv|_\sigma^2}{|du|_{g_*}^2}(A-k_*)(N,N).
\end{aligned}
\]
Thus $A=k_*$ on $\Sigma$ by continuity. We define the future null vector field $K=|du|_{g_*}e_{0,*}-\nabla^{g_*}u$ along $\Sigma$. For $X\in T\Sigma$ we have
\[
\begin{aligned}
\nabla_X^{\mathcal N}K
&=\bigl(X(|du|_{g_*})-k_*(X,\nabla^{g_*}u)\bigr)e_{0,*}
+|du|_{g_*}k_*(X,\cdot)^\sharp-D_X^{g_*}\nabla^{g_*}u\\
&=(A-k_*)(X,\nabla^{g_*}u)e_{0,*}-|du|_{g_*}(A-k_*)(X,\cdot)^\sharp\\
&=0 .
\end{aligned}
\]

Fix $x\in\Sigma$ with $dv(x)\ne0$. Let $e_1,\ldots,e_{n-1}$ be an orthonormal basis of $\ker du$ at $x$ and let $e_n=N$. Let $c=u(x)$. By Lemma~\ref{lem:jang-regular-levels}\textup{(ii)}, the level $\{u=c\}$ is flat and totally geodesic in $\mathcal N$ near $x$. Hence for $1\le a,b\le n-1$ and $Z\in\ker du$,
\[
R^{\mathcal N}(e_a,e_b)Z=R^{\sigma_c}(e_a,e_b)Z=0 .
\]
By skew-symmetry, $\langle R^{\mathcal N}(e_a,e_b)e_i,e_j\rangle=0$ for all $1\le i,j\le n$. For $X,Y\in T_x\Sigma$ we obtain
\[
 \langle R^{\mathcal N}(X,Y)e_a,e_b\rangle
 =\langle R^{\mathcal N}(e_a,e_b)X,Y\rangle=0 .
\]
Since $K^\perp=\ker du\oplus\R K$ and $R^{\mathcal N}(X,Y)K=0$, it follows by continuity that
\[
 \langle R^{\mathcal N}(X,Y)Z,W\rangle=0
 \qquad(X,Y\in T\Sigma,\ Z,W\in K^\perp).
\]
Choose a null vector field $L$ along $\Sigma$ with $\langle K,L\rangle=-1$. Let $D$ be the connection on $\{K,L\}^\perp$ given by orthogonal projection. For $Z,W$ orthogonal to $K$ and $L$, we have
\[
\begin{aligned}
 \nabla_X^{\mathcal N}Z&=D_XZ-\langle\nabla_X^{\mathcal N}Z,L\rangle K,\qquad
 \langle R^D(X,Y)Z,W\rangle&=\langle R^{\mathcal N}(X,Y)Z,W\rangle=0 .
\end{aligned}
\]
Since $\Sigma$ is simply connected, there is an orthonormal frame $E_1,\ldots,E_{n-1}$ with $D_XE_a=0$. Hence $\nabla_X^{\mathcal N}E_a\in\R K$.
\end{proof}

\section{Spin geometry on a prescribed filling}\label{sec:parallel-spinors}

Let $\mathcal N^{n+1}$ be a spin spacetime satisfying the dominant energy condition, $n\geq3$. Fix a smooth compact connected spacelike hypersurface $M\subset\mathcal N$ with connected boundary $\Sigma$. Let $g$ be the induced metric and $k$ the second fundamental form of $M$ with respect to its future unit normal $e_0$. Assume $H_\Sigma>|\tr_\Sigma k|$, where $H_\Sigma$ is the mean curvature of $\Sigma$ with respect to the outward unit normal $\nu$ in $M$. The spacetime spin structure induces one on $M$, and the constraint equations give $\mu\geq|J|_g$.

Let $\mathbb S_{\mathcal N}$ and $\mathbb S_g$ denote the complex spinor bundles of $\mathcal N$ and $(M,g)$. We take $\mathcal S_{\mathcal N}=\mathbb S_{\mathcal N}^+\oplus\mathbb S_{\mathcal N}^-$ if $n$ is odd. If $n$ is even, we take $\mathcal S_{\mathcal N}=\mathbb S_{\mathcal N}\oplus\mathbb S_{\mathcal N}$ with opposite Clifford multiplications. The future unit normal $e_0$ gives the identification \cite[\S\S2--3]{BarGauduchonMoroianu}
\[
\mathcal S_{\mathcal N}|_M\simeq\mathcal S_g=\mathbb S_g\oplus\mathbb S_g .
\]
Let $W$ be a Hermitian vector bundle over $M$ with a flat unitary connection $\nabla^W$. As in Section~\ref{sec:chiral}, let
\[
\mathcal E_M=\mathcal S_g\otimes W .
\]
Let $\nabla^g$ be the connection on $\mathcal E_M$ induced by the spin connection of $g$ and $\nabla^W$, and let $\mathscr{D}$ be its Dirac operator. For $k(X)=k(X,\cdot)^\sharp$, the spacetime spin connection and $\nabla^W$ induce the connection
\[
\nabla^k_X=\nabla^g_X-\tfrac12\gamma_g(k(X))\Gamma .
\]
Let $e_1,\ldots,e_n$ be a local $g$-orthonormal frame. We have
\[
\begin{aligned}
\sum_{i=1}^n\gamma_g(e_i)\nabla^k_{e_i}s
&=\mathscr{D}s-\frac14\sum_{i,j=1}^n k(e_i,e_j)\bigl(\gamma_g(e_i)\gamma_g(e_j)+\gamma_g(e_j)\gamma_g(e_i)\bigr)\Gamma s\\
&=\mathscr{D}s+\tfrac12(\tr_g k)\Gamma s .
\end{aligned}
\]

On $\Sigma$ we have $\chi=\Gamma\gamma_g(\nu)$. Let $e_1,\ldots,e_{n-1}$ be a local $\sigma$-orthonormal frame. We define a boundary Dirac operator by
\[
\begin{aligned}
\mathscr{D}^\Sigma_k(s|_\Sigma)
=\sum_{a=1}^{n-1}\gamma_g(\nu)\gamma_g(e_a)\nabla^k_{e_a}s
=\nabla^k_\nu s+\gamma_g(\nu)\left(\mathscr{D}+\tfrac12(\tr_g k)\Gamma\right)s.
\end{aligned}
\]

\begin{lemma}\label{lem:physical-boundary-anticommutator}
The operator $\mathscr{D}^\Sigma_k$ is formally self-adjoint on $\mathcal E_M|_\Sigma$. For every $s\in H^1(\Sigma,\mathcal E_M|_\Sigma)$ with $\chi s=s$, we have
\[
(\Id+\chi)\mathscr{D}^\Sigma_k s=-(H_\Sigma+\tr_\Sigma k)s .
\]
\end{lemma}

\begin{proof}
At $p\in\Sigma$, choose an orthonormal basis $e_1,\ldots,e_{n-1}$ of $T_p\Sigma$ diagonalizing $k|_{T_p\Sigma}$. Let $k(\nu)^\top$ be the tangential component of $k(\nu)$. By the formula for $\mathscr{D}^\Sigma$ in Section~\ref{sec:chiral}, we have
\begin{equation}\label{eq:physical-boundary-operator}
\begin{aligned}
&\mathscr{D}^\Sigma_k s-\mathscr{D}^\Sigma s\\
&=-\frac{H_\Sigma}{2}s-\frac12\sum_{a=1}^{n-1}\gamma_g(\nu)\gamma_g(e_a)\gamma_g(k(e_a))\Gamma s\\
&=-\frac{H_\Sigma}{2}s-\frac{\tr_\Sigma k}{2}\chi s-\frac12\gamma_g(k(\nu)^\top)\Gamma s .
\end{aligned}
\end{equation}
Since $\mathscr{D}^\Sigma$ is formally self-adjoint, $\chi^*=\chi$ and $(\gamma_g(Y)\Gamma)^*=\gamma_g(Y)\Gamma$, the operator $\mathscr{D}^\Sigma_k$ is formally self-adjoint. For $Y\in T\Sigma$ we have
\[
\gamma_g(Y)\Gamma\chi+\chi\gamma_g(Y)\Gamma
=\gamma_g(Y)\gamma_g(\nu)+\gamma_g(\nu)\gamma_g(Y)=0 .
\]
Thus \eqref{eq:physical-boundary-operator} and $\mathscr{D}^\Sigma\chi=-\chi\mathscr{D}^\Sigma$ give
\[
\left(\mathscr{D}^\Sigma_k+\tfrac12 H_\Sigma\right)\chi
+\chi\left(\mathscr{D}^\Sigma_k+\tfrac12 H_\Sigma\right)
=-(\tr_\Sigma k)\chi^2=-(\tr_\Sigma k)\Id .
\]
Hence, if $\chi s=s$, we obtain
\begin{align*}
(\Id+\chi)\mathscr{D}^\Sigma_k s
=(\mathscr{D}^\Sigma_k\chi+\chi\mathscr{D}^\Sigma_k)s
=-H_\Sigma\chi s-(\tr_\Sigma k)s=-(H_\Sigma+\tr_\Sigma k)s.
\end{align*}
\end{proof}

\begin{lemma}\label{lem:physical-spinor-identity}
For every $s\in H^1(M,\mathcal E_M)$ we have
\begin{equation}\label{eq:physical-green}
\begin{aligned}
&\int_M\left(|\nabla^k s|^2+\frac12\big\langle(\mu\Id-\gamma_g(J^\sharp)\Gamma)s,s\big\rangle\right)dV_g\\
&=\int_M\left|\left(\mathscr{D}+\tfrac12(\tr_g k)\Gamma\right)s\right|^2dV_g
+\operatorname{Re}\int_\Sigma\langle\mathscr{D}^\Sigma_k s,s\rangle\,dA_\sigma .
\end{aligned}
\end{equation}
In particular, if $(\mathscr{D}+\tfrac12(\tr_g k)\Gamma)s=0$, then
\[
\int_M|\nabla^k s|^2\,dV_g\leq\operatorname{Re}\int_\Sigma\langle\mathscr{D}^\Sigma_k s,s\rangle\,dA_\sigma .
\]
\end{lemma}

\begin{proof}
As in \cite[Proposition~3.3]{BBCH}, using the flatness of $W$ and $\mathscr{D}\Gamma=-\Gamma\mathscr{D}$, we obtain
\[
\begin{aligned}
\left(\mathscr{D}+\tfrac12(\tr_g k)\Gamma\right)^2
&=\mathscr{D}^2+\tfrac12\gamma_g(\nabla^g\tr_g k)\Gamma+\tfrac14(\tr_g k)^2\Id\\
&=(\nabla^g)^*\nabla^g+\tfrac14\Scal_g\Id
+\tfrac12\gamma_g(\nabla^g\tr_g k)\Gamma+\tfrac14(\tr_g k)^2\Id .
\end{aligned}
\]
Since $(\gamma_g(k(e_i))\Gamma)^*=\gamma_g(k(e_i))\Gamma$, we have
\[
\begin{aligned}
(\nabla^k)^*\nabla^k
&=(\nabla^g)^*\nabla^g+\tfrac12\gamma_g((\operatorname{div}_g k)^\sharp)\Gamma
+\tfrac14\sum_{i=1}^n\bigl(\gamma_g(k(e_i))\Gamma\bigr)^2\\
&=(\nabla^g)^*\nabla^g+\tfrac12\gamma_g((\operatorname{div}_g k)^\sharp)\Gamma
+\tfrac14|k|_g^2\Id .
\end{aligned}
\]
Consequently,
\[
\begin{aligned}
\left(\mathscr{D}+\tfrac12(\tr_g k)\Gamma\right)^2-(\nabla^k)^*\nabla^k
&=\tfrac14\bigl(\Scal_g+(\tr_g k)^2-|k|_g^2\bigr)\Id-\tfrac12\gamma_g(J^\sharp)\Gamma\\
&=\tfrac12\bigl(\mu\Id-\gamma_g(J^\sharp)\Gamma\bigr).
\end{aligned}
\]
For $s\in C^\infty(M,\mathcal E_M)$, integration by parts gives
\[
\begin{aligned}
&\int_M\left(|\nabla^k s|^2+\frac12\big\langle(\mu\Id-\gamma_g(J^\sharp)\Gamma)s,s\big\rangle\right)dV_g\\
&\quad-\int_M\left|\left(\mathscr{D}+\tfrac12(\tr_g k)\Gamma\right)s\right|^2dV_g\\
&=\operatorname{Re}\int_\Sigma\left\langle
\nabla^k_\nu s+\gamma_g(\nu)\left(\mathscr{D}+\tfrac12(\tr_g k)\Gamma\right)s,s
\right\rangle dA_\sigma\\
&=\operatorname{Re}\int_\Sigma\langle\mathscr{D}^\Sigma_k s,s\rangle\,dA_\sigma .
\end{aligned}
\]
By denseness, \eqref{eq:physical-green} holds for every $s\in H^1(M,\mathcal E_M)$. The second assertion follows from
\[
\mu\Id-\gamma_g(J^\sharp)\Gamma\geq(\mu-|J|_g)\Id\geq0 .\qedhere
\]
\end{proof}

\Needspace{5\baselineskip}
\begin{proposition}\label{prop:chiral-extension}
\hfill
\begin{enumerate}[label=\textup{(\roman*)},leftmargin=*]
\item The restriction map
\[
\{s\in C^\infty(M,\mathcal E_M):\nabla^ks=0\}
\longrightarrow\ker\mathscr{D}^\Sigma_k,\qquad s\longmapsto s|_\Sigma
\]
is an isomorphism.
\item If $H^1(\Sigma;\R)=0$ and $\ker\mathscr{D}^\Sigma_k\ne0$, then $H^1(M;\R)=0$.
\end{enumerate}
\end{proposition}

\begin{proof}
For \textup{(i)}, if $\nabla^k s=0$ on $M$, then
\[
\mathscr{D}^\Sigma_k(s|_\Sigma)
=\sum_{a=1}^{n-1}\gamma_g(\nu)\gamma_g(e_a)\nabla^k_{e_a}s=0 .
\]
Since $M$ is connected, the restriction map is injective.

Let $\varphi\in\ker\mathscr{D}^\Sigma_k$. By elliptic regularity, $\varphi$ is smooth. By Lemmas~\ref{lem:physical-boundary-anticommutator} and~\ref{lem:physical-spinor-identity}, we may apply Lemma~\ref{lem:chiral-boundary-problem}\textup{(ii)} with $v=\tfrac12\tr_g k$, $\mathcal B=\mathscr{D}^\Sigma_k$ and $q=H_\Sigma+\tr_\Sigma k>0$ to obtain $s\in C^\infty(M,\mathcal E_M)$ satisfying
\[
\left(\mathscr{D}+\tfrac12(\tr_g k)\Gamma\right)s=0\quad\text{on }M,\qquad s|_\Sigma=\varphi .
\]
By Lemma~\ref{lem:physical-spinor-identity},
\[
\begin{aligned}
0\leq\int_M|\nabla^k s|^2\,dV_g
\leq\operatorname{Re}\int_\Sigma\langle\mathscr{D}^\Sigma_k s,s\rangle\,dA_\sigma
=\operatorname{Re}\int_\Sigma\langle\mathscr{D}^\Sigma_k\varphi,\varphi\rangle\,dA_\sigma=0.
\end{aligned}
\]
Hence $\nabla^k s=0$ on $M$. This proves \textup{(i)}.

For \textup{(ii)}, fix $p\in\Sigma$ and $\varphi\in\ker\mathscr{D}^\Sigma_k$ with $\varphi(p)\ne0$. Let $\alpha$ be a closed real one-form on $M$. Since $H^1(\Sigma;\R)=0$, there is a function $h\in C^\infty(M)$ with $dh|_{T\Sigma}=\alpha|_{T\Sigma}$. Replacing $\alpha$ by $\alpha-dh$, we may assume that $\alpha|_{T\Sigma}=0$.

For each $t\in\R$, we equip $W$ with the unitary connection $\nabla^W+\ii t\alpha\Id_W$. Since
\[
\begin{aligned}
R^{\nabla^W+\ii t\alpha\Id_W}&=R^{\nabla^W}+\ii t\,d\alpha\Id_W=0,\\
(\nabla^W+\ii t\alpha\Id_W)|_{T\Sigma}&=\nabla^W|_{T\Sigma},
\end{aligned}
\]
the boundary operator $\mathscr{D}^\Sigma_k$ is unchanged and \textup{(i)} gives a section $s_t$ satisfying
\[
(\nabla^k+\ii t\alpha)s_t=0\quad\text{on }M,\qquad s_t|_\Sigma=\varphi .
\]
For a loop $\beta$ based at $p$, let $P_\beta$ denote $\nabla^k$-parallel transport. We have
\[
\varphi(p)=s_t(p)=e^{-\ii t\int_\beta\alpha}P_\beta s_0(p)
=e^{-\ii t\int_\beta\alpha}s_0(p)=e^{-\ii t\int_\beta\alpha}\varphi(p).
\]
Since $\varphi(p)\ne0$, differentiation at $t=0$ gives $\int_\beta\alpha=0$ for every loop based at $p$. Thus $\alpha$ is exact.
\end{proof}

\section{Embeddings into Minkowski space and pp-waves}\label{sec:pp-wave}

Let $(M,g,k)$ be as in Section~\ref{sec:parallel-spinors}. Suppose that $\Sigma$ admits an admissible time function. By Definition~\ref{def:wy-admissible}\textup{(i)}, $\Sigma$ is diffeomorphic to $S^{n-1}$.

On $\mathcal T=T\mathcal N|_M=TM\oplus\R e_0$, the spacetime connection and Clifford multiplication are given by
\[
\begin{aligned}
 \nabla_X^{\mathcal T}(Y+a e_0)&=D_X^gY+a k(X)+\bigl(X(a)+k(X,Y)\bigr)e_0,\\
 c(Y+a e_0)&=\gamma_g(Y)-a\Gamma .
\end{aligned}
\]
In particular,
\begin{equation}\label{eq:spacetime-clifford-connection}
 \nabla_X^k(c(V)s)=c(\nabla_X^{\mathcal T}V)s+c(V)\nabla_X^k s .
\end{equation}

\subsection{The Minkowski embedding}

\begin{proposition}\label{prop:physical-minkowski}
Let $\tau$ be an admissible time function with associated embedding $\iota_\tau=(\tau,\widehat\iota_\tau)$. Suppose that $E_{\mathrm{WY}}(\Sigma,\iota_\tau,\tau)=0$. Then there exists a spacelike isometric embedding $F=(t,\widehat F):(M,g)\to\R^{n,1}$ with $F|_\Sigma=\iota_\tau$ and second fundamental form $k$ with respect to its future unit normal. Moreover, $\widehat F$ maps $M$ diffeomorphically onto the compact domain in $\R^n$ enclosed by $\widehat\iota_\tau(\Sigma)$.
\end{proposition}

\begin{proof}
By Corollary~\ref{cor:wy-zero-energy-equivalence}, the bundle isometry $I:\Sigma\times\R^{n,1}\to\mathcal T|_\Sigma$ is parallel. Since $\Sigma$ is simply connected, $I$ induces a parallel isomorphism
\[
 \widetilde I:\Sigma\times\mathcal S_0\longrightarrow\mathcal S_g|_\Sigma .
\]
In particular, $\mathscr{D}^\Sigma_k\widetilde I=0$. Applying Proposition~\ref{prop:chiral-extension} with $W=\mathcal S_0^*$ equipped with the trivial connection, we obtain $H^1(M;\R)=0$ and a $\nabla^k$-parallel extension of $\widetilde I$ to $M$.

Fix $p\in\Sigma$. For $v\in\R^{n,1}$, let $V,V'$ be the parallel transports of $I_pv$ along two curves from $p$ to $x\in M$. By \eqref{eq:spacetime-clifford-connection},
\[
\begin{aligned}
 \widetilde I(x)^{-1}c(V)\widetilde I(x)
 =\widetilde I(p)^{-1}c(I_pv)\widetilde I(p)
 =\widetilde I(x)^{-1}c(V')\widetilde I(x).
\end{aligned}
\]
Hence $V=V'$. Thus parallel transport extends $I$ to a parallel bundle isometry on $M$.

For vector fields $X,Y$ on $M$, we have
\[
 d(I^{-1}|_{TM})(X,Y)
 =I^{-1}\bigl(\nabla_X^{\mathcal N}Y-\nabla_Y^{\mathcal N}X-[X,Y]\bigr)=0 .
\]
Since $H^1(M;\R)=0$, we define
\[
 F(x)=(t(x),\widehat F(x))=\iota_\tau(p)+\int_p^x I^{-1}|_{TM}.
\]
Then $dF=I^{-1}|_{TM}$ and $d(F|_\Sigma)=d\iota_\tau$. As $F(p)=\iota_\tau(p)$, we have $F|_\Sigma=\iota_\tau$. The future unit normal is $I^{-1}e_0$ and we have
\[
\begin{aligned}
 \langle dF(X),dF(Y)\rangle&=g(X,Y),\\
 \langle D_X^0(I^{-1}e_0),dF(Y)\rangle
 &=\langle\nabla_X^{\mathcal T}e_0,Y\rangle=k(X,Y).
\end{aligned}
\]

Let $\widehat\Omega_\tau\subset\R^n$ be the compact domain bounded by $\widehat\iota_\tau(\Sigma)$. Since $\widehat F^*g_{\mathrm{Eucl}}=g+dt\otimes dt$, $d\widehat F$ is invertible. Orienting $M$ by $\widehat F^*dV_{\mathrm{Eucl}}$ and using $\widehat F|_\Sigma=\widehat\iota_\tau$, we obtain for $y\notin\partial \widehat\Omega_\tau$
\[
 \#\widehat F^{-1}(y)
 =\left|\deg\left(\Sigma\ni x\longmapsto
 \frac{\widehat\iota_\tau(x)-y}{|\widehat\iota_\tau(x)-y|}\right)\right|
 =\begin{cases}1,&y\in \widehat\Omega_\tau^\circ,\\0,&y\notin \widehat\Omega_\tau.\end{cases}
\]
Since $\widehat F(M^\circ)$ is open and contained in $\widehat\Omega_\tau$, $\widehat F^{-1}(\partial \widehat\Omega_\tau)=\Sigma$. Hence $\widehat F:M\to \widehat\Omega_\tau$ is a diffeomorphism and $F$ is an embedding.
\end{proof}

\subsection{The embedding into a spacetime with flat null wavefronts}

Suppose that $\tau_\ell$ and $\iota_\ell$ satisfy the assumptions of Theorem~\ref{thm:wy-pp-wave}. Let $K$ be the parallel future null vector field along $\Sigma$ given by Lemma~\ref{prop:jang-null-boundary}.

\begin{lemma}\label{lem:parallel-null-extension}
The field $K$ extends to a parallel vector field in $\mathcal T$. There exists $u\in C^\infty(M)$ with $|du|_g>0$ such that
\[
 K=|du|_g e_0-\nabla^g u,\qquad \Hess_g u=|du|_g k .
\]
Moreover, $\ker du$ admits an orthonormal frame $E_1,\ldots,E_{n-1}$ satisfying $\nabla_X^{\mathcal T}E_a\in\R K$ for $X\in TM$.
\end{lemma}

\begin{proof}
Let $E_1,\ldots,E_{n-1}$ be given by Lemma~\ref{prop:jang-null-boundary}. Replacing $E_a$ by $E_a-\langle E_a,e_0\rangle K/\langle K,e_0\rangle$, we may assume that $E_a\in TM$ along $\Sigma$. Choose the null field $L$ with $\langle K,L\rangle=-1$ and $\langle E_a,L\rangle=0$. For $X\in T\Sigma$ we have
\[
\begin{aligned}
 \nabla_X^{\mathcal N}K&=0,\qquad
 \nabla_X^{\mathcal N}E_a=\alpha_a(X)K,\qquad
 \nabla_X^{\mathcal N}L
 =-\sum_{a=1}^{n-1}\langle L,\nabla_X^{\mathcal N}E_a\rangle E_a
 =\sum_{a=1}^{n-1}\alpha_a(X)E_a.
\end{aligned}
\]
As $\Sigma$ is simply connected, the oriented frame $\bigl((K+L)/\sqrt2,(K-L)/\sqrt2,E_1,\ldots,E_{n-1}\bigr)$ induces an isomorphism of spinor bundles $\Sigma\times\mathcal S_0\longrightarrow\mathcal S_{\mathcal N}|_\Sigma\simeq\mathcal S_g|_\Sigma$. Since
\[
 \tfrac12[c(E_a)c(K),c(V)]
 =\langle E_a,V\rangle c(K)-\langle K,V\rangle c(E_a),
\]
the spin connection in this frame is given by
\[
 \nabla_X^k\varphi=X(\varphi)+\frac12\sum_{a=1}^{n-1}\alpha_a(X)c(E_a)c(K)\varphi .
\]
Fix $p\in\Sigma$. Since $c(K)^2=0$, we can choose a spinor $\varphi$ with constant components in this frame such that
\[
 c(K)\varphi=0,\qquad |\varphi(p)|^2=-\langle K_p,e_0\rangle .
\]
By \eqref{eq:spacetime-clifford-connection}, for $Y\in T\Sigma$ we have
\[
 \nabla_Y^k\varphi=0,\qquad
 \nabla_Y^k(c(E_a)\varphi)=\alpha_a(Y)c(K)\varphi+c(E_a)\nabla_Y^k\varphi=0 .
\]
By Proposition~\ref{prop:chiral-extension} with $W=\C$ and the trivial connection, $H^1(M;\R)=0$ and there are $\nabla^k$-parallel spinors $s,s_1,\ldots,s_{n-1}$ on $M$ with
\[
 s|_\Sigma=\varphi,\qquad s_a|_\Sigma=c(E_a)\varphi .
\]

Define a vector field $X$ on $M$ by
\[
 g(X,Y)=\operatorname{Re}\langle\gamma_g(Y)\Gamma s,s\rangle .
\]
Since $\nabla_Z^g s=\tfrac12\gamma_g(k(Z))\Gamma s$, we obtain
\begin{align*}
Z(|s|^2)=2\operatorname{Re}\langle\nabla_Z^g s,s\rangle
 =\operatorname{Re}\langle\gamma_g(k(Z))\Gamma s,s\rangle=k(Z,X) 
\end{align*}
and
\begin{align*}
g(D_Z^gX,Y)
 &=2\operatorname{Re}\langle\gamma_g(Y)\Gamma\nabla_Z^g s,s\rangle\\
 &=-\tfrac12\operatorname{Re}\langle
 \bigl(\gamma_g(Y)\gamma_g(k(Z))+\gamma_g(k(Z))\gamma_g(Y)\bigr)s,s\rangle\\
 &=|s|^2k(Z,Y).  
\end{align*}
Consequently,
\[
 \nabla_Z^{\mathcal T}(|s|^2e_0-X)
 =\bigl(Z(|s|^2)-k(Z,X)\bigr)e_0+|s|^2k(Z)-D_Z^gX=0 .
\]
Since $c(K_p)\varphi(p)=0$, for every $Y\in T_pM$ we have
\[
\begin{aligned}
 0&=\operatorname{Re}\langle c(K_p)\varphi(p),\gamma_g(Y)\varphi(p)\rangle\\
 &=\langle K_p,Y\rangle|\varphi(p)|^2-\langle K_p,e_0\rangle g(X_p,Y)\\
 &=|\varphi(p)|^2\langle K_p+X_p,Y\rangle .
\end{aligned}
\]
Hence $K_p=|s(p)|^2e_0-X_p$. Since both fields are parallel along $\Sigma$, we may extend $K$ to $M$ by $K=|s|^2e_0-X$. Since $D^gX^\flat=|s|^2k$ is symmetric and $H^1(M;\R)=0$, there exists $u\in C^\infty(M)$ such that $du=X^\flat$. As $K$ is null, we obtain
\[
\begin{aligned}
 |du|_g=|X|_g=|s|^2>0,\qquad
 \Hess_g u=D^gX^\flat=|s|^2k=|du|_g k.
\end{aligned}
\]

Finally, fix $x\in M$ and $1\leq a\leq n-1$. Let $V,V'$ be the parallel transports of $E_a(p)$ along two curves from $p$ to $x$. By \eqref{eq:spacetime-clifford-connection},
\[
 c(V)s(x)=s_a(x)=c(V')s(x).
\]
Consequently,
\[
 0=c(V-V')^2s(x)=-\langle V-V',V-V'\rangle s(x).
\]
Since $V,V'\in K_x^\perp$ and $s(x)\ne0$, we have $V-V'\in\R K_x$. As $\langle K,e_0\rangle=-|du|_g$, we obtain
\[
 E_a(x):=V+\frac{\langle V,e_0\rangle}{|du|_g}K_x
 =V'+\frac{\langle V',e_0\rangle}{|du|_g}K_x .
\]
Thus $E_a(x)$ is independent of the curve. Since $\langle E_a,e_0\rangle=\langle E_a,K\rangle=0$ and $\langle E_a,E_b\rangle=\delta_{ab}$, these fields form an orthonormal frame of $\ker du$. Continuing $V$ by parallel transport along any curve $\gamma(r)$ through $x$, we obtain
\[
 \nabla_{\dot\gamma}^{\mathcal T}E_a
 =\frac{d}{dr}\left(\frac{\langle V,e_0\rangle}{|du|_g}\right)K\in\R K .\qedhere
\]
\end{proof}

Let $u$ be the function given by Lemma~\ref{lem:parallel-null-extension}. On $M\times\R$ we define the Lorentzian metric
\[
 q=g-2\,du\,dt .
\]
We choose the time orientation for which $\partial_t$ is future-directed.

\begin{proposition}\label{prop:wave-zero-section}
\hfill
\begin{enumerate}[label=\textup{(\roman*)},leftmargin=*]
\item The hypersurface $M\times\{0\}$ is spacelike with induced metric $g$ and second fundamental form $k$ with respect to its future unit normal.
\item The vector field $K=\partial_t$ is parallel and null. Each integral hypersurface of $K^\perp$ is flat.
\item We have $\displaystyle\operatorname{Ric}_q=\frac{\mu}{|du|_g^2}\,du\otimes du$.
\end{enumerate}
\end{proposition}

\begin{proof}
Since $q(\partial_t,\cdot)=-du$ and $q$ is independent of $t$, we have
\[
\begin{aligned}
 2q(\nabla_Y^q\partial_t,Z)
 =(\mathcal L_{\partial_t}q)(Y,Z)+d\bigl(q(\partial_t,\cdot)\bigr)(Y,Z)
 =0.
\end{aligned}
\]
The induced metric on $M\times\{0\}$ is $g$ and the future unit normal is given by
\[
 e_0=\frac{\partial_t+\nabla^g u}{|du|_g}.
\]
For $Y,Z\in TM$, Lemma~\ref{lem:parallel-null-extension} gives
\begin{equation}\label{eq:wave-zero-slice}
\begin{aligned}
 0&=q(\nabla_Y^q\partial_t,Z)\\
 &=q\bigl(\nabla_Y^q(|du|_g e_0-\nabla^g u),Z\bigr)\\
 &=|du|_g\,q(\nabla_Y^q e_0,Z)-\Hess_g u(Y,Z)\\
 &=|du|_g\bigl(q(\nabla_Y^q e_0,Z)-k(Y,Z)\bigr).
\end{aligned}
\end{equation}
Along the zero section $\partial_t=|du|_g e_0-\nabla^g u=K$ and $\nabla^q$ agrees with $\nabla^{\mathcal T}$ by the Gauss and Weingarten formulas. Extend $E_1,\ldots,E_{n-1}$ by translation in $t$. Since the translations are isometries and $\nabla_K^q E_a=\nabla_{E_a}^qK+[K,E_a]=0$, Lemma~\ref{lem:parallel-null-extension} gives, for some one-forms $\alpha_a$,
\[
 \nabla_X^q E_a=\alpha_a(X)K,\qquad
 R^q(X,Y)E_a=d\alpha_a(X,Y)K .
\]
As $K^\perp=\operatorname{span}\{K,E_1,\ldots,E_{n-1}\}$ and $R^q(X,Y)K=0$, we obtain for $U,V\in K^\perp$ and $X,Y\in T(M\times\R)$,
\[
 q(R^q(U,V)X,Y)=q(R^q(X,Y)U,V)=0 .
\]
Since $q(K,\cdot)=-du$, we have $K^\perp=\ker du$. As $\nabla^q K=0$, each integral hypersurface of $K^\perp$ is totally geodesic and hence flat.

For \textup{(iii)}, let $K,L,E_1,\ldots,E_{n-1}$ be a null frame with $q(K,L)=-1$. Since $R^q(X,Y)K=0$, we have
\[
 \operatorname{Ric}_q(U,Y)=\sum_{a=1}^{n-1}q(R^q(E_a,U)Y,E_a)=0
\]
for $U\in K^\perp$. In particular, $\Scal_q=0$. Since $K^\perp=\ker du$, we further have
\[
 \operatorname{Ric}_q
 =\frac{\operatorname{Ric}_q(e_0,e_0)}{du(e_0)^2}\,du\otimes du
 =\frac{\mu}{|du|_g^2}\,du\otimes du .
\]
The same identity holds on $M\times\R$ by translation in $t$.
\end{proof}

\subsection{The global pp-wave embedding}

Throughout this subsection, we assume in addition that
\[
 h_\Sigma(Z,Z)>|k(Z,Z)|
\]
for all $0\ne Z\in T\Sigma$, where $h_\Sigma$ denotes the second fundamental form of $\Sigma$ in $M$ with respect to the outward unit normal $\nu$.

Let $v=u|_\Sigma$. For $c\in I=(\min_\Sigma v,\max_\Sigma v)$, let $L_c=u^{-1}(c)$.

\begin{lemma}\label{lem:wave-levels}
\hfill
\begin{enumerate}[label=\textup{(\roman*)},leftmargin=*]
\item The function $v$ has exactly two critical points. For each $c\in I$, $L_c$ is diffeomorphic to a closed ball of dimension $n-1$. Moreover, $L_c$ is flat and its boundary is strictly convex.
\item If $\alpha$ is a smooth one-form on $\ker du$ whose restriction to each $L_c$, $c\in I$, is closed, then $dp|_{\ker du}=\alpha$ for some $p\in C^\infty(M)$.
\end{enumerate}
\end{lemma}

\begin{proof}
For \textup{(i)}, restricting $\Hess_g u=|du|_g k$ to $T\Sigma$ gives
\begin{equation}\label{eq:wave-critical-trace}
 \Hess_\sigma v=|du|_g k|_{T\Sigma}-\nu(u)h_\Sigma,\qquad
 \Delta_\sigma v=|du|_g\tr_\Sigma k-\nu(u)H_\Sigma .
\end{equation}
When $dv=0$, we have $\nu(u)=\varepsilon|du|_g$, $\varepsilon=\pm1$, and
\[
 -\varepsilon\Hess_\sigma v(Z,Z)
 =|du|_g\bigl(h_\Sigma(Z,Z)-\varepsilon k(Z,Z)\bigr)>0\qquad(0\ne Z\in T\Sigma).
\]
Thus $v$ is a Morse function with all indices equal to $0$ or $n-1$. Since $n-1\ge2$, neither $v$ nor $-v$ has a critical point of index one. On the compact connected manifold $\Sigma$, each therefore has a unique local minimum \cite[Remark~4.5.6]{AudinDamian}. Thus $v$ has precisely one minimum and one maximum.

Since $du\ne0$, the minimum and maximum of $u$ are attained only at these two points. Near each of them choose coordinates $(c,z)$ with $c=u$. As $T\Sigma=\ker du$ there, we may write $\Sigma$ as a graph over $z$. By the Morse lemma \cite[Theorem~1.3.1]{AudinDamian} and compactness of $M$, we may choose $z$ so that
\[
 L_c=\begin{cases}
 \{(c,z):|z|^2\le c-\min_\Sigma v\}&\text{for $c$ near $\min_\Sigma v$},\\
 \{(c,z):|z|^2\le \max_\Sigma v-c\}&\text{for $c$ near $\max_\Sigma v$}.
 \end{cases}
\]
On $u^{-1}(I)$ choose a vector field $T$ with $du(T)=1$ and $T|_\Sigma=\nabla^\sigma v/|dv|_\sigma^2$. For the flow $\Phi_t$ of $T$ we have
\[
 \frac{d}{dt}u(\Phi_t(x))=1,\qquad u(\Phi_t(x))=u(x)+t .
\]
Since $T$ is tangent to $\Sigma$ and $u^{-1}([c,c'])$ is compact for $c<c'$ in $I$, $\Phi_{c'-c}:L_c\to L_{c'}$ is a diffeomorphism. Thus each $L_c$, $c\in I$, is diffeomorphic to a closed ball of dimension $n-1$.

Let $N=\nabla^g u/|du|_g$. For $Y,Z\in TL_c$ we have
\begin{equation}\label{eq:wave-level-connection}
 \nabla^q_YZ-D^{L_c}_YZ
 =k(Y,Z)e_0-\frac{\Hess_g u(Y,Z)}{|du|_g}N
 =\frac{k(Y,Z)}{|du|_g}K .
\end{equation}
For the orthonormal frame $E_1,\ldots,E_{n-1}$ given by Lemma~\ref{lem:parallel-null-extension} and $Y\in TL_c$, we obtain
\[
 D_Y^{L_c}E_a=\nabla_Y^qE_a-\frac{k(Y,E_a)}{|du|_g}K\in TL_c\cap\R K=\{0\} .
\]
Hence $L_c$ is flat. The outward unit normal to $\partial L_c$ in $L_c$ is $(\nu-\langle\nu,N\rangle N)/\sqrt{1-\langle\nu,N\rangle^2}$. For $0\ne Z\in T\partial L_c$ we obtain
\[
\begin{aligned}
 h_{\partial L_c\subset L_c}(Z,Z)
 &=\frac{h_\Sigma(Z,Z)-\langle\nu,N\rangle g(D_Z^gN,Z)}{\sqrt{1-\langle\nu,N\rangle^2}}\\
 &=\frac{h_\Sigma(Z,Z)-\langle\nu,N\rangle k(Z,Z)}{\sqrt{1-\langle\nu,N\rangle^2}}\\
 &>0.
\end{aligned}
\]

For \textup{(ii)}, choose a smooth partition of unity $(\eta_j)$ on $u(M)$ subordinate to $I$ and the two intervals near the extremal values in \textup{(i)}. Write $J_j$ for the interval corresponding to $\eta_j$. Near either extremal value we use the coordinates $(c,z)$ of \textup{(i)}. On $u^{-1}(I)$ we transport the disk coordinates of one level by $\Phi_t$. In these coordinates $(c,sz)\in L_c$ for $0\le s\le1$. Let
\[
 p_j(c,z)=\eta_j(c)\int_0^1\sum_a z^a\alpha_a(c,sz)\,ds .
\]
Since $\partial_b\alpha_a=\partial_a\alpha_b$ on each regular level,
\[
\begin{aligned}
 \partial_b p_j(c,z)
 &=\eta_j(c)\int_0^1\left(\alpha_b(c,sz)+s\sum_a z^a\partial_a\alpha_b(c,sz)\right)\,ds\\
 &=\eta_j(c)\int_0^1\frac{d}{ds}\bigl(s\alpha_b(c,sz)\bigr)\,ds\\
 &=\eta_j(c)\alpha_b(c,z).
\end{aligned}
\]
At either extremum, extend the coefficients $\alpha_a$ smoothly across $\Sigma$. The integral then defines a smooth function there, and the identity holds by continuity. For $c\in J_j\setminus\operatorname{supp}\eta_j$ we have $p_j=0$ on $L_c$, so $p_j$ extends smoothly by zero to $M$. Thus $p=\sum_jp_j$ satisfies
\[
 dp|_{\ker du}=\sum_j dp_j|_{\ker du}=\sum_j\eta_j(u)\alpha=\alpha .\qedhere
\]
\end{proof}

\begin{proposition}\label{prop:wave-convex-domain}
There is a smooth map $y:M\to\R^{n-1}$ with the following properties.
\begin{enumerate}[label=\textup{(\roman*)},leftmargin=*]
\item The map $(u,y)$ is a diffeomorphism from $M$ onto a compact domain $B\subset\R\times\R^{n-1}$ with smooth boundary. Each nonempty slice $B_c=\{z:(c,z)\in B\}$ is convex.
\item There are functions $V_0,f\in C^\infty(M)$ such that the metric on $M\times\R$ is given by
\[
 q=2\,du\,d(V_0-t)+|dy|^2+f\,du^2 .
\]
\item In the coordinates $(u,y)$, the function $f$ in \textup{(ii)} satisfies
\begin{equation}\label{eq:wave-leaf-hessian}
 \Delta_y f=-\frac{2\mu}{|du|_g^2}\leq0 .
\end{equation}
\end{enumerate}
\end{proposition}

\begin{proof}
For \textup{(i)}, let $E_1,\ldots,E_{n-1}$ be the orthonormal frame of $\ker du$ given by Lemma~\ref{lem:parallel-null-extension}. By \eqref{eq:wave-level-connection}, $D^{L_c}E_a=0$ for each $c\in I$. Applying Lemma~\ref{lem:wave-levels}\textup{(ii)} to $g(E_a,\cdot)$, we obtain $y^1,\ldots,y^{n-1}\in C^\infty(M)$ with
\[
 dy^a(Y)=g(E_a,Y)\qquad(Y\in\ker du).
\]
Hence
\[
 g|_{\ker du}=\left.\sum_{a=1}^{n-1}dy^a\otimes dy^a\right|_{\ker du},\qquad
 du\wedge dy^1\wedge\cdots\wedge dy^{n-1}\ne0 .
\]
For $c\in I$, Lemma~\ref{lem:wave-levels}\textup{(i)} and \cite[Theorem~A.1]{BBCH} give an isometry of $L_c$ onto a compact convex domain in $\R^{n-1}$. The isometric immersion $y|_{L_c}$ agrees with this isometry up to a rigid motion. Since each extremal level consists of only one point, the map $(u,y)$ is injective on $M$ and hence a diffeomorphism onto $B=(u,y)(M)$.

We then identify $M$ with $B$ by $(u,y)$ and write $\partial_a=\partial_{y^a}$. Since $dy^b(E_a)=\delta_{ab}$ and $du(E_a)=0$, we have $\partial_a=E_a$. Hence
\[
 \partial_a g_{ub}-\partial_b g_{ua}
 =2q(\nabla^q_{\partial_u}E_a,E_b)-\partial_u g_{ab}=0 .
\]
Applying Lemma~\ref{lem:wave-levels}\textup{(ii)} to $\sum_{a=1}^{n-1}g_{ua}\,dy^a$ on $\ker du$, we obtain a smooth function $V_0$ with $\partial_aV_0=g_{ua}$. Hence
\[
\begin{aligned}
 q&=g_{uu}\,du^2+2\sum_{a=1}^{n-1}g_{ua}\,du\,dy^a+|dy|^2-2\,du\,dt\\
 &=2\,du\,d(V_0-t)+|dy|^2+(g_{uu}-2\partial_uV_0)\,du^2 .
\end{aligned}
\]
This proves \textup{(ii)} with $f=g_{uu}-2\partial_uV_0$.

Lastly, in the coordinates $(u,V_0-t,y)$, Proposition~\ref{prop:wave-zero-section}\textup{(iii)} gives
\begin{align*}
 \frac{\mu}{|du|_g^2}
 &=(\operatorname{Ric}_q)_{uu}
 =\sum_{a=1}^{n-1}\partial_a\Gamma^a_{uu}
 =-\frac12\sum_{a=1}^{n-1}\partial_a^2 f
 =-\frac12\Delta_y f .\qedhere
\end{align*}
\end{proof}

\begin{proposition}\label{lem:wave-superharmonic-extension}
There exists a smooth function $F$ on $\R\times\R^{n-1}$ with $F|_B=f$ and $\Delta_y F\leq0$ such that
\begin{equation}\label{eq:wave-global-embedding}
 M\longrightarrow\R^{n+1},\qquad x\longmapsto\bigl(u(x),V_0(x),y(x)\bigr)
\end{equation}
is a spacelike isometric embedding of $(M,g)$ into
\[
 \bigl(\R^{n+1},\,2\,du\,dV+|dy|^2+F(u,y)\,du^2\bigr)
\]
with second fundamental form $k$ with respect to its future unit normal.
\end{proposition}

\begin{proof}
It suffices to extend $f$ to a smooth function $F$ on $\R\times\R^{n-1}$ with $\Delta_y F\le0$. Indeed, by Proposition~\ref{prop:wave-convex-domain}\textup{(i)}, the map $\Psi(x,t)=(u(x),V_0(x)-t,y(x))$ is an embedding. For any such extension, \textup{(ii)} gives
\[
 \Psi^*\bigl(2\,du\,dV+|dy|^2+F\,du^2\bigr)
 =2\,du\,d(V_0-t)+|dy|^2+f\,du^2=q .
\]
Choose $-\partial_V=d\Psi(\partial_t)$ future-directed. Proposition~\ref{prop:wave-zero-section}\textup{(i)} then gives the induced metric $g$ and second fundamental form $k$ of the embedding $x\mapsto\Psi(x,0)$ in \eqref{eq:wave-global-embedding}.

Let $F_0\in C_c^\infty(\R^n)$ be a smooth extension of $f$. Let $\rho$ denote the signed Euclidean distance to $\partial B$, which is positive outside $B$. Choose $\rho_0>0$ such that $\rho$ is smooth on $\{|\rho|<\rho_0\}$.

Near each point of $\partial B$ we extend the map $(u,y)^{-1}$ smoothly across $\partial B$ as a spacelike immersion into $\mathcal N$. By the dominant energy condition, $\mu\geq0$ on the extension. By Proposition~\ref{prop:wave-convex-domain}\textup{(iii)},
\[
 \Delta_y F_0=-\frac{2\mu}{|du|_g^2}\qquad\text{in }B^\circ .
\]
Hence by Taylor's formula and compactness of $\partial B$, for every positive integer $N$ we have
\[
\begin{aligned}
 (\Delta_y F_0)_+
 \le\left|\Delta_y F_0+\frac{2\mu}{|du|_g^2}\right|
 \le C_N\rho^N
\end{aligned}
\]
for $0<\rho<\rho_0$.

At a point of $\partial B$ where $\nabla_y\rho=0$, we have $\partial_u\rho=\varepsilon=\pm1$. Thus
\[
 0=d(\rho(v,y))=\varepsilon\,dv,\qquad
 0<\nu(\rho(u,y))=\varepsilon\,\nu(u).
\]
Hence $\nu(u)=\varepsilon|du|_g$ and $\sigma=\sum_a dy^a\otimes dy^a$ at this point. By \eqref{eq:wave-critical-trace},
\[
\begin{aligned}
 0&=\Delta_\sigma(\rho(v,y))=\varepsilon\Delta_\sigma v+\Delta_y\rho,\\
 \Delta_y\rho&=-\varepsilon\bigl(|du|_g\tr_\Sigma k-\nu(u)H_\Sigma\bigr)
 =|du|_g\bigl(H_\Sigma-\varepsilon\tr_\Sigma k\bigr)>0 .
\end{aligned}
\]

We first construct $F_1\in C_c^\infty(\R^n)$ with $F_1=f$ on $B$ and $\Delta_yF_1\le0$ in a neighborhood of $B$. On the compact subset of $\partial B$ where $\Delta_y\rho\le0$ we have $|\nabla_y\rho|>0$. We may therefore choose $D>0$ so that
\[
 \Delta_y\rho+2D|\nabla_y\rho|^2>0\qquad\text{on }\partial B .
\]
Let $w=\rho(1+D\rho)$ near $\partial B$. Multiplying by a nonnegative cutoff equal to one near $\partial B$ and supported in the distance collar where $|D\rho|<1/2$, we obtain $w\in C_c^\infty(\R^n)$ with $w\le0$ on $B$. After decreasing $\rho_0$, we have for $0\le\rho<\rho_0$
\[
 w=\rho(1+D\rho),\qquad
 \Delta_y w=(1+2D\rho)\Delta_y\rho+2D|\nabla_y\rho|^2\ge\kappa>0 .
\]
For $a>0$ let
\[
 m(a)=\kappa^{-1}\sup_{\{0<\rho<\rho_0,\,w\le a\}}(\Delta_y F_0)_+ .
\]
Since $0<\rho\le w$ in this collar, we have $m(a)\le C_Na^N$ for every $N\ge1$ and all sufficiently small $a>0$. Choose $0\le\phi\in C_c^\infty((1,2))$ with $\int_1^2\phi(t)\,dt=1$. Set $\gamma(0)=0$ and, for $a>0$, define
\[
 \gamma'(a)-e^{-1/a}
 =\int_1^2m(at)\phi(t)\,dt
 =\frac1a\int_a^{2a}m(t)\phi(t/a)\,dt .
\]
Since $m$ is nondecreasing and $\int_1^2\phi(t)\,dt=1$, the function $a\mapsto\int_1^2m(at)\phi(t)\,dt$ is nondecreasing and bounded below by $m(a)$. Moreover, for every $j\ge0$,
\[
\begin{aligned}
 \left|\frac{d^j}{da^j}\bigl(\gamma'(a)-e^{-1/a}\bigr)\right|
 &=\left|\int_a^{2a}m(t)\,\frac{\partial^j}{\partial a^j}
 \left(\frac1a\phi(t/a)\right)dt\right|\\
 &\le C_j a^{-j-1}\int_a^{2a}m(t)\,dt\\
 &\le C_j a^{-j}m(2a)\\
 &\longrightarrow0
\end{aligned}
\]
as $a\downarrow0$. Thus $\gamma$ extends smoothly by zero to $a\le0$, and $\gamma'(a)\ge m(a)$, $\gamma''(a)\ge a^{-2}e^{-1/a}>0$ for $a>0$.

Let $F_1=F_0-\gamma(w)$. Since $w\le0$ on $B$, we have $F_1|_B=f$. For $0<\rho<\rho_0$,
\[
\begin{aligned}
 \Delta_y F_1
 =\Delta_y F_0-\gamma'(w)\Delta_y w-\gamma''(w)|\nabla_y w|^2
 \le(\Delta_y F_0)_+-\kappa m(w)\le0 .
\end{aligned}
\]
By Proposition~\ref{prop:wave-convex-domain}\textup{(iii)}, $\Delta_y f\le0$ on $B$. Thus $\Delta_y F_1\le0$ in a neighborhood of $B$, and $\mathcal K=\operatorname{supp}((\Delta_y F_1)_+)$ is a compact subset of $\R^n\setminus B$.

Fix $(c,z)\in\mathcal K$. Since $z\notin B_c$ and $B_c$ is compact and convex, we may choose an affine function $h$ with $|\nabla_y h|=1$, $h(z)>0$, and $h<0$ on $B_c$. By compactness of $B$, we may choose an interval $J$ about $c$ and $0\le\eta\in C_c^\infty(J)$ such that $h<0$ on $B_u$ for $u\in J$ and $\eta=1$ near $c$. Thus $\eta(u)\gamma(h(y))=0$ on $B$. Since $\eta(c)\gamma''(h(z))>0$, for some $A>0$ the open set
\[
 \bigl\{(u,y):A\eta(u)\gamma''(h(y))>(\Delta_y F_1)_+(u,y)\bigr\}
\]
contains $(c,z)$. Choose a finite subcover of $\mathcal K$ by such sets and define
\[
 F(u,y)=F_1(u,y)-\sum_j A_j\eta_j(u)\gamma(h_j(y)).
\]
Then $F|_B=f$. Each $A_j\eta_j(u)\gamma''(h_j(y))$ is nonnegative, and on $\mathcal K$ at least one exceeds $(\Delta_y F_1)_+$. Since $(\Delta_y F_1)_+=0$ off $\mathcal K$ and each $h_j$ is affine with unit gradient,
\[
 \Delta_y F=\Delta_y F_1-\sum_j A_j\eta_j(u)\gamma''(h_j(y))
 \le\Delta_y F_1-(\Delta_y F_1)_+\le0 .\qedhere
\]
\end{proof}

\section{Proofs of the main theorems}\label{sec:main-proofs}

\subsection{Proof of Theorem~\ref{thm:liu-yau}}

Take $\tau=0$ and let $f_t$ be given by Proposition~\ref{prop:regularized-jang-collar}\textup{(i)}. Since $|W_t|_g<1$ and $\mu\geq|J|_g$, Lemma~\ref{lem:jang-potential} gives
\[
\frac{\Scal_{g_t}-2|X_t|_{g_t}^2+2\operatorname{div}_{g_t}X_t}{4}+w_t^2-|dw_t|_{g_t}
\geq\frac14|A_t-k|_{g_t}^2\qquad\text{on }M .
\]
Let $b=\sqrt{H_\Sigma^2-(\tr_\Sigma k)^2}$ and $b_t=b-4w_t|_\Sigma$. By \eqref{eq:jang-potential-definition} and Lemma~\ref{lem:wy-boundary-comparison}, for all sufficiently small $t>0$ we have
\[
0<b_t=b-4\sqrt{K(t+t^{2/3})}\leq H_t-g_t(X_t,\nu_t)-4w_t\qquad\text{on }\Sigma .
\]
Since $g_t|_{T\Sigma}=\sigma$, Corollary~\ref{cor:spinor-boundary-normalization}\textup{(i)} with $\widehat\iota=\widehat\iota_0$ gives
\[
\begin{aligned}
0\leq\int_\Sigma(\widehat H_0-b_t)\,dA_\sigma
&=\int_\Sigma(\widehat H_0-b)\,dA_\sigma+4|\Sigma|_\sigma\sqrt{K(t+t^{2/3})}\\
&\longrightarrow\int_\Sigma\left(\widehat H_0-\sqrt{H_\Sigma^2-(\tr_\Sigma k)^2}\right)dA_\sigma .
\end{aligned}
\]

If equality holds, then $b_t\to b$ in $C^\infty(\Sigma)$ and $\int_\Sigma(\widehat H_0-b_t)\,dA_\sigma\to0$ as $t\downarrow0$. Hence $b=\widehat H_0$ on $\Sigma$ by Lemma~\ref{lem:limit-exterior-dissipation}.

Let $\widehat\Omega_0\subset\R^n$ be the compact convex domain bounded by $\widehat\iota_0(\Sigma)$, oriented so that $\widehat\iota_0$ has degree one. We have
\[
\bigl(H_\Sigma^2-(\tr_\Sigma k)^2\bigr)\sigma
=\widehat H_0^2\,\widehat\iota_0^*g_{\mathrm{Eucl}} .
\]
By \cite[Corollary~1.4]{ChowSpinFillIn}, there exist a diffeomorphism $Y:M\to \widehat\Omega_0$ extending $\widehat\iota_0$, a function $f\in C^\infty(M)$ constant on $\Sigma$ and a constant $a>0$ such that
\[
Y^*g_{\mathrm{Eucl}}=a^2(g+df\otimes df),\qquad
k=\frac{\Hess_g f}{\sqrt{1+|df|_g^2}} .
\]
Restricting the first identity to $T\Sigma$, we obtain
\[
a^2\sigma=\widehat\iota_0^*g_{\mathrm{Eucl}}=\sigma .
\]
Hence $a=1$ and $(f,Y)$ is the required spacelike graph over $\widehat\Omega_0$.\qed

\subsection{Proof of Theorem~\ref{thm:wang-yau}}

Let $\tau$ be an admissible time function with associated reference embedding $\iota_\tau$. By Lemma~\ref{prop:boundary-hamiltonian},
\[
E_{\mathrm{WY}}(\Sigma,\iota_\tau,\tau)\geq0 .
\]
If equality holds, then the assertion follows from Proposition~\ref{prop:physical-minkowski}.\qed

\subsection{Proof of Theorem~\ref{thm:wy-zero-mass}}

Fix $n\geq3$. For $0<\eta<1$, consider the spin pp-wave
\[
\mathcal N=\R^{n+1},\qquad g_{\mathcal N}=2\,du\,dV+|dy|^2-\eta|y|^2\,du^2
\]
with $-\partial_V$ future-directed. Since
\[
\operatorname{Ric}_{g_{\mathcal N}}
=-\tfrac12\Delta_y(-\eta|y|^2)\,du^2=(n-1)\eta\,du^2,\qquad
\Scal_{g_{\mathcal N}}=0 ,
\]
the dominant energy condition holds. Let
\[
M=\{V=u/2,\ u^2+|y|^2\leq1\},\qquad \Sigma=\partial M .
\]
The coordinates $(u,y)$ identify $M$ with the closed unit ball. Its induced metric is
\[
g=a\,du^2+|dy|^2,\qquad a=1-\eta|y|^2 .
\]
Since $\nabla^{\mathcal N}u=\partial_V$ is past-directed, null and parallel, we have
\[
\begin{aligned}
du(e_0)&=|du|_g=\frac1{\sqrt a},\qquad
0&=\Hess_{\mathcal N}u|_{TM}=\Hess_g u-du(e_0)k .
\end{aligned}
\]
Consequently,
\[
\begin{aligned}
k&=\sqrt a\,\Hess_g u=-\frac{du\otimes da+da\otimes du}{2\sqrt a},\\
\mu&=\operatorname{Ric}_{g_{\mathcal N}}(e_0,e_0)
=(n-1)\eta\,du(e_0)^2=\frac{(n-1)\eta}{a}>0 .
\end{aligned}
\]
As $\eta\downarrow0$, the initial data $(g,k)$ converge smoothly to $(g_{\mathrm{Eucl}},0)$. Hence, for $\eta>0$ sufficiently small,
\[
h_\Sigma(Z,Z)>|k(Z,Z)|\qquad\text{for all }0\ne Z\in T\Sigma .
\]
Taking traces gives $H_\Sigma>|\tr_\Sigma k|$. This proves \textup{(i)} for all sufficiently small $\eta>0$.

For \textup{(ii)}, let $f_L=Lu$ and $\tau_L=f_L|_\Sigma$ for $L\geq0$. For $L\geq1$, define
\[
z_L(u)=\int_0^u\sqrt{L^2+1-\eta+\eta s^2}\,ds,\qquad F_L(u,y)=(z_L(u),y).
\]
Set $\widehat\iota_{\tau_L}=F_L|_\Sigma$, $\iota_L=(\tau_L,\widehat\iota_{\tau_L})$. The graph of $f_L$ has metric and second fundamental form
\[
g_L=(L^2+a)\,du^2+|dy|^2,\qquad
A_L=\frac{\Hess_g f_L}{\sqrt{1+|df_L|_g^2}}=\frac{L}{\sqrt{L^2+a}}k .
\]
Since $\langle du,da\rangle_{g_L}=0$, we obtain
\[
\tr_{g_L}(A_L-k)=\left(\frac{L}{\sqrt{L^2+a}}-1\right)\tr_{g_L}k=0 .
\]
Thus $f_L$ solves Jang's equation on $M$.

Let $\widehat\sigma_L$ and $\widehat H_L$ denote the induced metric and mean curvature of $\widehat\Sigma_L=F_L(\Sigma)$ in $\R^n$. In the frame \eqref{eq:wy-boundary-normal} of $f_L$, let
\[
b_L=\frac{\mathcal H(e'_3,e'_4)}{\sqrt{1+|d\tau_L|_\sigma^2}} .
\]
Let $dA_\circ$ be the area measure of the unit sphere $u^2+|y|^2=1$.

\begin{lemma}\label{lem:plane-wave-reference}
For every $L\geq1$, the following hold.
\begin{enumerate}[label=\textup{(\roman*)},leftmargin=*]
\item The map $\widehat\iota_{\tau_L}:(\Sigma,\sigma+d\tau_L\otimes d\tau_L)\to\R^n$ is an isometric embedding onto a strictly convex hypersurface.
For all sufficiently small $\eta>0$, the mean curvature vector $\vec H_{0,L}$ of $\iota_L$ satisfies $\langle\vec H_{0,L},\vec H_{0,L}\rangle\geq\tfrac12(n-1)^2$ on $\Sigma$ for every $L\geq1$.
\item We have $b_L>0$ on $\Sigma$ and
\[
\int_{\widehat\Sigma_L}(\widehat H_L-b_L)\,dA_{\widehat\sigma_L}
=\eta\int_{S^{n-1}}\frac{|y|^2}{\sqrt{L^2+a}+L}\,dA_\circ .
\]
\end{enumerate}
\end{lemma}

\begin{proof}
Since $z_L'>0$, $F_L$ is an embedding. We have
\[
F_L^*g_{\mathrm{Eucl}}-g_L
=\bigl((z_L')^2-L^2-a\bigr)\,du^2
=\eta(u^2+|y|^2-1)\,du^2 .
\]
In particular, $\widehat\iota_{\tau_L}^*\widehat\sigma_L=g_L|_{T\Sigma}=\sigma+d\tau_L\otimes d\tau_L$.

We identify $\Sigma$ with $\widehat\Sigma_L$ by $\widehat\iota_{\tau_L}$. Let $\widehat h_L$ and $\bar h_L$ be the second fundamental forms of $\Sigma$ with respect to $F_L^*g_{\mathrm{Eucl}}$ and $g_L$, respectively. Along $\Sigma$ we have
\[
d_L:=|u\,du+y\cdot dy|_{g_L}=\sqrt{\frac{u^2}{L^2+a}+|y|^2}\leq1 .
\]
The outward unit normals of $\Sigma$ in $(M,g_L)$ and $\widehat\Sigma_L$ in $\R^n$ are given by
\[
\nu_L=\frac1{d_L}\left(\frac{u}{L^2+a}\partial_u+\sum_A y^A\partial_{y^A}\right),
\qquad \widehat\nu_L=dF_L(\nu_L)=\frac1{d_L}\left(\frac{u}{z_L'},y\right).
\]
For $X,Y\in T\Sigma$, we obtain
\[
\begin{aligned}
d_L\widehat h_L(X,Y)
&=\big\langle D_X^{\mathrm{Eucl}}(d_L\widehat\nu_L),dF_L(Y)\big\rangle\\
&=\left(1-\frac{u z_L''}{z_L'}\right)du(X)\,du(Y)+\langle dy(X),dy(Y)\rangle\\
&=\frac{L^2+1-\eta}{L^2+a}\,du(X)\,du(Y)+\langle dy(X),dy(Y)\rangle .
\end{aligned}
\]
Thus $\widehat h_L>0$.

On $\Sigma$ we have $(z_L')^2-L^2=a$ and $z_L'z_L''=\eta u$. Since $\vec H_{0,L}=-\Delta_\sigma\iota_L$, we obtain
\[
\begin{aligned}
\langle\vec H_{0,L},\vec H_{0,L}\rangle
&=-L^2(\Delta_\sigma u)^2+\bigl(z_L'\Delta_\sigma u+z_L''|d_\Sigma u|_\sigma^2\bigr)^2+|\Delta_\sigma y|^2\\
&=a(\Delta_\sigma u)^2+|\Delta_\sigma y|^2+2\eta u\,\Delta_\sigma u\,|d_\Sigma u|_\sigma^2
  +(z_L'')^2|d_\Sigma u|_\sigma^4\\
&\geq a(\Delta_\sigma u)^2+|\Delta_\sigma y|^2+2\eta u\,\Delta_\sigma u\,|d_\Sigma u|_\sigma^2 .
\end{aligned}
\]
The last expression is independent of $L$. At $\eta=0$, $a=1$ and $\Delta_\sigma(u,y)=-(n-1)(u,y)$, so it equals $(n-1)^2$ on $\Sigma$. The claimed lower bound follows by smooth dependence on $\eta$ and compactness of $\Sigma$.

For \textup{(ii)}, we have
\[
|d_\Sigma u|_{\widehat\sigma_L}^2
=|du|_{g_L}^2-du(\nu_L)^2
=\frac{|y|^2}{(L^2+a)d_L^2} .
\]
Differentiating $F_L^*g_{\mathrm{Eucl}}-g_L$ along $\nu_L$ gives
\begin{equation}\label{eq:plane-wave-boundary-term}
(\widehat h_L-\bar h_L)(X,Y)
=\tfrac{\eta}{2}\nu_L(u^2+|y|^2)\,du(X)\,du(Y)
=\eta d_L\,du(X)\,du(Y).
\end{equation}
Taking the trace in \eqref{eq:plane-wave-boundary-term} and applying Lemma~\ref{lem:wy-jang-boundary}\textup{(i)} with $t=0$, we obtain
\[
\begin{aligned}
\widehat H_L-b_L
&=\eta d_L |d_\Sigma u|_{\widehat\sigma_L}^2
  +(A_L-k)\left(\frac{L\partial_u}{\sqrt a\sqrt{L^2+a}},\nu_L\right)\\
&=\frac{\eta|y|^2}{d_L(L^2+a)}-\frac{\eta L |y|^2}{d_L(L^2+a)(\sqrt{L^2+a}+L)}\\
&=\frac{\eta |y|^2}{d_L\sqrt{L^2+a}\,(\sqrt{L^2+a}+L)} .
\end{aligned}
\]
Taking the trace of the formula for $d_L\widehat h_L$ in \textup{(i)} gives
\[
d_L\widehat H_L\geq\tr_{\widehat\sigma_L}|dy|^2
=n-1-(L^2+a)|d_\Sigma u|_{\widehat\sigma_L}^2
=n-1-\frac{|y|^2}{d_L^2}\geq n-2 .
\]
Since $|y|\leq d_L\leq1$, we obtain
\[
0\leq\widehat H_L-b_L\leq\frac{\eta}{L^2},\qquad
b_L\geq n-2-\frac{\eta}{L^2}>0 .
\]
Consequently,
\[
\widehat\iota_{\tau_L}^*\bigl((\widehat H_L-b_L)\,dA_{\widehat\sigma_L}\bigr)
=(\widehat H_L-b_L)\sqrt{L^2+a}\,d_L\,dA_\circ
=\frac{\eta|y|^2}{\sqrt{L^2+a}+L}\,dA_\circ .
\]
Integration over $S^{n-1}$ gives \textup{(ii)}.
\end{proof}

Fix $\eta>0$ sufficiently small that \textup{(i)} of Theorem~\ref{thm:wy-zero-mass} holds and $\vec H_{0,L}$ is spacelike for every $L\geq1$, as in Lemma~\ref{lem:plane-wave-reference}\textup{(i)}. Let $L\geq1$. The reference hypersurface $\widehat\Sigma_L$ is strictly convex and encloses the origin. In the boundary frame of the Jang solution $f_L$, Lemma~\ref{lem:plane-wave-reference}\textup{(ii)} gives
\[
 \mathcal H(e'_3,e'_4)=\sqrt{1+|d\tau_L|_\sigma^2}\,b_L>0 .
\]
By Proposition~\ref{prop:classical-jang-admissibility}\textup{(i)}, the regularized solutions converge to $f_L$ in $C^\infty(M)$. With $\Omega_i=M$, Definition~\ref{def:wy-admissible}\textup{(iii)} holds. Thus $(\tau_L,\iota_L)$ is admissible in the sense of Definition~\ref{def:wy-admissible}. 

Write $e'_3=\cosh\theta_L\,\bar e_3+\sinh\theta_L\,\bar e_4$ in the canonical frame for $\tau_L$. By Lemma~\ref{prop:boundary-hamiltonian} and Lemma~\ref{lem:plane-wave-reference}\textup{(ii)},
\[
8\pi E_{\mathrm{WY}}(\Sigma,\iota_L,\tau_L)
=\eta\int_{S^{n-1}}\frac{|y|^2}{\sqrt{L^2+a}+L}\,dA_\circ
+\int_\Sigma\mathcal R_{\tau_L}(\theta_L)\,dA_\sigma .
\]
Since $\Hess_g u=|du|_g k$, we have
\[
\Delta_\sigma\tau_L
=L\bigl(\tr_\Sigma\Hess_g u-H_\Sigma\nu(u)\bigr)
=L\bigl(|du|_g\tr_\Sigma k-H_\Sigma\nu(u)\bigr) .
\]
By \eqref{eq:wy-boundary-normal} and \eqref{eq:wy-hamiltonian-remainder},
\[
\begin{aligned}
\mathcal R'_{\tau_L}(\theta_L)
&=\sqrt{1+|d\tau_L|_\sigma^2}\,\langle\vec H,e'_4\rangle-\Delta_\sigma\tau_L\\
&=\bigl(\sqrt{1+L^2|du|_g^2}-L|du|_g\bigr)\tr_\Sigma k\\
&=\frac{\sqrt a\,\tr_\Sigma k}{\sqrt{L^2+a}+L} .
\end{aligned}
\]
By Lemma~\ref{prop:boundary-hamiltonian}\textup{(ii)} and the convexity of $\mathcal R_{\tau_L}$, we have
\[
\tfrac12\min_\Sigma|\vec H|\,\theta_L^2
\leq\mathcal R_{\tau_L}(\theta_L)
\leq\theta_L\mathcal R'_{\tau_L}(\theta_L)
\leq C_\eta L^{-1}|\theta_L| .
\]
Hence $0\leq\mathcal R_{\tau_L}(\theta_L)\leq C_\eta L^{-2}$. Since $\sqrt{L^2+a}+L\geq2L$, we obtain
\[
 0\leq 8\pi E_{\mathrm{WY}}(\Sigma,\iota_L,\tau_L)
 \leq\frac{\eta}{2L}\int_{S^{n-1}}|y|^2\,dA_\circ+C_\eta L^{-2}
 \leq C_\eta L^{-1} .
\]

For $L\geq1$, we use the coordinates $(f_L,y)$. Then $g_L=(1+L^{-2}a)\,df_L^2+|dy|^2$. Since $\partial_{y^j}a=-2\eta y^j$, \eqref{eq:null-graph-form} gives
\[
\begin{aligned}
\chi_{f_L}(\partial_{f_L},\partial_{y^j})
&=\frac{\eta y^j}{a}\bigl(\sqrt{1+L^{-2}a}+1\bigr),\\
\chi_{f_L}(\partial_{f_L},\partial_{f_L})
&=\chi_{f_L}(\partial_{y^i},\partial_{y^j})=0 .
\end{aligned}
\]
Since $1-\eta\leq a\leq1$, the functions $1+L^{-2}a$ and $\chi_{f_L}(\partial_{f_L},\partial_{y^j})$, together with their first two $y$-derivatives, are bounded independently of $L$. As $1+L^{-2}a\geq1$, it follows that $\|\chi_{f_L}\|_{C^2(M,g_L)}\leq C_\eta$. For $0\leq L\leq1$, the same bound follows from smooth dependence on $L$ in the coordinates $(u,y)$ and compactness of $M$. Using $\lambda f_\ell=f_{\lambda\ell}$, we obtain
\[
 \sup_{\ell\geq1,\;0\leq\lambda\leq1}\|\chi_{\lambda f_\ell}\|_{C^2(M,g_{\lambda f_\ell})}<\infty .
\]
Taking $L=\ell$ in the energy estimate and applying Remark~\ref{rem:smooth-jang-sequence} with $\Omega_{\ell i}=\Omega_\ell=M$ proves \textup{(ii)}.

For \textup{(iii)}, Theorem~\ref{thm:wang-yau} and \textup{(ii)} give
\[
 0\leq m_{\mathrm{WY}}(\Sigma)\leq\lim_{\ell\to\infty} E_{\mathrm{WY}}(\Sigma,\iota_\ell,\tau_\ell)=0 .
\]
The same inequalities hold for the original admissible class when $n=3$. If $E_{\mathrm{WY}}(\Sigma,\iota_\tau,\tau)=0$ for some admissible pair, Theorem~\ref{thm:wang-yau} gives a spacelike isometric embedding of $(M,g)$ in $\R^{n,1}$ with second fundamental form $k$. The Gauss equation then contradicts \textup{(i)}, since
\[
0<\frac{2(n-1)\eta}{a}=2\mu=\Scal_g+(\tr_g k)^2-|k|_g^2=0 .\qedhere
\]\qed

\subsection{Proof of Theorem~\ref{thm:wy-pp-wave}}

Fix a spacelike filling $(M,g,k)$ of $\Sigma$ as in Section~\ref{sec:parallel-spinors}. Applying Lemma~\ref{lem:parallel-null-extension} to the field given by Lemma~\ref{prop:jang-null-boundary}, we obtain $u\in C^\infty(M)$ with $|du|_g>0$. By Proposition~\ref{prop:wave-zero-section}, the metric $q=g-2\,du\,dt$ on $M\times\R$ satisfies the first assertion. In particular, for $K=\partial_t$ we have
\[
 \operatorname{Ric}_q=\frac{\mu}{|du|_g^2}\,du\otimes du
 =\frac{\mu}{|du|_g^2}\,K^\flat\otimes K^\flat,\qquad \mu\geq0 .
\]
If in addition $h_\Sigma(Z,Z)>|k(Z,Z)|$ for every $0\ne Z\in T\Sigma$, the second assertion follows from Proposition~\ref{lem:wave-superharmonic-extension}.\qed

\appendix
\section{The scalar-flat exterior}\label{sec:exterior-appendix}

\begin{lemma}\label{lem:exterior-foliation}
Let $(\widehat\Sigma,\widehat\sigma)\subset\R^n$ be a smooth closed star-shaped mean-convex hypersurface with positive scalar curvature, and let $E$ be its closed exterior. There is a diffeomorphism $F:\widehat\Sigma\times[0,\infty)\to E$, with $F(x,0)=x$, such that each $\widehat\Sigma_r=F(\widehat\Sigma,r)$ is mean-convex and has positive scalar curvature. Moreover,
\[
\partial_rF=\eta\widehat\nu_r,\qquad
F^*g_{\mathrm{Eucl}}=\eta^2dr^2+\widehat\sigma_r ,
\]
where $\eta=\frac{(n-2)\widehat H_r}{(1+r)\Scal_{\widehat\sigma_r}}$. Here $\widehat\sigma_r$, $\Scal_{\widehat\sigma_r}$, $\widehat H_r$ and $\widehat\nu_r$ are the induced metric, scalar curvature, mean curvature and outward unit normal of $\widehat\Sigma_r$.
\end{lemma}

\begin{proof}
By \cite[Theorem~0.1]{Gerhardt}, \cite{Urbas} and \cite[Theorem~3, (21)]{EMW}, there is a unique smooth solution $F:\widehat\Sigma\times[0,\infty)\to\R^n$ of
\[
\begin{cases}
\displaystyle\frac{\partial F}{\partial t}=\frac{H}{\Scal}\,\nu,\\[4pt]
F(x,0)=x,
\end{cases}
\]
where $H$, $\Scal$ and $\nu$ are the mean curvature, scalar curvature and outward unit normal of $F(\widehat\Sigma,t)$. Each $F(\widehat\Sigma,t)$ is star-shaped with $H>0$ and $\Scal>0$. By \cite[Theorem~0.1]{Gerhardt}, $e^{-t/(n-2)}F(\widehat\Sigma,t)$ converges exponentially to a round sphere. In particular, $F$ is a diffeomorphism onto $E$.

We reparametrize $F$ by $t=(n-2)\log(1+r)$. Then
\[
\begin{aligned}
\partial_rF
=\frac{dt}{dr}\frac{\widehat H_r}{\Scal_{\widehat\sigma_r}}\,\widehat\nu_r
=\frac{(n-2)\widehat H_r}{(1+r)\Scal_{\widehat\sigma_r}}\,\widehat\nu_r
=\eta\widehat\nu_r.
\end{aligned}
\]
Consequently,
\[
F^*g_{\mathrm{Eucl}}=\eta^2dr^2+\widehat\sigma_r .\qedhere
\]
\end{proof}

In the following, we identify $E$ with $\widehat\Sigma\times[0,\infty)$ by $F$.

\begin{lemma}\label{lem:reference-exterior}
\hfill
\begin{enumerate}[label=\textup{(\roman*)},leftmargin=*]
\item For each smooth function $b>0$ on $\widehat\Sigma$, there exists a unique smooth positive function $u_b^+$ on $\widehat\Sigma\times[0,\infty)$ such that the metric $g_b^+=(\eta u_b^+)^2dr^2+\widehat\sigma_r$ satisfies
\[
\Scal_{g_b^+}=0\quad\text{on }E,\qquad u_b^+(\cdot,0)=\frac{\widehat H_0}{b} .
\]
Moreover,
\[
\lim_{r\to\infty}\int_{\widehat\Sigma_r}\widehat H_r\frac{(u_b^+-1)^2}{u_b^+}\,dA_r=0 .
\]
\item If $b_i\to b>0$ in $C^\infty(\widehat\Sigma)$, then for every $R>0$,
\[
u_{b_i}^+\longrightarrow u_b^+\qquad\text{in }C^\infty(\widehat\Sigma\times[0,R]) .
\]
\end{enumerate}
\end{lemma}

\begin{proof}
For \textup{(i)}, let $b>0$ be a smooth function on $\widehat\Sigma$. By Lemma~\ref{lem:exterior-foliation}, we have
\[
\frac12\tr_{\widehat\sigma_r}(\partial_r\widehat\sigma_r)=\eta\widehat H_r>0,\qquad
\Scal_{\widehat\sigma_r}>0 .
\]
Let $R>0$. Applying \cite[Proposition~2]{EMW} with initial value $\eta(\cdot,0)\widehat H_0/b$ for $\eta u_b^+$, we obtain a smooth positive function $u_b^+$ on $\widehat\Sigma\times[0,R]$ such that
\[
\Scal_{(\eta u_b^+)^2dr^2+\widehat\sigma_r}=0,\qquad
u_b^+(\cdot,0)=\frac{\widehat H_0}{b} .
\]
By uniqueness for the parabolic equation \cite[(5)]{EMW}, these solutions agree on overlapping intervals and define a unique smooth positive solution on $\widehat\Sigma\times[0,\infty)$.

The mean curvature of $\widehat\Sigma_r$ in $(E,g_b^+)$ with respect to $(\eta u_b^+)^{-1}\partial_r$ is given by
\[
H_{g_b^+}(\widehat\Sigma_r)
=\frac{\tr_{\widehat\sigma_r}(\partial_r\widehat\sigma_r)}{2\eta u_b^+}
=\frac{\widehat H_r}{u_b^+} .
\]
In particular, $H_{g_b^+}(\widehat\Sigma)=b$.

Let $\widehat h_r$ and $dA_r$ be the second fundamental form and area measure of $\widehat\Sigma_r$ in $\R^n$. Since $\Scal_{g_b^+}=0$, \cite[(4)]{EMW} and the Gauss equation give
\begin{equation}\label{eq:exterior-lapse-density}
\begin{aligned}
\partial_r\!\left(\frac{\widehat H_r}{u_b^+}\,dA_r\right)
&=\left[-\Delta_{\widehat\sigma_r}(\eta u_b^+)+\frac{\eta u_b^+}{2}\Scal_{\widehat\sigma_r}
+\frac{\eta}{2u_b^+}\bigl(\widehat H_r^2-|\widehat h_r|_{\widehat\sigma_r}^2\bigr)\right]dA_r\\
&=\left[-\Delta_{\widehat\sigma_r}(\eta u_b^+)+\frac{\eta \Scal_{\widehat\sigma_r}}2(u_b^++(u_b^+)^{-1})\right]dA_r .
\end{aligned}
\end{equation}
By \eqref{eq:exterior-lapse-density}, we have
\[
\begin{aligned}
\widehat H_r\,\partial_r u_b^+\,dA_r
&=u_b^+\,\partial_r(\widehat H_r\,dA_r)-(u_b^+)^2\partial_r\!\left(\frac{\widehat H_r}{u_b^+}\,dA_r\right)\\
&=\left[(u_b^+)^2\Delta_{\widehat\sigma_r}(\eta u_b^+)-u_b^+\Delta_{\widehat\sigma_r}\eta+\frac{\eta \Scal_{\widehat\sigma_r}}2(u_b^+-(u_b^+)^3)\right]dA_r .
\end{aligned}
\]
Let $v=(1+r)^{n-2}((u_b^+)^{-2}-1)$. At an extremum of $v(\cdot,r)$ on $\widehat\Sigma_r$ we have $d_{\widehat\Sigma_r}u_b^+=0$. Since $\eta\Scal_{\widehat\sigma_r}/\widehat H_r=(n-2)/(1+r)$ by Lemma~\ref{lem:exterior-foliation}, we obtain
\[
\begin{aligned}
\widehat H_r\,\partial_r v-\eta (u_b^+)^2\Delta_{\widehat\sigma_r}v
&=\left(\frac{(n-2)\widehat H_r}{1+r}-\eta\Scal_{\widehat\sigma_r}+2\Delta_{\widehat\sigma_r}\eta\right)v\\
&=2(\Delta_{\widehat\sigma_r}\eta)v .
\end{aligned}
\]
By \cite[Theorem~0.1, (4.8)--(4.12)]{Gerhardt} and the interior estimates for the flow, $(1+r)^{-1}\widehat\Sigma_r$ converges smoothly to a round sphere at an exponential rate in $\log(1+r)$. Hence for some $\alpha>0$,
\[
\left\|\frac{\Delta_{\widehat\sigma_r}\eta}{\widehat H_r}\right\|_\infty
=\frac1{1+r}\left\|\frac{\Delta_{(1+r)^{-2}\widehat\sigma_r}\eta}{(1+r)\widehat H_r}\right\|_\infty
\leq C(1+r)^{-1-\alpha}.
\]
The maximum principle gives
\[
\|v(\cdot,r)\|_\infty
\leq\big\|(b/\widehat H_0)^2-1\big\|_\infty
\exp\!\left(2\int_0^r\left\|\frac{\Delta_{\widehat\sigma_t}\eta}{\widehat H_t}\right\|_\infty\,dt\right)
\leq C_F\big\|(b/\widehat H_0)^2-1\big\|_\infty .
\]
Thus $\tfrac12\leq u_b^+\leq2$ and $|u_b^+-1|\leq C(1+r)^{2-n}$ for all sufficiently large $r$. Since $(1+r)^{-1}\widehat\Sigma_r$ converges smoothly to a round sphere, we obtain
\[
\begin{aligned}
0\leq\int_{\widehat\Sigma_r}\widehat H_r\frac{(u_b^+-1)^2}{u_b^+}\,dA_r
&\leq C(1+r)^{4-2n}\int_{\widehat\Sigma_r}\widehat H_r\,dA_r\\
&\leq C(1+r)^{2-n}\\
&\longrightarrow0.
\end{aligned}
\]

For \textup{(ii)}, we have
\[
u_{b_i}^+(\cdot,0)=\frac{\widehat H_0}{b_i}
\longrightarrow\frac{\widehat H_0}{b}=u_b^+(\cdot,0)
\qquad\text{in }C^\infty(\widehat\Sigma).
\]
The assertion follows by smooth dependence on the initial data for \cite[(5)]{EMW}.
\end{proof}

\end{document}